\documentclass[reqno]{amsart}
\usepackage[T1]{fontenc}
\usepackage{charter}

\usepackage{amsmath,amssymb,amsfonts,amsthm,amstext,mathtools}
\usepackage{mathrsfs,dsfont,bbm}

\usepackage{graphicx}
\usepackage{tikz}
\usetikzlibrary{backgrounds,patterns,fadings,arrows,decorations.pathmorphing,calc}
\usetikzlibrary{arrows.meta,calc}

\usepackage{xcolor}
\definecolor{dkgreen}{rgb}{0,0.6,0}
\definecolor{gray}{rgb}{0.5,0.5,0.5}
\definecolor{mauve}{rgb}{0.58,0,0.82}
\definecolor{light-gray}{gray}{0.95}

\usepackage[a4paper,margin=2.5cm]{geometry}
\usepackage{float}
\usepackage{enumerate}
\numberwithin{equation}{section}

\usepackage{comment}
\usepackage{eso-pic}
\usepackage{fontawesome5}

\usepackage{listings}
\lstdefinelanguage{none}{
	identifierstyle=
}

\usepackage[backend=biber,style=numeric]{biblatex}
\usepackage[colorlinks=true,linkcolor=blue,citecolor=magenta]{hyperref}

\makeatletter
\def\namedlabel#1#2{%
	\begingroup
	#2%
	\def\@currentlabel{#2}%
	\phantomsection\label{#1}%
	\endgroup
}
\makeatother
\newtheorem{theorem}{Theorem}[section]
\newtheorem{lemma}[theorem]{Lemma}
\newtheorem{proposition}[theorem]{Proposition}
\newtheorem{corollary}[theorem]{Corollary}

\newtheorem{mainthm}{Theorem}

\theoremstyle{remark}
\newtheorem{definition}[theorem]{Definition}
\newtheorem{remark}[theorem]{Remark}

\let\oldtocsection=\tocsection
\let\oldtocsubsection=\tocsubsection
\let\oldtocsubsubsection=\tocsubsubsection
\renewcommand{\tocsection}[2]{\hspace{0em}\oldtocsection{#1}{#2}}
\renewcommand{\tocsubsection}[2]{\hspace{1em}\oldtocsubsection{#1}{#2}}
\renewcommand{\tocsubsubsection}[2]{\hspace{2em}\oldtocsubsubsection{#1}{#2}}
\DeclareRobustCommand{\SkipTocEntry}[5]{}

\usepackage{bbm, dsfont}

\newcommand{\msf}[1]{{\mathsf #1}}
\newcommand{\mc}[1]{{\mathcal #1}}
\newcommand{\mf}[1]{{\mathfrak #1}}

\newcommand{\bb}[1]{{\mathbb #1}}

\newcommand{\eps}{\varepsilon}

\newcommand{\one}{\mathbbm{1}}

\newcommand{\dd}{{\bf d}}

\newcommand{\p}{\partial}
\newcommand{\<}{\langle}
\renewcommand{\>}{\rangle}

\newcommand{\loc}{\mathrm{loc}}

\newcommand{\distR}{d_{\bb{R}^d}}
\newcommand{\of}[1]{\text{o}\left(#1\right)}
\newcommand{\f}[1]{f\left(#1\right)}

\newcommand{\ip}[2]{\langle #1\,,\,#2\rangle}

\newcommand{\pfrac}[2]{\genfrac{}{}{}{1}{#1}{#2}}

\usepackage{todonotes}


\begin{document}

\title[A functional CLT for a RW in the presence of a  semipermeable membrane]{A functional CLT for a random walk in the presence\\ of a  semipermeable membrane}

\author[D. Erhard]{Dirk Erhard}
\address{Universidade Federal da Bahia\\
 Instituto de Matem\'atica, Campus de Ondina, Av. Milton Santos, S/n. CEP 40170-110\\
Salvador, Brazil}
\curraddr{}
\email{dirk.erhard@ufba.br}
\thanks{}

\author[T. Franco]{Tertuliano Franco}
\address{Universidade Federal da Bahia\\
 Instituto de Matem\'atica, Campus de Ondina, Av. Milton Santos, S/n. CEP 40170-110\\
Salvador, Brazil}
\curraddr{}
\email{tertu@ufba.br}
\thanks{}

\author[E. Pimenta]{Eduardo Pimenta}
\address{University of Augsburg\\
Institute of Mathematics\\
D-86135\\
Augsburg, Germany}
\curraddr{
	Universidade Federal de Minas Gerais\\
	Instituto de Ci\^encias Exatas, Departamento de Matem\'atica\\
}
\email{sampaieduardo@gmail.com}
\thanks{}

\author[D. Schmid]{Dominik Schmid}
\address{University of Augsburg\\
Institute of Mathematics\\
D-86135\\
Augsburg, Germany}
\curraddr{}
\email{d.schmid@uni-a.de}
\thanks{}


\begin{abstract}
In this paper we prove a functional central limit for a discrete time random walk on $\bb Z^d$ in a presence of a thin, semipermeable membrane. The continuous-time limiting process of this walk is 
understood as the  $d$-dimensional version of the snapping-out Brownian motion,  originally constructed by Lejay in~\cite{Lejay}. 
\end{abstract}

\maketitle

\tableofcontents

\allowdisplaybreaks

\section{Introduction}

Diffusion through a semipermeable membrane and related transmission laws arise in biology when describing the transition of particles through membranes or heterogeneous media; see for example \cite{Bobrowski2017,Kay2022,Novikov2011}. Mathematically, it combines free motion within two given regions with a resistance on the interface to passage between them. Its macroscopic description is a diffusion equation on either side of the interface, together with continuity of the normal flux and proportionality between this flux and a jump in density.

In dimension one the interface consists of a single point. Lejay~\cite{Lejay} constructed the associated snapping-out Brownian motion (SNOB) by piecing together reflected Brownian motions. In order to do so, the process restarts on the opposite half-line, once the local time of the boundary reaches the value of an independent exponential random variable. The discrete counterpart of this result was obtained by Erhard, Franco, and da Silva~\cite{EFS2020}, who showed that the random walk on $\bb Z$ with a slow bond converges to the SNOB.

Further constructions include the characterization by Erhard, Franco, and Muricy~\cite{Erhard2025}, which allows snapping-out, sticky, skew, and killing mechanisms, and Bobrowski's Feller--Dynkin propagators for time-dependent permeability~\cite{Bobrowski2026}. Arroyave, Barros, and Pimenta~\cite{Arroyave2025} use  occupation estimates via a martingale argument to  approach  boundary random walks on the half-line. Multidimensional semipermeable diffusion has been studied through Dirichlet forms, semigroup methods, renewal equations, and stochastic differential equations. Li and Sun~\cite{Li2024} analyzed a shrinking anisotropic strip in the plane and classified its limiting regimes through Mosco convergence. Their limits include a snapping-out process across a flat interface. Bobrowski~\cite{Bobrowski2020} studied diffusion in two thin three-dimensional cylindrical layers separated by a semipermeable flat membrane and proved convergence of the associated semigroups as the layer thickness tends to zero. Bressloff~\cite{Bressloff2023} developed renewal equations for single-particle diffusion through closed semipermeable interfaces in higher dimensions by relating the density to partially reflected Brownian motions on the two sides. Schumm and Bressloff~\cite{Schumm2023} studied diffusion in a planar domain containing partially absorbing traps with semipermeable boundaries. A particle that reaches the boundary of a trap may return to the surrounding medium before it crosses into the trap, so the time to absorption depends on what happens at these encounters. In a bounded planar domain with finitely many disjoint smooth closed barriers, Van Werde and Sanders~\cite{VanWerde2024} proved existence and pathwise uniqueness for a stochastic differential equation in which the side of reflection at each barrier is determined by a two-state Markov chain run on its local time. 
The effect of a semipermeable membrane has been also studied in scaling limits of interacting particle systems, for instance  Franco, Neumann, and Valle~\cite{Franco2011}, Franco and Tavares~\cite{Franco2019} and Franco, Gon\c{c}alves, and Simon~\cite{Franco2016}.

To the best of our knowledge, no rigorous construction of the $d$-dimensional SNOB in the presence of a $(d-1)$-dimensional surface is available in the literature. One of the main obstacles is that such a construction requires precise control of the local time of Brownian motion; see \cite{Lejay}. This control was also crucial in the proof of the convergence result in \cite{EFS2020}, and it is not available in higher dimensions. 
In this work we approach the question of the construction of the $d$-dimensional SNOB as a strong Feller process and we show that it arises as a limit of a random walk in the presence of a semipermeable membrane. 

To construct the $d$-dimensional SNOB as a Feller process we use the Hille-Yosida theorem. The main difficulty arises, when solving the resolvent equation. At this point the geometry of the surface comes into play, and one needs to solve a pair of Robin problems coupled through the boundary traces.
 
We then construct a discrete-time nearest-neighbor walk and prove that its diffusively rescaled paths converge in law to this process, including for starting points approaching either face of the membrane. The random walk we define generalizes the one-dimensional random walk with a slow bond of Erhard, Franco, and da Silva~\cite{EFS2020}, but such a generalization is not straightforward. For a curved membrane, the boundary conditions of the limiting process (the expected $d$-dimensional SNOB) should involve the derivative along the local normal. On the other hand, a nearest-neighbor walk on $\mathbb{Z}^d$ moves only in the coordinate directions. Hence, the definition of the random walk must be sensitive to the geometry of the membrane. A priori, the choice of transition probabilities near the membrane is not canonical. Other choices might also lead to the SNOB in the limit, although proving this seems to require different arguments. In Remark~\ref{rem:rates}, we argue that our choice is a natural one.


As mentioned above, a key difficulty is controlling the local times of the random walk close to the membrane. Using the approach of Arroyave, Barros, and Pimenta~\cite{Arroyave2025}, we show that it suffices to control the expected local time. We then show in Proposition~\ref{thm:localtime} that the expected local time is bounded above, uniformly over the starting point, by a constant multiple of the square root of the total time. Hence, up to a time of order $N^2$ the random walk will spend roughly $N$ time units close to the membrane. Since the probability of crossing the membrane is of order $N^{-1}$ this provide the boundary control needed for tightness and for the identification of the limiting martingale problem. 

The paper is organized as follows. Section~\ref{sec:operator} state the model and main results. Section~\ref{sec:3} is reserved to prove that the closure of the operator  $\mathscr{L}_\Lambda$ is Feller. Section~\ref{sec:localtime} establishes the required occupation-time estimates. Finally, Section~\ref{sec:convergence} proves tightness and identifies the limit points through the martingale problem associated with $\mathscr{L}_\Lambda$. Results from Geometry used in the paper are collected in Appendix~\ref{app:differential_geometry}.

\section{The model and results}\label{sec:operator}

We start by fixing the following notation: For a fixed $d\ge 2$, let $\{\vec e_1,\ldots,\vec e_d\}$ be the canonical basis of $\bb R^d$. We equip $\bb R^d$ with the metric $\distR$ induced by the usual Euclidean norm and denote the standard inner product on $\bb R^d$ by $\ip{\cdot}{\cdot}$. Furthermore, set $a_+ := \max\{0,a\}$ for all $a \in \bb{R}$.

Our goal is to extend the one-dimensional construction of the snapping-out Brownian motion to higher dimensions. In dimension one, the interface reduces to a single point and the notation $0^\pm$ distinguishes the two possible limits at the origin, see \cite{Lejay}. In higher dimensions, this role will be  played by a codimension-one surface, as we shall see.

\subsection{The extended state space \texorpdfstring{$\bb G$}{G}}

Let $\Sigma\subset\mathbb{R}^d$ be a bounded open connected set with boundary $\Lambda:=\partial\Sigma$. Assume that $\Lambda$ is a connected compact $C^{3,\beta}$ hypersurface for some $\beta\in(0,1)$, meaning that its local parametrizations are three times continuously differentiable and their third derivatives are $\beta$-Hölder continuous.

\begin{figure}[H]
    \centering
    \begin{tikzpicture}[scale=1.45, line cap=round, line join=round, >=Stealth]
        \def\membrane{(-2.4,0.1) .. controls (-2.45,1.1) and (-1.5,1.7) .. (-0.5,1.45)
            .. controls (0.1,1.28) and (0.9,1.42) .. (1.6,1)
            .. controls (2.3,0.58) and (2.3,-0.4) .. (1.65,-0.9)
            .. controls (1,-1.4) and (0.45,-0.85) .. (-0.3,-1.1)
            .. controls (-1.05,-1.35) and (-2.35,-1) .. (-2.4,0.1) -- cycle}
        \fill[blue!6] \membrane;
        \draw[blue!45!black, line width=0.9pt] \membrane;
        \node at (-0.45,0.25) {$\Sigma^- = \Sigma$};
        \node[font=\small] at (-0.45,-0.2) {$\rho<0$};
        
        \begin{scope}[xshift=-3cm, yshift=-1.8cm]
        \node at (-1.35,2.05) {$\Sigma^+ = \mathbb{R}^d\setminus\overline{\Sigma}$};
        \node[font=\small] at (-1.35,1.65) {$\rho>0$};
        \end{scope}

       	\coordinate (u) at (0.6,1.3);
       \draw[->, line width=0.65pt] (u) -- ++({0.2/sqrt(1.36)},{1/sqrt(1.36)}) node[above right] {$\vec{\eta}(u)$};
       \fill (u) circle (1.5pt);
       \node[below left, inner sep=4pt] at (u) {$u$};
        \node[anchor=west] (boundary) at (1.9,-0.65) {$\Lambda=\partial\Sigma$};
    \end{tikzpicture}
    \caption{The membrane $\Lambda$, the regions $\Sigma^-$ and $\Sigma^+$, and the outward unit normal $\vec{\eta}(u)$.}
    \label{fig:membrane_geometry}
\end{figure}
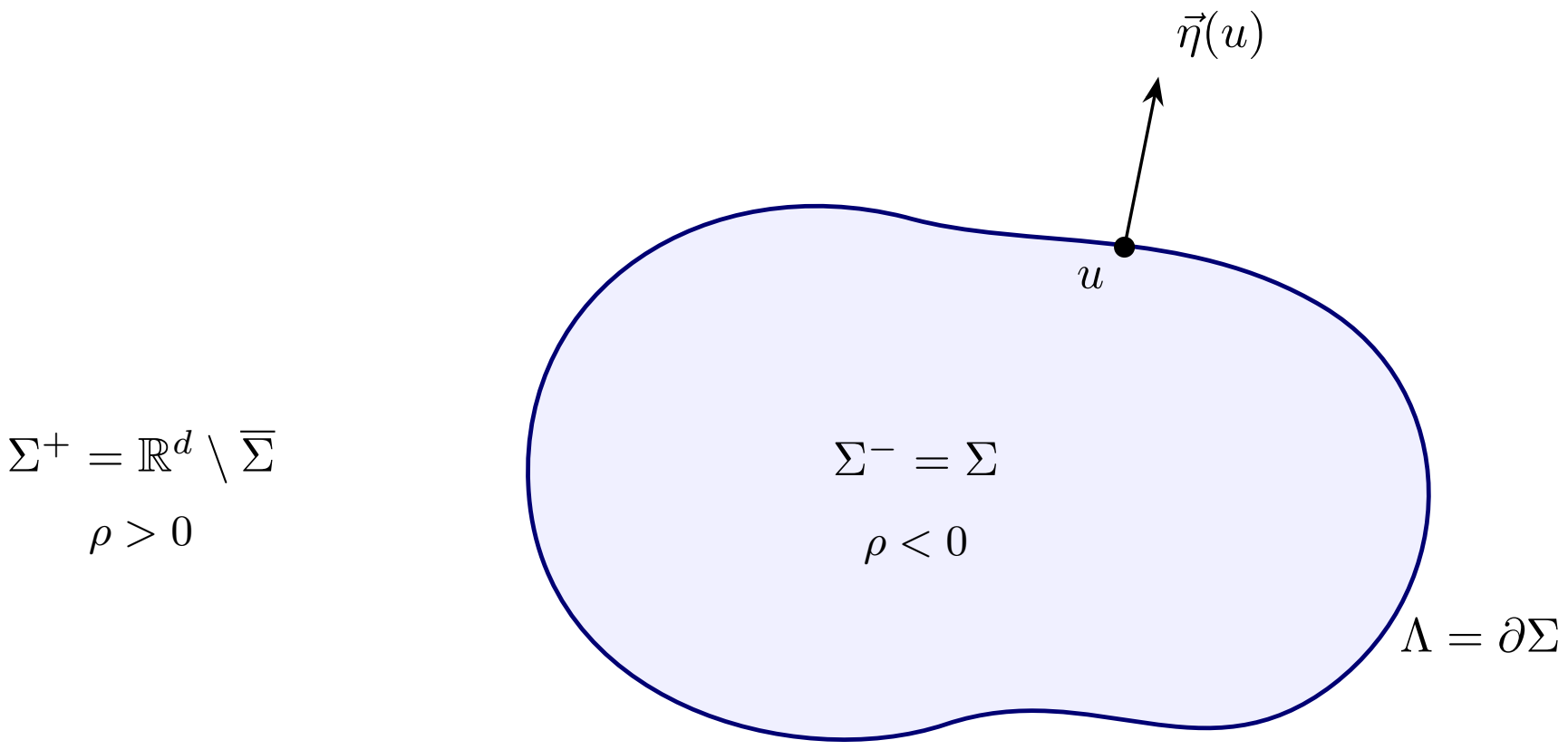

Then $\mathbb{R}^d\setminus\Lambda$ has two connected components, the bounded interior $\Sigma^-$ and the unbounded exterior $\Sigma^+$, given by
\begin{equation*}
    \Sigma^- \;:=\; \Sigma, \qquad \Sigma^+ \;:=\; \mathbb{R}^d\setminus\overline{\Sigma}.
\end{equation*}
Define the signed-distance function $\rho:\bb{R}^d\to\bb{R}$ by
\begin{equation*}
    \rho(x) \;:=\; \begin{cases} \distR(x,\Lambda), & x\in\Sigma^+,\\ 0, & x\in\Lambda,\\ -\distR(x,\Lambda), & x\in\Sigma^-. \end{cases}
\end{equation*}
It follows from the regularity assumptions on $\Lambda$, there exists some $r_0>0$ such that $\rho$ is of class $C^{3,\beta}$ on the closure of the tubular neighbourhood $U_{r_0}$, where
\begin{equation}\label{eq:tubular}
    U_r \;:=\; \big\{x\in\bb{R}^d:\distR(x,\Lambda)<r\big\}, \qquad r>0.
\end{equation}
In addition, we can without loss of generality assume that $r_0$ is chosen such that $\rho$ has a finite $C^{3,\beta}(\overline{U}_{r_0})$-norm.
See Figure~\ref{fig:membrane_geometry} for an illustration of our setup.
Moreover, the unit normal vector at $u\in\Lambda$ pointing outwards from $\Sigma$ is given by $\vec{\eta}(u)=\nabla\rho(u)$, see Appendix~\ref{app:differential_geometry} for further details.

Motivated by the notation $0^\pm$ in the one-dimensional setting, see~\cite{EFS2020,Lejay}, we introduce two abstract copies of the membrane $\Lambda$, denoted by $\Lambda^-$ and $\Lambda^+$. These copies distinguish the two possible ways of approaching the interface, namely from $\Sigma^-$ and $\Sigma^+$, respectively.

For each $u\in\Lambda$, we denote its copies in $\Lambda^-$ and $\Lambda^+$ by $u^-$ and $u^+$, respectively. We then define the extended state space by 
\begin{equation}\label{eq:defG}
    \mathbb{G} \;:=\; \big(\Sigma^-\cup\Lambda^-\big) \cup \big(\Sigma^+\cup\Lambda^+\big).
\end{equation}

Let $\pi:\bb{G}\to\bb{R}^d$ be the spatial projection, defined by $\pi(z)=z$ for $z\in\Sigma^-\cup\Sigma^+$ and $\pi(u^\pm)=u$ for $u\in\Lambda$. We also define the side function $\varsigma:\bb{G}\to\{-1,1\}$ by
\begin{equation}\label{eq:sigma}
\varsigma(z) \;:=\; 
\begin{cases} 
	-1, & z\in\Sigma^-\cup\Lambda^-,\\ 
	1, & z\in\Sigma^+\cup\Lambda^+. 
\end{cases}
\end{equation}
We equip $\bb{G}$ with the topology induced by the metric
\begin{equation*}
    d_{\bb{G}}(z,w) \;:=\; \distR(\pi(z),\pi(w)) \;+\; \one\{\varsigma(z)\neq\varsigma(w)\}, \qquad z,w\in\bb{G}.
\end{equation*}
On each component $\Sigma^\pm\cup\Lambda^\pm$, the metric agrees with the Euclidean distance under the identification given by $\pi$, while points on different components are at distance at least one. Thus, $\pi$ restricts to a homeomorphism from $\Sigma^\pm\cup\Lambda^\pm$ onto $\overline{\Sigma^\pm}$. In particular,
\begin{equation*}
    \overline{\Sigma^\pm}^{\,\bb{G}} \;=\; \Sigma^\pm\cup\Lambda^\pm.
\end{equation*}
For a sequence $(x_n)_{n \in \mathbb{N}}$ with $x_n\in\Sigma^\pm$ for all $n\in \mathbb{N}$ and $u\in\Lambda$, convergence of $(x_n)_{n \in \mathbb{N}}$ to $u^\pm$ in $\bb{G}$ is therefore equivalent to convergence of $x_n$ to $u$ in $\bb{R}^d$.

\subsection{Function spaces}
We now recall some  classical function spaces and define some others specific to our work. Given an open set $\Omega\subset\bb{R}^d$ and an integer $k\geq0$, we denote by $\mc{C}^k(\Omega)$ the space of functions $f$ whose partial derivatives up to order $k$ exist and are continuous in $\Omega$. We further denote by $\mc{C}^\infty(\Omega)$ the space of infinitely differentiable functions on $\Omega$. 
Let $\beta\in(0,1)$. We denote by $\mc{C}^{k,\beta}(\Omega)$ the subspace of $\mc{C}^k(\Omega)$ formed by functions whose derivatives of order $k$ are Hölder continuous with exponent $\beta$ in $\Omega$. More precisely, $f\in\mc{C}^{k,\beta}(\Omega)$ if there exists a constant $C<\infty$ such that for every multiindex $\gamma = (\gamma_1, \dots, \gamma_j)$,
\begin{equation*}
	|D^\gamma f(x)-D^\gamma f(y)|\leq C|x-y|^\beta,\qquad x,y\in\Omega,\qquad |\gamma| \;=\; k,
\end{equation*}
where each $\gamma_j$ is a positive integer and by $|\gamma|$ we mean $\sum_i \gamma_i$. Equivalently, the Hölder seminorm
\begin{equation*}
	[D^\gamma f]_{\mc{C}^{0,\beta}(\Omega)}:=\sup_{\substack{x,y\in\Omega\\x\neq y}}\frac{|D^\gamma f(x)-D^\gamma f(y)|}{|x-y|^\beta}
\end{equation*}
is finite for every multi-index $\gamma$ with $|\gamma|=k$. 
We also denote by $\mc{C}^{k,\beta}_{\mathrm{loc}}(\Omega)$ the subspace of $\mc{C}^k(\Omega)$ formed by functions whose derivatives of order $k$ are locally Hölder continuous with exponent $\beta$. Namely, $f\in\mc{C}^{k,\beta}_{\mathrm{loc}}(\Omega)$ if, for every compact set $K\subset\Omega$, there exists a constant $C_K<\infty$ such that
\begin{equation}\label{eq:Holder}
	|D^\gamma f(x) \;-\; D^\gamma f(y)|\leq C_K|x-y|^\beta,\qquad x,y\in K,\qquad |\gamma| \;=\; k.
\end{equation}
In particular, $\mc{C}^{k,\beta}(\Omega)\subset\mc{C}^{k,\beta}_{\mathrm{loc}}(\Omega)$. 
Whenever $A$ is the closure of an open set $\Omega$, the spaces $\mc{C}^k(A)$, $\mc{C}^{k,\beta}(A)$, and $\mc{C}^\infty(A)$ are understood in the usual sense up to the boundary. Namely, the corresponding derivatives in $\Omega$ are required to admit continuous extensions to $A$. In the case of $\mc{C}^{k,\beta}(A)$, we additionally require that, for every multi-index $\gamma$ with $|\gamma|=k$,
\begin{equation*}
	\sup_{\substack{x,y\in A\\x\neq y}}\frac{|D^\gamma f(x)-D^\gamma f(y)|}{|x-y|^\beta}<\infty.
\end{equation*}

Given a function $f:A\to\mathbb{R}$, we define its support by $\operatorname{supp}(f) := \overline{\{x\in A:f(x)\neq 0\}}$,
where the closure is taken over $A$. For $k\in \bb N\cup\{\infty\}$ we denote by $\mc{C}_{\mathrm{c}}^k(A)$ the subspace of $\mc{C}^k(A)$ formed by functions with compact support in $A$. Analogously, $\mc{C}_{\mathrm{c}}^{k,\beta}(A)$ denotes the subspace of $\mc{C}^{k,\beta}(A)$ formed by functions with compact support in $A$. We abbreviate
\begin{equation*}
	\mc{C}_{\mathrm{c}}(A):=\mc{C}_{\mathrm{c}}^0(A)\,.
\end{equation*}

Since the state space $\bb{G}$ contains two abstract copies of the interface $\Lambda$, functions on $\bb{G}$ have to be understood side by side. Given a function $f:\bb{G}\to\mathbb{R}$, we write $f=(f^+,f^-)$, where
\begin{equation*}
	f^+:=f|_{\Sigma^+\cup\Lambda^+}\qquad\text{and}\qquad f^-:=f|_{\Sigma^-\cup\Lambda^-}.
\end{equation*}
Thus, for $k\geq 0$, we define $\mc{C}^k(\bb{G})$ as the space of functions $f:\bb{G}\to\mathbb{R}$ such that $f^\pm$ are $k$-times continuously differentiable up to the corresponding side of the interface. Analogously, we define $\mc{C}^{k,\beta}(\bb{G})$ by requiring
\begin{equation*}
	f^\pm\in\mc{C}^{k,\beta}(\Sigma^\pm\cup\Lambda^\pm).
\end{equation*}
We also define $\mc{C}_{\mathrm{c}}^k(\bb{G})$, $\mc{C}_{\mathrm{c}}^{k,\beta}(\bb{G})$, and $\mc{C}_{\mathrm{c}}^\infty(\bb{G})$ as the corresponding subspaces formed by functions with compact support in $\bb{G}$. Denote by $\mc{C}_0(\bb{G})$ the space of continuous functions $f:\bb{G}\to\mathbb{R}$ such that $f^+$ vanishes at infinity in the exterior component $\Sigma^+$, that is,
\begin{equation*}
	\lim_{|x|\to\infty:\,x\in\Sigma^+}f^+(x)=0.
\end{equation*}
Finally, for $k\geq 1$, we define $\mc{C}_0^k(\bb{G})$ as the space of functions $f\in\mc{C}^k(\bb{G})$ such that $f^+$ and all its derivatives up to order $k$ vanish at infinity in $\Sigma^+$. More precisely,
\begin{equation*}
	\lim_{|x|\to\infty:\,x\in\Sigma^+}D^\gamma f^+(x)=0,\qquad |\gamma|\leq k.
\end{equation*}

\subsection{The operator \texorpdfstring{$\mathscr{L}_\Lambda$}{L}}
We now define an operator which will turn out to be the generator of a process that will be referred to as the \textit{$d$-dimensional snapping-out Brownian motion}. To that end we first fix the following notation. Given a function $f:\bb G\to\bb R$, $u\in \Lambda$, and $\alpha>0$, we write
	\begin{equation}\label{def:Averager}
	\alpha[f](u) \;:=\; \alpha \big[f^+(u^+) \;-\; f^-(u^-)\big] \in \bb{R}\,. 
\end{equation}
With that notation at hand we have the following definition.
\begin{definition}\rm\label{def:operator}
We define $\mathscr{L}_\Lambda : \mf{D}(\mathscr{L}_\Lambda) \subset \mc{C}_0(\bb{G}) \to \mc{C}_0(\bb{G})$ by
\begin{equation}\label{def:GeneratorContiuum}
	\mathscr{L}_\Lambda f(x) \;:=\; \pfrac{1}{2}\Delta f(x)\,, \qquad x \in \bb{R}^d\setminus\Lambda\,,
\end{equation}
where the domain $\mf{D}(\mathscr{L}_\Lambda)$ is defined as the subset of  $\mc{C}_0^2(\bb{G})$ whose elements additionally satisfy
\begin{enumerate}
	\item \textit{The flux across the interface does not depend on the side of the approach.} That is, for each $u \in \Lambda$, it holds that
	\begin{equation}\label{def:eqop2}
		\ip{\nabla f^+(u^+)}{\vec{\eta}(u)} \;=\; \ip{\nabla f^-(u^-)}{\vec{\eta}(u)}\,.
	\end{equation}
	\item \textit{The flux across the interface is proportional to the jump at the interface and depends on the geometry of $\Lambda$.} That is, for each $u \in \Lambda$, it holds that
	\begin{equation}\label{def:eqop3}
		\ip{\nabla f^\pm(u^\pm)}{\vec{\eta}(u)} \;=\; \alpha[f](u)\,.
	\end{equation}
\end{enumerate}
\end{definition}
We are now in a position to state our first main result.

\begin{mainthm}\label{thm:generator} 
Recall that $\Lambda$ is a connected compact $\mc{C}^{3,\beta}$ hypersurface of $\mathbb{R}^d$, for some $\beta\in(0,1)$ and $d\geq 2$.
Then the closure of the operator $\mathscr{L}_\Lambda$ is an infinitesimal generator of a Feller process on the state space $\mathbb{G}$, to which we refer as $d$-dimensional snapping-out Brownian motion.
\end{mainthm}
\begin{remark}
We do not know whether the assumption that $\Lambda$ is of class $\mc C^{3,\beta}$ is optimal, and we leave this as an open problem. However, since the unit normal vector $\eta$ is given by the gradient of the signed distance function, this assumption ensures that $\eta\in\mc C^{2,\beta}$. The unit normal vector enters the definition of the second-order differential operator $\mc L_\Lambda$ through~\eqref{def:eqop3}, and its regularity is crucial for the proof of Lemma~\ref{lem:dense}.
\end{remark}
\begin{remark}
For the proof of the above result the main analytic step is to solve the resolvent equation in the domain of $\mathcal{L}_\Lambda$. Writing $\nu^-=\eta$ and $\nu^+=-\eta$ for the outward normals, the boundary condition becomes
	\begin{equation*}
		\partial_{\nu^\pm}g^\pm(u^\pm)+\alpha g^\pm(u^\pm)
		=\alpha g^\mp(u^\mp),\qquad u\in\Lambda.
	\end{equation*}
	The boundary datum in each Robin problem is therefore the trace of the unknown solution on the opposite side. We first construct a weak solution through Lax-Milgram. We then bootstrap the regularity of the two components together, using trace estimates and Robin regularity to obtain $\mc{C}^{2,\beta}$ regularity up to the membrane. Combined with density and dissipativity, this resolvent construction yields the generator assertion through the Hille--Yosida theorem.
\end{remark}

\subsection{The random walk with a semipermeable membrane}

We now introduce the microscopic counterpart of the model, which will approximate the $d$-dimensional snapping-out Brownian motion in the scaling limit. We consider a lazy discrete-time random walk on $\bb{Z}^d$ interacting with a slow membrane located along the discrete approximation of the interface $\Lambda=\p\Sigma$. The idea is that the transition probabilities over the membrane are reduced, whereas away from the membrane the random walk behaves as a simple random walk. 

Fix $N\in \bb N$ and assume without loss of generality that $N^{-1}\bb{Z}^d\cap\Lambda=\varnothing$ and $\tfrac{\alpha}{N}\leq1$ for $\alpha>0$ from \eqref{def:Averager}. For each $x\in\bb{Z}^d$, define the set of crossing directions by
\begin{equation} \label{def:Cross}
    \mathrm{Cross}_{N}(x) \;:=\; \big\{v\in\{\pm\vec e_1,\ldots,\pm\vec e_d\}:\rho(N^{-1} x)\rho(N^{-1}(x+v))<0\big\}, \qquad m_{N}(x) \;:=\; |\mathrm{Cross}_{N}(x)|.
\end{equation}
For $v\in\{\pm\vec e_1,\ldots,\pm\vec e_d\}$, let $j(v)$ be the unique coordinate index such that $v\in\{\vec e_{j(v)},-\vec e_{j(v)}\}$. For each $v\in\mathrm{Cross}_{N}(x)$, let $u_v$ be the first point at which the segment from $N^{-1} x$ to $N^{-1}(x+v)$ meets $\Lambda$. More precisely, set
\begin{equation*}
    t_v \;:=\; \min\big\{t\in[0,1]:N^{-1}(x+tv)\in\Lambda\big\}, \qquad u_v \;:=\; N^{-1}(x+t_vv).
\end{equation*}
We define the transition weights by
\begin{equation}\label{eq:weights}
\begin{split}
&\gamma^{N}_{x,x+v} \;:=\;\\
& \begin{cases}
	1, & m_{N}(x)=0, \vspace{5pt}\\
	(m_{N}(x))^{-1}\tfrac{\alpha}{N}, & m_{N}(x)\geq1\text{ and }v\in\mathrm{Cross}_{N}(x),\vspace{5pt}\\
	|\eta_{j(v)}(u_{-v})|, & m_{N}(x)\geq1\text{ and }-v\in\mathrm{Cross}_{N}(x), v\notin\mathrm{Cross}_{N}(x),	\vspace{5pt}\\
		1 - (-\operatorname{sgn}(\rho({N^{-1}} x))\ip{\nabla\rho({N^{-1}} x)}{v})_+, & m_{N}(x)\geq1\text{ and }v,-v\notin\mathrm{Cross}_{N}(x).
\end{cases}	
\end{split}	
\end{equation}
Here, $\eta_j(u)$ denotes the $j$-th coordinate of the outward unit normal vector at $u\in\Lambda$. 
Given the above weights we define transition probabilities via
\begin{equation*}
	p_{N}(x,x\pm \vec{e}_j) \;:=\; \pfrac{1}{2d}\gamma_{x,x\pm \vec{e}_j}^{N}, \qquad j=1,\ldots,d\,,
\end{equation*}
and
\begin{equation*}
	p_{N}(x,x) \;:=\; 1 \;-\; \sum_{j=1}^d p_{N}(x,x+\vec{e}_j) \;-\; \sum_{j=1}^d p_{N}(x,x-\vec{e}_j)\,.
\end{equation*}
All other transition probabilities are set equal to zero. Notice that, away from the membrane, $\gamma_{x,x\pm \vec{e}_j}^{N}=1$ for every $j$, and hence
\begin{equation*}
	p_{N}(x,x\pm \vec{e}_j)=\frac{1}{2d}\,, \qquad p_{N}(x,x)=0.
\end{equation*}
Near the membrane, the probabilities of crossing edges are reduced and the weights of jumps remaining on the same side are adjusted, and the remaining probability is assigned to the holding probability $p_{N}(x,x)$. In the following, our main task is to verify that the above transition probabilities indeed form the discrete counter-part to the Feller process from Theorem~\ref{thm:generator},

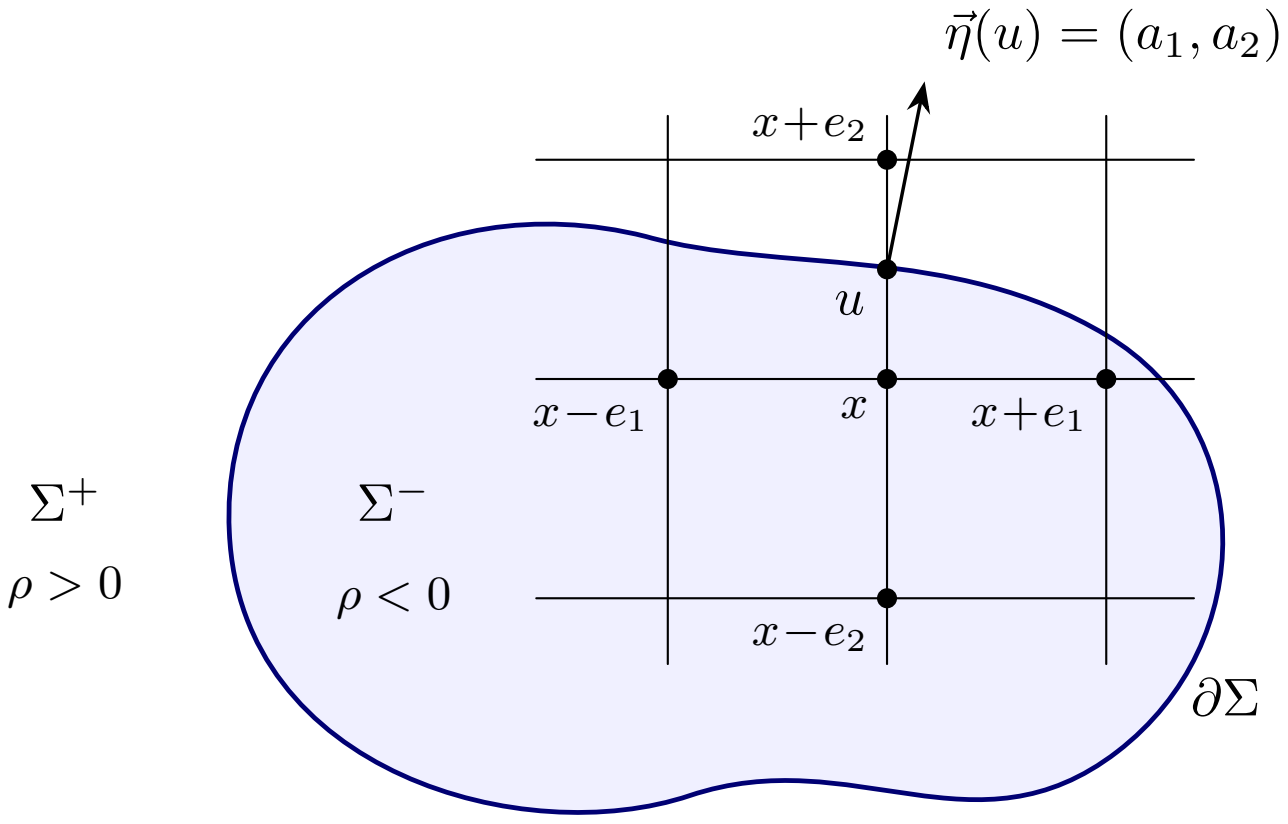
\begin{figure}[!htbp]
	\centering
	\begin{tikzpicture}[scale=1.45, line cap=round, line join=round, >=Stealth]
		\def\membrane{(-2.4,0.1) .. controls (-2.45,1.1) and (-1.5,1.7) .. (-0.5,1.45)
			.. controls (0.1,1.28) and (0.9,1.42) .. (1.6,1)
			.. controls (2.3,0.58) and (2.3,-0.4) .. (1.65,-0.9)
			.. controls (1,-1.4) and (0.45,-0.85) .. (-0.3,-1.1)
			.. controls (-1.05,-1.35) and (-2.35,-1) .. (-2.4,0.1) -- cycle}
		\fill[blue!6] \membrane;
		\draw[blue!45!black, line width=0.9pt] \membrane;
		
		\begin{scope}[xshift=-1.2cm, yshift= 0cm]
			\node at (-0.45,0.25) {$ \Sigma^-$};
			\node[font=\small] at (-0.45,-0.2) {$\rho<0$};
		\end{scope}

		\begin{scope}[xshift=-1.8cm, yshift=-1.8cm]
			\node at (-1.35,2.05) {$ \Sigma^+$};
			\node[font=\small] at (-1.35,1.65) {$\rho>0$};
		\end{scope}

		\begin{scope}[yshift=-0.5cm]
			\draw (1.6, 0) -- (1.6,2.5);
			\draw (0.6, 0) -- (0.6,2.5);
			\draw (-0.4, 0) -- (-0.4,2.5);
			\draw (-1,0.3) -- (2,0.3);
			\draw (-1,1.3) -- (2,1.3);
			\draw (-1,2.3) -- (2,2.3);
			
			\fill (0.6,2.3) circle (1.3pt) node[anchor = south east]{\small $x\!+\!e_2$};
			\fill (0.6,0.3) circle (1.3pt) node[anchor = north east]{\small $x\!-\!e_2$};
			\fill (-0.4,1.3) circle (1.3pt) node[anchor = north east]{\small $x\!-\!e_1$};
			\fill (1.6,1.3) circle (1.3pt) node[anchor = north east]{\small $x\!+\!e_1$};
				\fill (0.6,1.3) circle (1.3pt) node[anchor = north east]{\small $x$};
		\end{scope}

			\coordinate (u) at (0.6,1.3);
			\draw[->, line width=0.65pt] (u) -- ++({0.2/sqrt(1.36)},{1/sqrt(1.36)}) node[above right] {$\vec{\eta}(u) = (a_1,a_2)$};
			\fill (u) circle (1.3pt);
			\node[below left, inner sep=4pt] at (u) {$u$};

		\node[anchor=west] (boundary) at (1.9,-0.65) {$\partial\Sigma$};

	\end{tikzpicture}
	\caption{Illustration of transitions rates, where $N=1$ for simplicity. In the picture above, the transition rates are $\gamma^N_{x,x+e_2} = \frac{\alpha}{N}$, $\gamma^N_{x,x-e_2} = |a_2|$,
	$\gamma^N_{x,x+e_1} = \<\nabla \rho(x), e_1\>$, and $\gamma^N_{x,x-e_1} = 1$.}
	\label{fig:transition_rates}
\end{figure}

\begin{remark}
For all $N$ sufficiently large, the transition probabilities above define a discrete-time Markov chain. Indeed, if $m_{N}(x)=0$, every nearest-neighbor weight equals one, and hence $p_{N}(x,x)=0$. If $m_{N}(x)\geq1$, then for all $N$ sufficiently large $N^{-1} x\in U_{r_0}$  and $\|\nabla\rho(N^{-1} x)\|=1$. Consequently, for every $v\in\{\pm\vec e_1,\ldots,\pm\vec e_d\}$,
\begin{equation*}
    0 \;\leq\; 1-\max\{0,-\operatorname{sgn}(\rho(N^{-1} x))\ip{\nabla\rho(N^{-1} x)}{v}\} \;\leq\; 1.
\end{equation*}
The weights involving the normal coordinates also belong to $[0,1]$, since $|\eta_j(u)|\leq1$. Thus, all transition weights are nonnegative, the crossing weights sum to $\tfrac{\alpha}{N}$, and each remaining weight is at most one. Therefore, since $\tfrac{\alpha}{N}\leq1$,
\begin{equation*}
    \sum_{v\in\{\pm\vec e_1,\ldots,\pm\vec e_d\}}\gamma^{N}_{x,x+v} \;\leq\; \tfrac{\alpha}{N}+2d-m_{N}(x) \;\leq\; 2d.
\end{equation*}
Consequently, $p_{N}(x,x)\geq0$, and the transition probabilities sum to one by construction.
\end{remark}
\begin{remark}\label{rem:rates}\rm The definition of $\gamma$ is such that the walk feels the interface, both by suppressing crossings and by adapting near-interface jumps to the local geometry of $\Lambda$. Indeed, if the jump from $N^{-1} x$ to $N^{-1}(x+v)$ crosses the surface then the transition rate is of order $\tfrac{\alpha}{N}$, so that crossings are rare. If $N^{-1} x$ is in an immediate neighborhood of the surface but the jump to $N^{-1}(x+v)$ does not cross it then the local geometry of $\Lambda$ comes to play. This is what the third and fourth case account for. In the third case, i.e., if the jumps towards $N^{-1}(x-v)$ crosses $\Lambda$, then if the axis spanned by $e_{j(v)}$ is almost parallel to the outward normal vector $\eta(u_{-v})$, the walk can jump to $N^{-1}(x+v)$ with a transition weight of almost one, while if the axis spanned by $e_{j(v)}$ is almost tangent to $\Lambda$ the jump receives almost no weight. In the fourth case, a natural proxy for the outward normal is given by $\nabla\rho(N^{-1} x)$. Note that $\nabla\rho (N^{-1} x)$ points to the direction of the steepest increase of $\rho$,  so that $-\operatorname{sgn}(\rho(N^{-1} x))\nabla\rho(N^{-1} x)$ points towards $\Lambda$. One then sees that jumps away from the surface are left unpenalised, whereas those towards the surface are discouraged, the more so the closer they are to being antiparallel to $\eta$.
	
	\end{remark}

We denote the resulting discrete-time Markov chain by $X^{N}$. Its discrete generator is
\begin{equation*}
	\msf{L}_{N} f(x) \;:=\; \sum_{y\in\bb{Z}^d}p_{N}(x,y)\big(f(y)-f(x)\big).
\end{equation*}
Equivalently,
\begin{equation}\label{eq:generator}
	\msf{L}_{N} f(x) \;=\; \sum_{j=1}^d\big[ p_{N}(x,x+\vec{e}_j)\nabla_{x+\vec{e}_j}\f{x} \;+\; p_{N}(x,x-\vec{e}_j)\nabla_{x-\vec{e}_j}\f{x}\big],
\end{equation}
where $\nabla_y\f{x}:=\f{y}-\f{x}$. The holding term does not appear in the last expression because it contributes $p_{N}(x,x)(f(x)-f(x))=0$.
\begin{figure}[!htbp]
	\centering
	\includegraphics[scale=0.25]{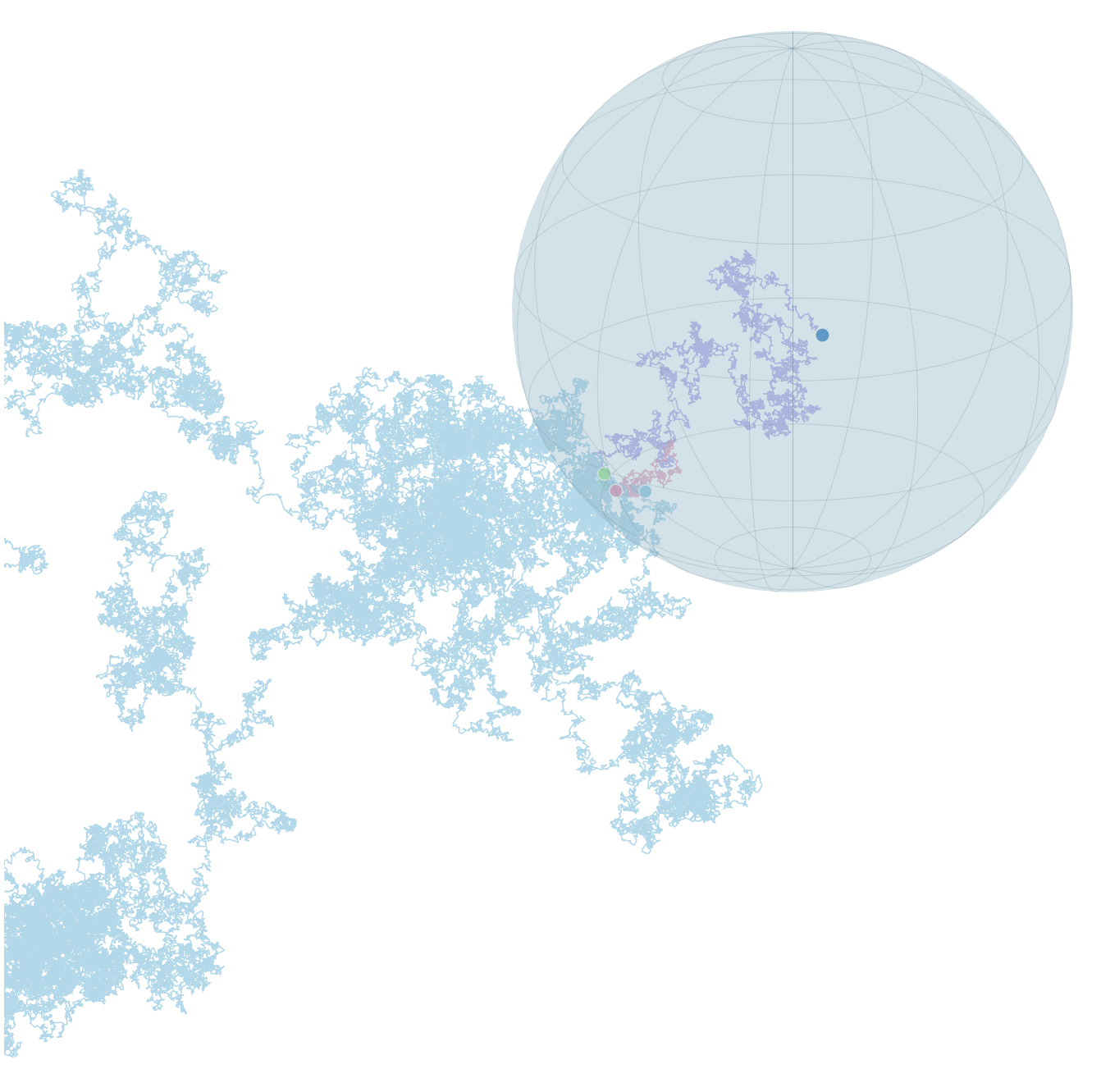}
	\caption{Random walk with slow membrane in three dimensions. Each time the walk crosses the boundary of the ball, entering or leaving it, a colored dot marks the crossing.}
	\label{fig:SMRW}
\end{figure}

\begin{remark}\rm
Figure~\ref{fig:SMRW} shows a simulated trajectory of the random walk with a spherical membrane. The color changes whenever the walk crosses the membrane, marking successive portions of the trajectory between crossings. The simulation was generated using a Python script available on GitHub; see~\cite{githubSMRW}.
\end{remark}

\subsection{Functional CLT}

We now introduce the macroscopic process obtained from the microscopic chain $X^{N}$ by diffusive scaling. Define $\bb{Z}^d_{N} := \{N^{-1} x: x \in \bb{Z}^d\}$. In order to preserve, at the discrete level, the information concerning the side of the membrane on which the walk lies, we define the embedding $\iota_{N}:\bb{Z}_{N}^d\to\bb{G}$ via
\begin{equation*}
	\iota_{N}(z) \;:=
	\begin{cases}
		z^+,&z\in\bb{Z}_{N}^d\cap\Sigma^+,\\
		z^-,&z\in\bb{Z}_{N}^d\cap\Sigma^-.
	\end{cases}
\end{equation*}
We then define the rescaled process $B^{N} := \{B_t^{N}:t\geq0\}$ by setting
\begin{equation}\label{eq:rescaledRW}
	B_t^{N} \;:=\; \iota_{N}\left(N^{-1} X_{\lfloor dN^2t\rfloor}^{N}\right).
\end{equation}
Thus $B^{N}$ takes values in the discrete subset $\bb{G}_{N}:=\iota_{N}(\bb{Z}_{N}^d)$ of $\bb{G}$ and has càdlàg, piecewise constant paths. Furthermore, it is noteworthy that the process $B^{N}$ is a discrete-time Markov chain with generator 
\begin{equation}\label{def:RescaledGenerator}
\mc{L}_N := dN^2\msf{L}_{N} ,     
\end{equation}
 where $\msf{L}_{N}$ is the discrete generator of $X^{N}$ defined in~\eqref{eq:generator}.

We are now in position to state our main result, which establishes the convergence of the rescaled random walk $B^{N}$ to the snapping-out Brownian motion $B$ in the scaling limit $N\to \infty$.
\begin{mainthm}\label{thm:scaling-limit}
Let $x_N\in\bb{G}_N$ and $x\in\bb{G}$ be such that
$x_N \longrightarrow x$
in $\bb{G}$, and let $B^N$ start from $x_N$. Then, for every $T>0$,
\begin{equation}\label{eq:main-scaling-limit}
	B^N \;\Longrightarrow\;B
\end{equation}
in the Skorokhod space $D([0,T];\bb{G})$ equipped with the $J_1$ topology, where $B$ is the Feller process associated with $\mathscr{L}_\Lambda$ starting from $x$, constructed in Theorem \ref{thm:generator}.  
\end{mainthm}

\section{The operator \texorpdfstring{$\mathscr{L}_\Lambda$}{L Lambda} is an infinitesimal generator of a Feller process}\label{sec:3}

\subsection{Properties of the operator \texorpdfstring{$\mathscr{L}_\Lambda$}{L Lambda}}

To prove Theorem~\ref{thm:generator}, we use the
Lumer--Phillips generation criterion  in the form stated in \cite[Chapter 1, Theorem 2.12, page 16]{EK} (note that Lumer--Phillips is a corollary of Hille-Yosida theorem). We first establish that $\mathscr{L}_\Lambda$ is densely defined and dissipative. We then state the solvability result for the resolvent equation, which implies that the range of $\lambda-\mathscr{L}_\Lambda$ is dense in $\mc{C}_0(\bb{G})$ for every $\lambda>0$. The proof of this solvability result is given in the next subsection.

\begin{lemma}\label{lem:dense}
Assume that $\Lambda\in C^{3,\beta}$ for some $\beta>0$. It holds that	$\mf{D}(\mathscr{L}_\Lambda)$ is dense in $\mc{C}_0(\bb{G})$.
\end{lemma}
\begin{proof}
 It  suffices to approximate every $f\in\mc C_0^3(\bb G)$ by elements of $\mf D(\mathscr L_\Lambda)$. Fix $f\in\mc C_0^3(\bb G)$ and $\delta>0$. Recall \eqref{eq:tubular}. For each $n\in\bb N$ such that $\tfrac1n <\delta$, consider a smooth function $\rho_n:\bb R^d\to[0,1]$ obtained from a partition of unity subordinate to the open covering
\begin{equation*}
	\big\{U_{1/n},\bb R^d\setminus\overline{U_{1/(2n)}}\big\}\,.
\end{equation*}
In particular,
\begin{equation*}
	\operatorname{supp}(\rho_n)\subset U_{1/n} \qquad\text{and}\qquad \rho_n\equiv1\text{ on }U_{1/(2n)}.
\end{equation*}
Recall that $\rho$ denotes the signed distance to $\Lambda$, which is positive in $\Sigma^+$ and negative in $\Sigma^-$, that $\pi:U_\delta\to\Lambda$ denotes the normal projection, and, as we shall verify in Proposition~\ref{prop:differential_geometry}, that $\nabla\rho(x)\to\vec\eta(u)$ as $x\to u^\pm$. For $u\in\Lambda$, recall $\alpha[f]$ from \eqref{def:Averager}, and define
\begin{equation*}
	\beta^\pm(u) \;:=\; \alpha[f](u) \;-\; \lim_{x\to u^\pm}\ip{\nabla f^\pm(x)}{\vec\eta(u)}\,,\qquad u\in\Lambda,
\end{equation*}
We claim that  $\beta^\pm\in \mc C^2(\Lambda)$. Indeed, since $\Lambda\in \mc C^{3,\beta}$, one has  $\vec\eta\in \mc C^{2,\beta}(\Lambda)$. Moreover, as $f^\pm\in \mc C^3(\Sigma^\pm\cup\Lambda^\pm)$, the trace $u\mapsto\nabla f^\pm(u^\pm)$ is of class $\mc C^2(\Lambda)$, and $u\mapsto \alpha[f](u)$ is of class $\mc C^3(\Lambda)$. As a product of a $\mc C^2$ and a $\mc C^{2,\beta}$ function on $\Lambda$, $u\mapsto\ip{\nabla f^\pm(u^\pm)}{\vec\eta(u)}$ is of class $\mc C^2(\Lambda)$, whence
\begin{equation*}
	\beta^\pm \;=\; \alpha[f](\cdot) \;-\; \ip{\nabla f^\pm(\cdot^\pm)}{\vec\eta} \;\in\; C^2(\Lambda).
\end{equation*}	
Next, set $P^\pm:=\rho\cdot(\beta^\pm\circ\pi)$. We claim that $P^\pm\in \mc C^2$ up to $\Lambda$. Indeed, since $\rho\in C^{3,\beta}(U_\delta)$, we see that $\pi(x)=x-\rho(x)\nabla\rho(x)$ is of class $\mc C^{2,\beta}(U_\delta)$. As $\beta^\pm\in \mc C^2(\Lambda)$ and $\pi\in \mc C^{2,\beta}(U_\delta)\subset \mc C^2(U_\delta)$, their  composition $\beta^\pm\circ\pi$ is of class $\mc C^2(U_\delta)$. Moreover, as $\rho\in \mc C^{3,\beta}(U_\delta)\subset \mc C^2(U_\delta)$, the product $P^\pm=\rho\cdot(\beta^\pm\circ\pi)$ is of class $\mc C^2(U_\delta\cap\Sigma^\pm)$, up to $\Lambda^\pm$. We now extend it via $P^\pm(x)=0$ outside $U_\delta\cap\Sigma^\pm$. By construction $P^\pm(x)\to0$ as $x\to u^\pm\in\Lambda^\pm$. Setting $\kappa:=\sup_\Lambda\max(|\beta^+|,|\beta^-|)<\infty$, which is finite due to compactness of $\Lambda$, we have $|P^\pm(x)|\le\kappa\,|\rho(x)|$ in $U_\delta\cap\Sigma^\pm$. Moreover, by the product rule,
\begin{equation*}
	\nabla P^\pm(x) \;=\; \beta^\pm(\pi(x))\,\nabla\rho(x) \;+\; \rho(x)\,D[\beta^\pm\circ\pi](x),
\end{equation*}
and $D[\beta^\pm\circ\pi]$ is continuous, hence bounded on the compact set $\overline{U_{\delta/2}}$. Since $\rho(x)\to0$ and $\nabla\rho(x)\to\vec\eta(u)$ as $x\to u^\pm$ by Proposition~\ref{prop:differential_geometry}, it follows that
\begin{equation*}
	\lim_{x\to u^\pm}\nabla P^\pm(x) = \beta^\pm(u)\,\vec\eta(u)
\end{equation*}
and therefore
\begin{equation*}
    \lim_{x\to u^\pm}\ip{\nabla P^\pm(x)}{\vec\eta(u)} = \beta^\pm(u).
\end{equation*}
 Finally, set $f_n^\pm := f^\pm + \rho_n P^\pm$ which is an element of $\mc C_0^2(\bb G)$ by our above considerations. For each $n\in\bb N$, define $f_n := f_n^+ + f_n^-$. Since $\rho_n\equiv1$ in a neighborhood of $\Lambda$, $\nabla\rho_n\equiv0$ there. Moreover, since $P^\pm(x)\to0$ as $x\to u^\pm$, for every $u\in\Lambda$,
\begin{equation*}
	[f_n](u) \;=\; [f](u)\,.
\end{equation*}
Therefore, using the control of $ P^\pm$ at its boundary, 
\begin{align*}
	\lim_{x\to u^\pm}\ip{\nabla f_n^\pm(x)}{\vec\eta(u)} \;&=\; \lim_{x\to u^\pm}\ip{\nabla f^\pm(x)}{\vec\eta(u)} \;+\; \beta^\pm(u) \;=\; \alpha[f](u) \;=\; \alpha\big(f_n^+(u^+)-f_n^-(u^-)\big).
\end{align*}
Since we have $f_n^\pm\in C^2(\Sigma^\pm\cup\Lambda^\pm)$, we get that $f_n\in\mathcal D(\mathscr L_\Lambda)$ for every $n$. Moreover, as $\rho_n$ is supported in $\{x:|\rho(x)|\le1/n\}$, the above considerations yield
\begin{equation*}
	\|f_n-f\|_\infty \;\le\; \sup_{|\rho(x)|\le1/n}\max\{|P^+(x)|,|P^-(x)|\} \;\le\; \frac{\kappa}{n} \;\xrightarrow[n\to\infty]{}\; 0.
\end{equation*}
This proves that $\mathcal D(\mathscr L_\Lambda)$ is dense in $\mathcal C_0(\bb G)$ as desired.
\end{proof}

\begin{lemma}\label{lem:dissipative}
The operator $(\mathscr{L}_\Lambda, \mf{D}(\mathscr{L}_\Lambda))$ is dissipative, that is, for every $\lambda > 0$ and for all $f \in \mf{D}(\mathscr{L}_\Lambda)$ it holds that
\begin{equation}\label{eq:dissipative}
	\| \lambda f \;-\; \mathscr{L}_\Lambda f \|_\infty \ge \lambda \|f\|_\infty
\end{equation}
in the uniform norm.
\end{lemma}
\begin{proof}
Fix $f\in\mf{D}(\mathscr{L}_\Lambda)$. Since $f\in\mc C_0(\bb G)$, there exists $x_0\in\bb G$ such that
\begin{equation*}
	|f(x_0)| \;=\; \|f\|_\infty.
\end{equation*}
Replacing $f$ by $-f$, if necessary, we may assume that
\begin{equation*}
	f(x_0) \;=\; \|f\|_\infty>0.
\end{equation*}
It suffices to prove that
\begin{equation}\label{eq:hessian-sign}
	\Delta f (x_0) \;\le\; 0 ,
\end{equation}
where at a point of $\Lambda^\pm$ the left-hand side is understood as the
corresponding one-sided limit, which exists because $\mathscr L_\Lambda f \in C_0(\bb G)$.
Indeed, provided \eqref{eq:hessian-sign},
\begin{equation*}
	\|\lambda f -  \mathscr L_\Lambda f\|_\infty
	\;\ge\; \bigl|\lambda f(x_0) - \tfrac12 \Delta f (x_0)\bigr|
	\;=\; \lambda f(x_0) - \tfrac12 \Delta f (x_0)
	\;\ge\; \lambda f(x_0) \;=\; \lambda\|f\|_\infty ,
\end{equation*}
which is \eqref{eq:dissipative}.
If $x_0 \in \Sigma^+ \cup \Sigma^-$, then $x_0$ is an interior maximum of a
$C^2$ function and \eqref{eq:hessian-sign} is immediate.

Now suppose that the maximum is attained at the boundary. Without loss of generality, assume that it is attained at $x_0\in\Lambda^+$. Since $x_0^+$ is a maximum point of $f$ on $\bb{G}$, we have
\begin{equation*}
	f^+(x_0^+) \;\geq\; f^-(x_0^-).
\end{equation*}
Therefore, by the boundary condition,
\begin{equation*}
	\ip{\nabla f^+(x_0^+)}{\vec\eta(x_0)} \;=\; \alpha\big[f^+(x_0^+) \;-\; f^-(x_0^-)\big] \;\geq\; 0.
\end{equation*}
On the other hand, since $\vec\eta(x_0)$ points into $\Sigma^+$ and $x_0^+$ is a maximum point of $f^+$ on $\Sigma^+\cup\Lambda^+$, we also have that
\begin{equation*}
	\ip{\nabla f^+(x_0^+)}{\vec\eta(x_0)} \;\leq\; 0\,,
\end{equation*}
and therefore
\begin{equation*}
	\ip{\nabla f^+(x_0^+)}{\vec\eta(x_0)} \;=\; 0\,.
\end{equation*}
Moreover, since $f^+|_{\Lambda^+}$ attains a maximum at $x_0^+$, all tangential derivatives vanish at $x_0^+$. Hence,
\begin{equation*}
	\ip{\nabla f^+(x_0^+)}{\vec\tau_i(x_0^+)} \;=\; 0,\qquad i=1,\ldots,d-1\,,
\end{equation*}
where with $\tau_i(x_0^+)$ we denote the $i$-th tangent vector at $x_0^+$ and $\{\tau_1(x_0), \ldots, \tau_{d-1}(x_0)\}$ is an orthonormal basis for the tangent space of $\Lambda^+$ at $x_0^+$, and consequently $\nabla f^+(x_0^+) = \vec{0}$.

To continue, define
the function
\begin{equation}\label{eq:radial-curve}
	g(r) \;:=\; f^+\bigl( x_0 + r\,\vec\eta(x_0) \bigr) , \qquad r \ge 0 \ \text{small},
\end{equation} 
Note that $g$ has a maximum in $x_0$, and thus $g'(0)=0$. Moreover,  $g(r) \le g(0)$ for $r\ge 0$ small; a second-order
Taylor expansion therefore yields
\begin{equation*}
	D^2 f^+(x_0^+)\bigl[\vec\eta(x_0),\vec\eta(x_0)\bigr] \;=\; g''(0) \;\le\; 0 .
\end{equation*}
For the tangential directions, fix $i \in \{1,\dots,d-1\}$ and let
$\psi_i : (-\varepsilon,\varepsilon) \to \Lambda$ be a $C^2$ curve with $\psi_i(0)=x_0$ and
$\psi_i'(0) = \vec\tau_i(x_0)$. The function $h_i := f^+ \circ \psi_i$ attains an interior
maximum at $0$, so $h_i''(0) \le 0$, while the chain rule and the above arguments give
\begin{equation*}
	h_i''(0)
	\;=\; D^2 f^+(x_0^+)\bigl[\vec\tau_i(x_0),\vec\tau_i(x_0)\bigr]
	+ \bigl\langle \nabla f^+(x_0^+) , \psi_i''(0) \bigr\rangle
	\;=\; D^2 f^+(x_0^+)\bigl[\vec\tau_i(x_0),\vec\tau_i(x_0)\bigr] .
\end{equation*}

To continue, note that the Laplacian is the trace of the Hessian, which may be computed in any orthonormal
basis of $\mathbb{R}^d$. Using the basis
$\{\vec\tau_1(x_0),\dots,\vec\tau_{d-1}(x_0),\vec\eta(x_0)\}$ and the above observations,
\begin{equation*}
	\Delta f^+(x_0^+)
	\;=\; \sum_{i=1}^{d-1} D^2 f^+(x_0^+)\bigl[\vec\tau_i(x_0),\vec\tau_i(x_0)\bigr]
	+ D^2 f^+(x_0^+)\bigl[\vec\eta(x_0),\vec\eta(x_0)\bigr]
	\;\le\; 0 ,
\end{equation*}
which is \eqref{eq:hessian-sign}. This finishes the proof. 
\end{proof}

Next, we study solutions to the resolvent equation with respect to $\mathscr{L}_\Lambda$.

\begin{proposition}\label{thm:resolvent}
For every $\lambda > 0$ and every $f \in \mc{C}_{\mathrm{c}}^{0,\beta}(\bb{G})$, there exists a unique $g \in \mf{D}(\mathscr{L}_\Lambda)$ satisfying
\begin{equation*}
	\big(\lambda \mc{Id} \;-\; \mathscr{L}_\Lambda\big) g \;=\; f\,.
\end{equation*}
More precisely, $g^\pm \in \mc{C}^{2,\beta}(\Sigma^\pm\cup\Lambda^\pm)$, and the identity
\begin{equation*}
	\lambda g^\pm \;-\; \frac{1}{2}\Delta g^\pm \;=\; f^\pm
\end{equation*}
holds pointwise in $\Sigma^\pm$. Moreover,  the transmission conditions of Definition~\ref{def:operator} hold pointwise on $\Lambda$, that is, for every $u \in \Lambda$,
\begin{equation*}
	\ip{\nabla g^+(u^+)}{\vec{\eta}(u)} \;=\; \ip{\nabla g^-(u^-)}{\vec{\eta}(u)} \;=\; \alpha[g](u)\,.
\end{equation*}
\end{proposition}

Since the range of $\lambda \mc{Id} - \mathscr{L}_\Lambda$ contains $\mc{C}_{\mathrm{c}}^{0,\beta}(\bb{G})$, which is dense in $\mc{C}_0(\bb{G})$, it yields the following straight-forward consequence of Proposition~\ref{thm:resolvent}.
\begin{corollary}\label{cor:resolvent}
For every $\lambda > 0$, it holds $	\overline{(\lambda \mc{Id} - \mathscr{L}_\Lambda)\mf{D}(\mathscr{L}_\Lambda)} = \mc{C}_0(\bb{G})$.
\end{corollary}

We are now in position to prove our first main result, Theorem~\ref{thm:generator}, assuming Proposition~\ref{thm:resolvent}.

\begin{proof}[Proof of Theorem~\ref{thm:generator}]
By Lemmas~\ref{lem:dense} and~\ref{lem:dissipative}, the operator $(\mathscr{L}_\Lambda, \mf{D}(\mathscr{L}_\Lambda))$ is densely defined and dissipative on $\mc{C}_0(\bb{G})$. By Corollary~\ref{cor:resolvent}, the range of $\lambda\mc{Id}-\mathscr{L}_\Lambda$ is dense in $\mc{C}_0(\bb{G})$ for every $\lambda>0$. Therefore, from the Lumer--Phillips Theorem \cite[Chapter 1, Theorem 2.12, page 16]{EK}, the operator $\mathscr{L}_\Lambda$ is closable and its closure generates a strongly continuous contraction semigroup on $\mc{C}_0(\bb{G})$ as desired.
\end{proof}

\subsection{Proof of Proposition~\ref{thm:resolvent}}

It remains to show Proposition~\ref{thm:resolvent}.
We first construct a weak solution of the resolvent equation using the Lax--Milgram Theorem. We then establish its regularity up to the membrane and its decay at infinity to show that it belongs to $\mf{D}(\mathscr{L}_\Lambda)$.

For an open set $\Omega\subset\bb{R}^d$, an integer $k\geq0$, and $1\leq p<\infty$, we denote by $\msf{W}^{k,p}(\Omega)$ the Sobolev space of functions whose weak derivatives up to order $k$ belong to $L^p(\Omega)$, that is,
\begin{equation*}
	\msf{W}^{k,p}(\Omega) \;:=\; \big\{f \in L^p(\Omega) : D^\gamma f \in L^p(\Omega), \text{ for every multi-index }\gamma \text{ with } |\gamma|\leq k\big\}\,.
\end{equation*}
This is a Banach space (see~\cite{evans}) with respect to the norm
\begin{equation*}
	\|f\|_{\msf{W}^{k,p}(\Omega)} \;:=\; \Big(\sum_{|\gamma|\leq k}\|D^\gamma f\|_{L^p(\Omega)}^p\Big)^{1/p}.
\end{equation*}
For $p=2$, we write $\msf{H}^k(\Omega):=\msf{W}^{k,2}(\Omega)$, which is a Hilbert space with respect to the inner product
\begin{equation*}
	\ip{f}{g}_{\msf{H}^k(\Omega)} \;:=\; \sum_{|\gamma|\leq k}\ip{D^\gamma f}{D^\gamma g}_{L^2(\Omega)}.
\end{equation*}

On $\bb{G}$, we consider functions separately on each side of the membrane. We define $L^2(\bb{G}):=L^2(\Sigma^-)\oplus L^2(\Sigma^+)$, endowed with the inner product
\begin{equation*}
	\ip{f}{g}_{L^2(\bb{G})} \;:=\; \ip{f^+}{g^+}_{L^2(\Sigma^+)} \;+\; \ip{f^-}{g^-}_{L^2(\Sigma^-)}.
\end{equation*}
Since the traces on the two sides of $\Lambda$ need not coincide, we take as our energy space
\begin{equation*}
	\mc{H} \;:=\; \big\{u = (u^+,u^-): u^\pm\in\msf{H}^1(\Sigma^\pm)\big\}\,,
\end{equation*}
and we endow it with the inner product
\begin{equation*}
\begin{split}
	\ip{f}{g}_{\mc{H}} \;&:=\; \ip{f^+}{g^+}_{\msf{H}^1(\Sigma^+)} \;+\; \ip{f^-}{g^-}_{\msf{H}^1(\Sigma^-)}\\
	&=\; \int_{\Sigma^-} f^- g^- \,\dd x \;+\; \int_{\Sigma^-} \ip{\nabla f^-}{\nabla g^-} \,\dd x \;+\; \int_{\Sigma^+} f^+ g^+ \,\dd x \;+\; \int_{\Sigma^+} \ip{\nabla f^+}{\nabla g^+} \,\dd x.
\end{split}
\end{equation*}

Since $\Lambda$ is a compact $C^{3,\beta}$ hypersurface, the trace theorem (see, for instance, \cite[Theorem 3.10 (iii), page 29]{ern2021finite}) guarantees the existence of continuous and surjective linear operators
\begin{equation*}
	\msf{Tr}^\pm:\msf{H}^1(\Sigma^\pm)\longrightarrow \msf{H}^{1/2}(\Lambda)\,.
\end{equation*}

For $f = (f^+,f^-) \in\mc{H}$, we define its jump across the interface by
\begin{equation*}
	[f]:=\msf{Tr}^+(f^+)-\msf{Tr}^-(f^-).
\end{equation*}
Therefore, $[f]\in\msf{H}^{1/2}(\Lambda)$ and, in particular, $[f]\in L^2(\Lambda)$. Since $\Sigma^+$ is unbounded, the trace theorem is applied to $\Sigma^+\cap B_R$, for $R>0$ sufficiently large such that $\Lambda\subset B_R$. Since the trace on $\Lambda$ depends only on the behavior of the function in a neighborhood of the interface, this yields a continuous trace operator from $\msf{H}^1(\Sigma^+)$ into $L^2(\Lambda)$. We now introduce the bilinear form associated to the resolvent equation for the operator $\lambda\mc{Id}-\mathscr{L}_\Lambda$. The bulk terms correspond to the operator $\lambda \mc{Id}-\frac{1}{2}\Delta$ on each side of the interface, while the boundary term penalizes the jump between the two sides on $\Lambda$. We define the bilinear form $a:\mc{H}\times\mc{H}\to\bb{R}$ by
\begin{equation}\label{eqdef:bilinear}
\begin{split}
	a(f,g) \;:=\; &\lambda\int_{\Sigma^-}f^-g^-\dd x \;+\; \lambda\int_{\Sigma^+}f^+g^+\dd x \;+\; \frac{1}{2}\int_{\Sigma^-}\ip{\nabla f^-}{\nabla g^-}\dd x\\
	&+\; \frac{1}{2}\int_{\Sigma^+}\ip{\nabla f^+}{\nabla g^+}\dd x+\frac{\alpha}{2}\int_\Lambda[f][g]\dd S.
\end{split}
\end{equation}
Here, $\dd S$ denotes the surface measure on $\Lambda$.

\begin{lemma}\label{lem:complete}
$(\mc{H}, \ip{\cdot}{\cdot}_{\mc{H}})$ is a Hilbert space.
\end{lemma}
\begin{proof}
Let $(f_n)_{n\in\bb{N}}$ be a Cauchy sequence in $\mc{H}$. Write $f_n = (f_n^+,f_n^-)$. By definition of the norm in $\mc{H}$, we have
\begin{equation*}
	\|f_n-f_m\|_{\mc{H}}^2 \;=\; \|f_n^--f_m^-\|_{\msf{H}^1(\Sigma^-)}^2 \;+\; \|f_n^+-f_m^+\|_{\msf{H}^1(\Sigma^+)}^2.
\end{equation*}
In particular, since $(f_n^-)_{n\in\bb{N}}$ and $(f_n^+)_{n\in\bb{N}}$ are Cauchy sequences in $\msf{H}^1(\Sigma^-)$ and $\msf{H}^1(\Sigma^+)$ respectively, which in turn are complete spaces, there exists $(f^+, f^-)\in \msf{H}^1(\Sigma^+) \times \msf{H}^1(\Sigma^-)$ such that
\begin{equation*}
	f_n^- \rightarrow f^- \quad \text{ and } \qquad f_n^+ \rightarrow f^+\,,
\end{equation*}
in the respective spaces. Setting $f = (f^+, f^-)$, we have $f\in \mc{H}$. Moreover,
\begin{equation*}
	\|f_n-f\|_{\mc{H}}^2 \;=\; \|f_n^- - f^-\|_{\msf{H}^1(\Sigma^-)}^2 \;+\; \|f_n^+ - f^+\|_{\msf{H}^1(\Sigma^+)}^2 \rightarrow 0.
\end{equation*}
Thus every Cauchy sequence in $\mc{H}$ converges in $\mc{H}$, and therefore $\mc{H}$ is complete. Since $\ip{\cdot}{\cdot}_{\mc{H}}$ is an inner product, it follows that $(\mc{H}, \ip{\cdot}{\cdot}_{\mc{H}})$ is a Hilbert space.
\end{proof}

\begin{lemma}\label{lem:coercive}
For every $\lambda> 0$ the bilinear form $a=a_\lambda$ defined in~\eqref{eqdef:bilinear} is coercive and continuous.
\end{lemma}
\begin{proof}
Let us first show the continuity of the bilinear form $a$. Fix $f,g \in \mc{H}$, by the Cauchy--Schwarz inequality, it follows that
\begin{equation}\label{eq:continuity1}
\begin{split}
	|a(f,g)| \;&\leq\;  \lambda \|f^+\|_{L^2(\Sigma^+)}\|g^+\|_{L^2(\Sigma^+)} \;+\; \frac{1}{2} \|\nabla f^+\|_{L^2(\Sigma^+)}\|\nabla g^+\|_{L^2(\Sigma^+)}  \\
	&\quad+\; \lambda \|f^-\|_{L^2(\Sigma^-)}\|g^-\|_{L^2(\Sigma^-)} \;+\; \frac{1}{2} \|\nabla f^-\|_{L^2(\Sigma^-)}\|\nabla g^-\|_{L^2(\Sigma^-)} \;+\; \frac{1}{2} \alpha\bigg|\int_{\Lambda}[f][g]\bigg|\dd{S}\,.
\end{split}
\end{equation}
Now, by the trace inequality~\cite[Theorem 1, page 258]{evans}, there are constants $\kappa^\pm := \kappa^\pm(\Sigma^\pm) > 0$ such that
\begin{equation}\label{eq:trace-inequality}
	\|\msf{Tr}^\pm(f^\pm)\|_{L^2(\Lambda)} \;\leq\; \kappa^\pm\|f^\pm\|_{\msf{H}^1(\Sigma^\pm)}\,.
\end{equation}
 Observe that the last term in equation~\eqref{eq:continuity1} can be bounded from above by applying the trace inequality and the Cauchy--Schwarz inequality, as follows
\begin{equation}\label{eq:continuity2}
\begin{split}
	\bigg|&\int_{\Lambda}[f][g]\bigg|\dd{S} \;\leq\; \|[g]\|_{L^2(\Lambda)} \cdot \|[f]\|_{L^2(\Lambda)} \\
	&\qquad\leq \big[\|\msf{Tr}^+(g^+)\|_{L^2(\Lambda)} \;+\; \|\msf{Tr}^-(g^-)\|_{L^2(\Lambda)}\big]\cdot\big[\|\msf{Tr}^+(f^+)\|_{L^2(\Lambda)} \;+\; \|\msf{Tr}^-(f^-)\|_{L^2(\Lambda)}\big]\\
	&\qquad\overset{\eqref{eq:trace-inequality}}{\leq}\;4\max\{\kappa^+,\kappa^-\}^2\cdot\|f\|_{\mc{H}}\|g\|_{\mc{H}}\,.
\end{split}
\end{equation}
For the first terms in Equation~\eqref{eq:continuity1}, we have
\begin{equation}\label{eq:continuity3}
\begin{split}
	\lambda \|f^\pm\|_{L^2(\Sigma^\pm)}\|g^\pm\|_{L^2(\Sigma^\pm)} \;+\; \frac{1}{2} \|\nabla f^\pm\|_{L^2(\Sigma^\pm)}\|\nabla g^\pm\|_{L^2(\Sigma^\pm)} \;\leq\; 2\max\big\{\lambda, \pfrac{1}{2}\big\} \cdot \|f\|_{\mc H}\|g\|_{\mc H} . 
\end{split}
\end{equation}
Thus, combining equations~\eqref{eq:continuity2} and~\eqref{eq:continuity3} with~\eqref{eq:continuity1}, we obtain that $a$ is continuous. 

For the coercivity, we have for all test functions $f\in \mc{H}$
\begin{equation*}
\begin{split}
	a(f,f) \;&=\; \lambda \|f^+\|_{L^2(\Sigma^+)}^2 \;+\; \frac{1}{2} \|\nabla f^+\|_{L^2(\Sigma^+)}^2  \;+\; \lambda \|f^-\|_{L^2(\Sigma^-)}^2 \;+\; \frac{1}{2} \|\nabla f^-\|_{L^2(\Sigma^-)}^2 \;+\; \frac{1}{2} \alpha\cdot\big\|[f]\big\|_{L^2(\Lambda)}^2\\
	&\geq\; \min\big\{\lambda, \pfrac{1}{2}\big\}\|f\|^2_{\mc H} \;+\; \frac{1}{2} \alpha\cdot\big\|[f]^2\big\|_{L^2(\Lambda)}\\
	&\geq\; \min\big\{\lambda, \pfrac{1}{2}\big\} \cdot \|f\|_{\mc{H}}^2\,,
\end{split}
\end{equation*}
and therefore $a$ is coercive.
\end{proof}

Given an open set $\Omega\subset\mathbb{R}^d$ and $u\in H^1(\Omega)$, we say that the weak Laplacian of $u$ belongs to $L^2(\Omega)$ if there exists $F\in L^2(\Omega)$ such that
\begin{equation*}
	-\int_\Omega \ip{\nabla u}{\nabla\varphi}\,\dd x \;=\; \int_\Omega F\varphi\,\dd x
\end{equation*}
for every $\varphi\in C_c^\infty(\Omega)$. In this case, we write $\Delta u=F$ weakly in $\Omega$. The following lemma deals with the construction of weak solutions.

\begin{lemma}\label{lem:weakresolvent}
For every $\lambda>0$ and every $f = (f^+,f^-) \in L^2(\bb{G})$, there exists a unique $g = (g^+,g^-) \in\mc{H}$ such that
\begin{equation}\label{eq:weak-resolvent}
	a(g,h) \;=\; \int_{\Sigma^-}f^-h^-\,\dd x \;+\; \int_{\Sigma^+}f^+h^+\,\dd x
\end{equation}
for every $h = (h^+,h^-)\in\mc{H}$. Moreover, for every $\varphi\in C_c^\infty(\Sigma^\pm)$,
\begin{equation}\label{eq:weak-resolvent-formulation}
	\lambda\int_{\Sigma^\pm}g^\pm\varphi\dd x \;+\; \frac{1}{2}\int_{\Sigma^\pm}\ip{\nabla g^\pm}{\nabla\varphi}\dd x \;=\; \int_{\Sigma^\pm}f^\pm\varphi\dd x.
\end{equation}
In particular, the weak Laplacian of $g^\pm$ belongs to $L^2(\Sigma^\pm)$ and satisfies
\begin{equation}\label{eq:weak-resolvent-bulk}
	\Delta g^\pm \;=\; 2\bigl(\lambda g^\pm-f^\pm\bigr)
\end{equation}
almost everywhere in $\Sigma^\pm$. Consequently,
\begin{equation*}
	\lambda g^\pm \;-\; \frac{1}{2}\Delta g^\pm \;=\; f^\pm
\end{equation*}
in $L^2(\Sigma^\pm)$.
\end{lemma}

\begin{proof}
Fix $f = (f^+, f^-) \in L^2(\bb{G})$. Define the linear functional $\ell_f:\mc{H}\to\mathbb{R}$ by
\begin{equation*}
	\ell_f(h) \:=\; \int_{\Sigma^-}f^-h^-\,\dd x \;+\; \int_{\Sigma^+}f^+h^+\,\dd x.
\end{equation*}
By the Cauchy-Schwarz inequality,
\begin{equation*}
	|\ell_f(h)| \;\leq\; \|f^-\|_{L^2(\Sigma^-)}\|h^-\|_{L^2(\Sigma^-)} \;+\; \|f^+\|_{L^2(\Sigma^+)}\|h^+\|_{L^2(\Sigma^+)} \;\leq\; \|f\|_{L^2(\bb{G})}\|h\|_{\mc{H}}.
\end{equation*}
Therefore, $\ell_f$ is a continuous linear functional on $\mc{H}$. Since the bilinear form $a$ is continuous and coercive, the Lax--Milgram Theorem \cite[Chapter 6, Theorem 1, page 315]{evans} guarantees the existence of a unique $g = (g^+,g^-)\in\mc{H}$ such that
\begin{equation}\label{eq:lax-milgram}
	a(g,h) \;=\; \ell_f(h)
\end{equation}
for every $h\in\mc{H}$.

We now identify the equation satisfied by $g$ in the interior of each component. Fix $\varphi\in \overline{\mc{C}_{\mathrm{c}}^\infty(\Sigma^+)}$ and consider $h = (0,\varphi)\in\mc H$. Since $\varphi$ has compact support in $\Sigma^+$, its trace on $\Lambda$ vanishes (See \cite[Theorem~2, page 259]{evans}). Hence, the boundary term in the definition of $a$ vanishes, and we obtain
\begin{equation*}
	\lambda\int_{\Sigma^+}g^+\varphi\dd x \;+\; \frac{1}{2}\int_{\Sigma^+}\ip{\nabla g^+}{\nabla\varphi}\dd x \;=\; \int_{\Sigma^+}f^+\varphi\dd x\,.
\end{equation*}
Rearranging the identity above, yields
\begin{equation*}
	-\int_{\Sigma^+}\ip{\nabla g^+}{\nabla\varphi}\dd x \;=\; 2\int_{\Sigma^+}\bigl(\lambda g^+ - f^+\bigr)\varphi\dd x\,.
\end{equation*}
Since $g^+,f^+\in L^2(\Sigma^+)$, we have $2\bigl(\lambda g^+-f^+\bigr)\in L^2(\Sigma^+)$ and hence, by the definition of the weak Laplacian,
\begin{equation*}
	\Delta g^+ \;=\; 2\bigl(\lambda g^+-f^+\bigr)
\end{equation*}
almost everywhere in $\Sigma^+$. Equivalently,
\begin{equation*}
	\lambda g^+ - \frac{1}{2}\Delta g^+ \;=\; f^+
\end{equation*}
in $L^2(\Sigma^+)$. Analogously, taking $\tilde{\varphi}\in C_c^\infty(\Sigma^-)$ and $h = (\tilde{\varphi}, 0)$, we obtain
\begin{equation*}
	-\int_{\Sigma^-}\ip{\nabla g^-}{\nabla\tilde{\varphi}}\dd x \;=\; 2\int_{\Sigma^-}\bigl(\lambda g^--f^-\bigr)\tilde\varphi\dd x.
\end{equation*}
Hence,
$
	\Delta g^- \;=\; 2\bigl(\lambda g^- - f^-\bigr)
$
almost everywhere in $\Sigma^-$, and consequently
\begin{equation*}
	\lambda g^- - \frac{1}{2}\Delta g^- \;=\; f^-
\end{equation*}
in $L^2(\Sigma^-)$.
\end{proof}
We now turn to the regularity of the weak solution constructed in Lemma~\ref{lem:weakresolvent}. We begin with the interior regularity, where the interface plays no role and the equation can be treated separately on each component. This will be proved modulo a general regularity result, which we will show later in Proposition~\ref{prop:interior_regular}. 

\begin{lemma}\label{lem:interior-regularity}
Let $\lambda>0$ and $f\in\mc{C}_{\mathrm{c}}^{0,\beta}(\bb{G})$, and let $g = (g^+, g^-) \in\mc{H}$ be the weak solution given by Lemma~\ref{lem:weakresolvent}. Then
$g^\pm\in\mc{C}_{\mathrm{loc}}^{2,\beta}(\Sigma^\pm)$, and the identity
\begin{equation*}
	\lambda g^\pm \;-\; \frac{1}{2}\Delta g^\pm \;=\; f^\pm
\end{equation*}
holds pointwise in $\Sigma^\pm$.
\end{lemma}
\begin{proof}
By Lemma~\ref{lem:weakresolvent}, $g^\pm\in\msf H^1_{\rm loc}(\Sigma^\pm)$ satisfies
\begin{equation*}
	\lambda g^\pm-\frac12\Delta g^\pm \;=\; f^\pm
\end{equation*}
weakly in $\Sigma^\pm$. Since $f^\pm\in\mc C_{\rm loc}^{0,\beta}(\Sigma^\pm)$, Proposition~\ref{prop:interior_regular} item (2) yields $g^\pm\in\mc C_{\rm loc}^{2,\beta}(\Sigma^\pm)$. Consequently,
\begin{equation*}
	\lambda g^\pm-\frac12\Delta g^\pm \;=\; f^\pm
\end{equation*}
holds pointwise in $\Sigma^\pm$.
\end{proof}

We now turn to the regularity of the weak solution up to the interface. We first rewrite the variational problem as two coupled Robin problems. Let
\begin{equation*}
	\vec{\nu}^{\,-} \;:=\; \vec{\eta} \qquad\text{and}\qquad \vec{\nu}^{\,+} \;:=\; -\vec{\eta}
\end{equation*}
be the outward unit normal vectors to $\Sigma^-$ and $\Sigma^+$, respectively.

\begin{lemma}\label{lemma:weak_robin}
Let $f=(f^+,f^-)\in L^2(\bb G)$,  let $g = (g^+,g^-)\in\mc H$ be the weak solution given by Lemma~\ref{lem:weakresolvent} and denote $\psi^+ :=\alpha\operatorname{Tr}^-(g^-)$ and $\psi^- := \alpha\operatorname{Tr}^+(g^+)$.
Then, for every $v^\pm\in\msf H^1(\Sigma^\pm)$,
\begin{equation}\label{eq:weak_robin}
\begin{split}
	2\lambda\int_{\Sigma^\pm}g^\pm v^\pm\,\dd x \;&+\; \int_{\Sigma^\pm}\langle\nabla g^\pm,\nabla v^\pm\rangle\,\dd x \;+\; \alpha\int_\Lambda\operatorname{Tr}^\pm(g^\pm)\operatorname{Tr}^\pm(v^\pm)\,\dd S \\
	&=\; 2\int_{\Sigma^\pm}f^\pm v^\pm\,\dd x \;+\; \int_\Lambda\psi^\pm\operatorname{Tr}^\pm(v^\pm)\,\dd S.
\end{split}
\end{equation}
Consequently, $g^\pm$ is the weak solution of the Robin problem
\begin{equation}\label{eq:coupled_robin}
\begin{cases}
	2\lambda g^\pm-\Delta g^\pm \;=\; 2f^\pm & \text{in }\Sigma^\pm,\\
	\partial_{\vec{\nu}^{\,\pm}}g^\pm+\alpha g^\pm \;=\; \psi^\pm & \text{on }\Lambda,
\end{cases}
\end{equation}
\end{lemma}

\begin{proof}
Fix $v^+\in\msf H^1(\Sigma^+)$ and take $h = (v^+, 0)\in\mc{H}$ in the variational identity~\eqref{eq:lax-milgram}. Since $[h]=\operatorname{Tr}^+(v^+)$, multiplying the resulting identity by $2$ and expanding $[g]$ gives
\begin{equation*}
\begin{split}
	&2\lambda\int_{\Sigma^+}g^+v^+\,\dd x + \int_{\Sigma^+}\langle\nabla g^+,\nabla v^+\rangle\,\dd x \;+\; \alpha\int_\Lambda\operatorname{Tr}^+(g^+)\operatorname{Tr}^+(v^+)\,\dd S \\
	&=\; 2\int_{\Sigma^+}f^+v^+\,\dd x \;+\; \alpha\int_\Lambda\operatorname{Tr}^-(g^-)\operatorname{Tr}^+(v^+)\,\dd S\,,
\end{split}
\end{equation*}
which in turn is~\eqref{eq:weak_robin} on $\Sigma^+$. The identity on $\Sigma^-$ follows analogously by taking $h = (0, v^-)$ and observing that $[h]= - \operatorname{Tr}^-(v^-)$. 
\end{proof}

By definition, $\Sigma^+$ is unbounded. We then localize the Robin problem near the compact interface. For $x\in\bb{R}^d$ and $r>0$, we denote by
\begin{equation*}\label{eq:defBall}
	B_r(x) \;:=\; \{y\in\bb{R}^d:|y-x|<r\}
\end{equation*}
the open ball centered at $x$ with radius $r$, and we write
\begin{equation*}
	B_r \;:=\; B_r(0), \qquad B_r^\complement \;:=\; \bb{R}^d\setminus B_r.
\end{equation*}
Fix $R>0$ sufficiently large so that
\begin{equation*}
	\overline{\Sigma^-}\cup\operatorname{supp}(f) \;\subset\; B_{R/2},
\end{equation*}
and choose $\chi\in\mc C_c^\infty(B_R)$ such that $\chi \equiv 1$ on $B_{R/2}$. Set
\begin{equation*}
	\Omega^- \;:=\; \Sigma^- \qquad\text{ and }\qquad \Omega^+ \;:=\; \Sigma^+\cap B_R.
\end{equation*}
The function $\widetilde g^+ := \chi g^+$ satisfies
\begin{equation*}
	2\lambda\widetilde g^+-\Delta\widetilde g^+ \;=\; 2\chi f^+-2\langle\nabla\chi,\nabla g^+\rangle-g^+\Delta\chi \qquad\text{in }\Omega^+\,.
\end{equation*}
Moreover, one can show that $\widetilde g^+$ satisfies the Robin condition with datum $\psi^+$ on $\Lambda$ and the homogeneous Robin condition on $\partial B_R$. Since $\chi\equiv1$ in a neighborhood of $\Lambda$, the regularity of $\widetilde g^+$ up to $\Lambda$ is equivalent to that of $g^+$. The terms involving derivatives of $\chi$ are supported away from $\Lambda$ and belong to $\mc C^{0,\beta}$ by Lemma~\ref{lem:interior-regularity}.

We are now in position to obtain the regularity of the weak solution up to the interface. The proof of the analytic input required for this step (namely, Proposition~\ref{prop:coupled-robin-regularity})  is postponed to Subsection~\ref{app:elliptic_regular}.
\begin{lemma}\label{lem:boundary-regularity}
Let $\lambda>0$ and $f\in\mc C_c^{0,\beta}(\bb G)$, and let $g = (g^+,g^-)\in\mc{H}$ be the weak solution given by Lemma~\ref{lem:weakresolvent}. Then $g^\pm$ are of class $\mc C^{2,\beta}$ up to $\Lambda$ on their respective sides. Furthermore, for every $u\in\Lambda$,
\begin{equation}\label{eq:pointwise-transmission}
	\ip{\nabla g^+(u^+)}{\vec{\eta}(u)} \;=\; \ip{\nabla g^-(u^-)}{\vec{\eta}(u)} \;=\; \alpha[g](u).
\end{equation}
\end{lemma}

\begin{proof}
By Lemma~\ref{lemma:weak_robin}, the two components of $g$ satisfy the coupled Robin problems~\eqref{eq:coupled_robin}. After the localization above, both problems are posed on bounded domains of class $\mc C^{2,\beta}$. Moreover, the bulk terms are of class $\mc C^{0,\beta}$ and the coupling on $\Lambda$ is given by the trace of the solution on the opposite side. Proposition~\ref{prop:coupled-robin-regularity} therefore yields that $g^\pm$ are of class $\mc C^{2,\beta}$ up to $\Lambda$.

In particular, the Robin conditions in~\eqref{eq:coupled_robin} hold pointwise on $\Lambda$. Recalling that
\begin{equation*}
	\vec{\nu}^{\,+}=-\vec{\eta} \qquad\text{and}\qquad \vec{\nu}^{\,-}=\vec{\eta},
\end{equation*}
we obtain
\begin{equation*}
	-\ip{\nabla g^+}{\vec{\eta}}+\alpha g^+ \;=\; \alpha g^-
	\qquad\text{and}\qquad \ip{\nabla g^-}{\vec{\eta}}+\alpha g^- \;=\; \alpha g^+
\end{equation*}
on $\Lambda$. Rearranging both identities gives~\eqref{eq:pointwise-transmission}.
\end{proof}

Next, we provide a similar regularity bound for the exterior assuming Proposition~\ref{prop:exterior-decay} as an analytic input.

\begin{lemma}\label{lem:resolvent-decay}
Under the assumptions of Lemma~\ref{lem:boundary-regularity}, it holds that 
\begin{equation}\label{eq:resolvent-decay}
	\lim_{\substack{|x|\to\infty\\x\in\Sigma^+}} D^\gamma g^+(x) \;=\;0, \qquad |\gamma| \;\leq\; 2.
\end{equation}
Moreover,
\begin{equation*}
	g^+\in\mc C^{2,\beta}(\Sigma^+\cup\Lambda^+).
\end{equation*}
\end{lemma}

\begin{proof}
Choose $R_0>0$ sufficiently large so that
\begin{equation*}
	\overline{\Sigma^-}\cup\operatorname{supp}(f) \;\subset\; B_{R_0}.
\end{equation*}
For every $x\in\Sigma^+$ satisfying $|x|>R_0+3$, we have $	B_2(x)\subset\Sigma^+$
and, since $f^+$ vanishes on $B_2(x)$,
\begin{equation*}
	\lambda g^+-\frac12\Delta g^+ \;=\;0 \qquad\text{in }B_2(x)\,.
\end{equation*}
By Proposition~\ref{prop:exterior-decay}, there exists a constant $C<\infty$, independent of $x$, such that
\begin{equation*}
	\|g^+\|_{\mc C^{2,\beta}(\overline{B_1(x)})} \;\leq\; C\|g^+\|_{L^2(B_2(x))}.
\end{equation*}
Moreover,
\begin{equation*}
	B_2(x)\subset \Sigma^+\cap B_{|x|-2}^{\complement}\,,
\end{equation*}
and therefore
\begin{equation}\label{eq:exterior-tail-bound}
	\|g^+\|_{\mc C^{2,\beta}(\overline{B_1(x)})} \;\leq\; C\|g^+\|_{L^2(\Sigma^+\cap B_{|x|-2}^{\complement})}.
\end{equation}
Since $g^+\in\msf H^1(\Sigma^+)$, we have $g^+\in L^2(\Sigma^+)$. Consequently,
\begin{equation*}
	\lim_{R\to\infty} \|g^+\|_{L^2(\Sigma^+\cap B_R^\complement)} \;=\; 0.
\end{equation*}
Letting $|x|\to\infty$ in~\eqref{eq:exterior-tail-bound}, we conclude that
\begin{equation*}
	\lim_{\substack{|x|\to\infty\\x\in\Sigma^+}} D^\gamma g^+(x) \;=\;0, \qquad |\gamma| \;\leq\; 2.
\end{equation*}
Finally we check that $g^{+}\in C^{2,\beta}(\Sigma^{+}\cup\Lambda^{+})$ in the sense of~\eqref{eq:Holder}.
Set $\Omega_{0}:=\overline{\Sigma^{+}\cap B_{R_{0}+5}}$, which is compact.

By Lemma~\ref{lem:boundary-regularity}, $g^{+}$ is of class $C^{2,\beta}$ locally up to $\Lambda$, and by Lemma~\ref{lem:interior-regularity}
it is of class $C^{2,\beta}_{\mathrm{loc}}(\Sigma^{+})$. Hence, we obtain
\begin{equation*}
K_{0}:=\|g^{+}\|_{C^{2,\beta}(\Omega_{0})}<\infty\, .
\end{equation*}
For $|x|>R_{0}+3$, estimate~\eqref{eq:resolvent-decay} gives
$\|g^{+}\|_{C^{2,\beta}(B_{1}(x))}\le C\|g^{+}\|_{L^{2}(\Sigma^{+})}=:K_{1}<\infty$. In particular
\begin{equation*}
M:=\sup_{|\gamma|\le2}\ \sup_{x\in\Sigma^{+}}|D^{\gamma}g^{+}(x)|\le K_{0}+K_{1}<\infty .
\end{equation*}
Now, consider $|\gamma|=2$ and $x,y\in\Sigma^{+}$ with $x\neq y$. If
$|x-y|\ge1$, then
\begin{equation*}
\frac{|D^{\gamma}g^{+}(x)-D^{\gamma}g^{+}(y)|}{|x-y|^{\beta}}\le 2M .
\end{equation*}
If $|x-y|<1$, we distinguish two cases. If $|x|\le R_{0}+4$, then both $x$ and $y$ lie in $\Omega_{0}$ and
the quotient is bounded by $K_{0}$. If $|x|>R_{0}+4$, then $y\in B_{1}(x)$ and
$B_{2}(x)\subset B_{R_{0}}^{\complement}$, so \eqref{eq:resolvent-decay} bounds the quotient by $K_{1}$. Hence
\begin{equation*}
[D^{\gamma}g^{+}]_{C^{0,\beta}(\Sigma^{+})}\le 2M+K_{0}+K_{1}<\infty ,
\end{equation*}
and therefore $g^{+}\in C^{2,\beta}(\Sigma^{+}\cup\Lambda^{+})$, which together with~\eqref{eq:pointwise-transmission}
completes the proof.
\end{proof}

\begin{proof}[Proof of Proposition~\ref{thm:resolvent} assuming Propositions~\ref{prop:interior_regular}, \ref{prop:coupled-robin-regularity}, and \ref{prop:exterior-decay}]
Let $f\in\mc{C}_{\mathrm{c}}^{0,\beta}(\bb{G})$. Since $f\in L^2(\bb{G})$, Lemma~\ref{lem:weakresolvent} gives a unique weak solution
\begin{equation*}
	g=(g^+,g^-)\in\mc{H}.
\end{equation*}
By Lemma~\ref{lem:interior-regularity}, the identities
\begin{equation*}
	\lambda g^\pm-\frac12\Delta g^\pm=f^\pm
\end{equation*}
hold pointwise in $\Sigma^\pm$. Moreover, Lemma~\ref{lem:boundary-regularity} yields the regularity of $g^\pm$ up to the interface and the pointwise transmission conditions
\begin{equation*}
	\ip{\nabla g^+(u^+)}{\vec{\eta}(u)} \;=\; \ip{\nabla g^-(u^-)}{\vec{\eta}(u)} \;=\; \alpha\big(g^+(u^+)-g^-(u^-)\big)
\end{equation*}
for every $u\in\Lambda$.
On the other hand, Lemma~\ref{lem:resolvent-decay} shows that $g^+$ and its derivatives up to order two vanish at infinity. Hence, $g\in\mc{C}_0^2(\bb{G})$. Furthermore, by the pointwise resolvent equation,
\begin{equation*}
	\mathscr{L}_\Lambda g \;=\; \frac{1}{2}\Delta g \;=\; \lambda g - f \;\in\; \mc{C}_0(\bb{G}).
\end{equation*}
Therefore, all the conditions in Definition~\ref{def:operator} are satisfied, and consequently
\begin{equation*}
	g\in\mf{D}(\mathscr{L}_\Lambda) \qquad\text{and}\qquad \big(\lambda\mc{Id}-\mathscr{L}_\Lambda\big)g \;=\; f\,.
\end{equation*}

It remains to prove uniqueness. Suppose that $g_1,g_2\in\mf{D}(\mathscr{L}_\Lambda)$ are two solutions and set
\begin{equation*}
	h \;:=\; g_1-g_2.
\end{equation*}
For every $\lambda > 0$, it holds that
\begin{equation*}
	\big(\lambda\mc{Id}-\mathscr{L}_\Lambda\big)h\;=\;0\,.
\end{equation*}
By Lemma~\ref{lem:dissipative}, $0= \big\|\big(\lambda\mc{Id}-\mathscr{L}_\Lambda\big)h\big\|_\infty \geq \lambda\|h\|_\infty$.
Since $\lambda>0$, it follows that $h=0$, and therefore $g_1=g_2$.
\end{proof}

\subsection{Elliptic regularity for Robin boundary problems}\label{app:elliptic_regular}
We obtain here the elliptic regularity results used in the proof of Proposition~\ref{thm:resolvent}, namely Propositions~\ref{prop:interior_regular}, \ref{prop:coupled-robin-regularity}, and \ref{prop:exterior-decay}. Throughout this subsection, $\Omega\subset\bb R^d$ denotes a bounded domain, $\vec{\nu}$ its outward unit normal vector, and $\lambda,\alpha>0$ are fixed constants. We only state the results in the particular form needed in this paper. We begin with the interior regularity of weak solutions.

\begin{proposition}\label{prop:interior_regular}
	Let $\Omega\subset\bb R^d$ be an open set, and suppose that $u\in\msf H^1_{\rm loc}(\Omega)$ satisfies
	\begin{equation}\label{eq:main_aaa}
		\lambda u \;-\; \frac12\Delta u \;=\; F
	\end{equation}
	weakly in $\Omega$.
	\begin{enumerate}
		\item If $F\in L^p_{\rm loc}(\Omega)$ for some $1<p<\infty$, then $u\in\msf W^{2,p}_{\rm loc}(\Omega)$.
		\item If $F\in\mc C^{0,\theta}_{\rm loc}(\Omega)$ for some $\theta\in(0,1)$, then $u\in\mc C^{2,\theta}_{\rm loc}(\Omega)$. Moreover, for every ball $\overline{B_{2r}(x_0)}\subset\Omega$,
		\begin{equation*}
			\|u\|_{\mc C^{2,\theta}(\overline{B_r(x_0)})} \;\leq\; C\left(\|u\|_{L^\infty(B_{2r}(x_0))} \;+\; \|F\|_{\mc C^{0,\theta}(\overline{B_{2r}(x_0)})}\right),
		\end{equation*}
		where $C := C(d, \lambda, \theta, r)$.
	\end{enumerate}
\end{proposition}
Before proving the proposition above, let us show the following lemma.

\begin{lemma}\label{lem:local}
	Let $1<r<\infty$ and let $u\in L^1_{\loc}(\Omega)$ satisfy $\Delta u=g$ in $\mathcal D'(\Omega)$ with $g\in L^r_{\loc}(\Omega)$. Then $u\in\msf W^{2,r}_{\loc}(\Omega)$.
\end{lemma}
\begin{proof}
	Denote by $\Gamma$ the fundamental solution of the Laplace equation.
	Fix balls $B\subset B'\subset\Omega$ and let $w=\Gamma*(g\mathbf 1_{B'})$. By \cite[Theorem~9.9, p.~230]{gilbarg1998elliptic}, we have that $w\in\msf W^{2,r}(B')$ and $\Delta w=g$ in $B'$. Hence $h:=u-w\in L^1(B')$ satisfies $\Delta h=0$ in $\mathcal D'(B')$, and by \cite[Corollary~8.11, p.~186]{gilbarg1998elliptic} we get $h\in C^\infty(B')$. In particular we have $h\in\msf W^{2,r}(B)$. Therefore $u=w+h\in\msf W^{2,r}(B)$. Since $B$ was arbitrary, $u\in\msf W^{2,r}_{\loc}(\Omega)$.
\end{proof}

\begin{proof}[Proof of Proposition~\ref{prop:interior_regular}]
	\textit{(1)} Rewriting  \eqref{eq:main_aaa} gives us
	\begin{equation*}
		\Delta u \;=\;  2(\lambda u-F) \;=:\; g \qquad\text{in }\mathcal D'(\Omega).
	\end{equation*}
	We have two cases to analyze. \smallskip
	
	\emph{Case $1<p\le 2$.} Since $u\in L^2_{\loc}(\Omega)\subset L^p_{\loc}(\Omega)$, we have $g\in L^p_{\loc}(\Omega)$, and Lemma~\ref{lem:local} hence leads to $u\in\msf W^{2,p}_{\loc}(\Omega)$.\smallskip
	
	\emph{Case $p>2$.} We proceed via a bootstrap argument. Suppose $u\in L^q_{\loc}(\Omega)$ for some $q\ge2$, and set $r:=\min(p,q)$. Then $g\in L^r_{\loc}(\Omega)$, and Lemma~\ref{lem:local} gives $u\in\msf W^{2,r}_{\loc}(\Omega)$. If $r=p$ we are done. Otherwise $r=q<p$, and the Sobolev embedding on balls (see~\cite[Theorem~7.26(i), p.~171]{gilbarg1998elliptic}) yields $u\in L^{q'}_{\loc}(\Omega)$, where
	\begin{equation*}
		\begin{cases}
			\displaystyle \frac1{q'}=\frac1q-\frac2d &  \text{ if } 2q<d,\\
				q'<\infty \text{ is arbitrary} & \text{ if } 2q=d,\\
				q'=\infty &  \text{ if } 2q>d.			
		\end{cases}
	\end{equation*}
	Starting from $q_0=2$ (recall $u\in\msf H^1_{\loc}\subset L^2_{\loc}$), each iteration decreases $1/q$ by $2/d$ until $1/q\le 1/p$. Hence after at most $\lceil d/4\rceil+1$ iterations we obtain $q\ge p$, and applying again Lemma~\ref{lem:local} implies $u\in\msf W^{2,p}_{\loc}(\Omega)$.\bigskip

%
		
\textit{(2)} 	Suppose that $F\in\mc{C}_{\rm loc}^{0,\theta}(\Omega)$ for some $\theta\in(0,1)$. In particular, $F\in L^p_{\rm loc}(\Omega)$ for every $1<p<\infty$. Fix $p>d$. By the first assertion, $u\in\msf{W}^{2,p}_{\rm loc}(\Omega)$. The general embedding theorem for Sobolev spaces (see~\cite[Theorem~7.26(ii), p.~171]{gilbarg1998elliptic}) then gives
		\begin{equation*}
			u\in\mc{C}^{1,\gamma}_{\rm loc}(\Omega), \qquad \gamma \;=\; 1-\frac{d}{p}>0.
		\end{equation*}
		In particular, $u$ is locally Lipschitz continuous and hence $u\in\mc{C}^{0,\theta}_{\rm loc}(\Omega)$. Thus,
		\begin{equation*}
			\Delta u-2\lambda u \;=\; -2F\in\mc{C}^{0,\theta}_{\rm loc}(\Omega).
		\end{equation*}
		A standard approximation argument, together with the interior Schauder estimates (see~\cite[Theorem~6.2 and Corollary~6.3, pp.~90--93]{gilbarg1998elliptic}), yields $u\in\mc{C}^{2,\theta}_{\rm loc}(\Omega)$.
				
		To obtain the stated estimate, fix a ball satisfying $\overline{B_{2r}(x_0)}\subset\Omega$. Applying the same interior Schauder estimate to the equation
		\begin{equation*}
			\Delta u - 2\lambda u \;=\; -2F \qquad\text{in }B_{2r}(x_0),
		\end{equation*}
		with $\Omega=B_{2r}(x_0)$ and $\Omega'=B_r(x_0)$, gives
		\begin{equation*}
			\begin{split}
				\|u\|_{\mc{C}^{2,\theta}(\overline{B_r(x_0)})} \;&\leq\; C\left(\|u\|_{L^\infty(B_{2r}(x_0))} \;+\; \|-2F\|_{\mc{C}^{0,\theta}(\overline{B_{2r}(x_0)})}\right)\\
				&\leq\; C\left(\|u\|_{L^\infty(B_{2r}(x_0))} \;+\; \|F\|_{\mc{C}^{0,\theta}(\overline{B_{2r}(x_0)})}\right),
			\end{split}
		\end{equation*}
		where $C=C(d,\lambda,\theta,r)$. 

\end{proof}

\begin{proposition}
	\label{prop:robin-regularity-tools}
	Let $\Omega\subset\bb R^d$ be a bounded domain of class $\mc C^{2,\beta}$, let $\vec{\nu}$ denote its outward unit normal vector, and let $\lambda,\alpha>0$.
	
	\begin{enumerate}
		\item {\it (Trace Theorem).} For every $1<p<\infty$ and $k\in\{1,2\}$, the trace operator extends to a continuous linear map
		\begin{equation*}
			\operatorname{Tr} \colon \msf{W}^{k,p}(\Omega) \longrightarrow \msf{W}^{k-1/p,p}(\partial\Omega)\,.
		\end{equation*}
		In particular,
		\begin{equation*}
			\operatorname{Tr} \colon \msf{H}^1(\Omega) \longrightarrow \msf{H}^{1/2}(\partial\Omega) \hookrightarrow L^2(\partial\Omega).
		\end{equation*}
		
		\item {\it (Sobolev embeddings).} Let $s>t\geq0$ and $1<p\leq q<\infty$. If
		\begin{equation*}
			s \;-\; \frac{d-1}{p} \;\geq\; t \;-\; \frac{d-1}{q},
		\end{equation*}
		then
		\begin{equation*}
			\msf{W}^{s,p}(\partial\Omega) \hookrightarrow \msf{W}^{t,q}(\partial\Omega).
		\end{equation*}
		Moreover, if $p>d$, then
		\begin{equation*}
			\msf{W}^{2,p}(\Omega) \hookrightarrow \mc{C}^{1,\gamma}(\overline{\Omega}), \qquad \gamma \;:=\; 1 \;-\; \frac{d}{p}.
		\end{equation*}
		
		\item {\it ($W^{2,p}$-regularity for the Robin problem).} Suppose that $u\in\msf H^1(\Omega)$ is a weak solution of
		\begin{equation}\label{eq:appendix-robin-problem}
			\begin{cases}
				2\lambda u \;-\; \Delta u \;=\; F, &\text{in }\Omega,\\
				\partial_{\vec{\nu}}u+\alpha u \;=\; \psi, &\text{on }\partial\Omega\,,
			\end{cases}
		\end{equation}
		that is,
		\begin{equation}\label{eq:weak-robin}
			2\lambda\int_\Omega u\varphi\,dx+\int_\Omega\nabla u\cdot\nabla\varphi\,dx+\alpha\int_{\partial\Omega}u\varphi\,dS
			=\int_\Omega F\varphi\,dx+\int_{\partial\Omega}\psi\varphi\,dS
			\end{equation}
		for all $\varphi\in\msf H^1(\Omega)$. 
		Let $2\leq p < \infty$. If $F\in L^p(\Omega)$, $\psi\in\msf{W}^{1-1/p,p}(\partial\Omega)$, and $u\in L^p(\Omega)$,
		then
		\begin{equation}\label{eq:robin-w2p-estimate}
			\|u\|_{\msf{W}^{2,p}(\Omega)} \;\leq\; C\left( \|F\|_{L^p(\Omega)} \;+\; \|\psi\|_{\msf W^{1-1/p,p}(\partial\Omega)} \;+\; \|u\|_{L^p(\Omega)} \right),
		\end{equation}
		where $C = C(d,p,\lambda,\alpha,\Omega) < \infty$.
		
		\item {\it (Schauder regularity for the Robin problem).} Let $\theta\in(0,\beta]$. Suppose that $u\in\msf H^1(\Omega)$ is a weak solution of~\eqref{eq:appendix-robin-problem}. If
		\begin{equation*}
			F \in \mc C^{0,\theta}(\overline{\Omega}) \qquad\text{and}\qquad \psi\in\mc C^{1,\theta}(\partial\Omega),
		\end{equation*}
		then
		\begin{equation*}
			u \in \mc C^{2,\theta}(\overline{\Omega}).
		\end{equation*}
	\end{enumerate}
\end{proposition}

\begin{proof}
	The trace assertions and the Sobolev embeddings on the boundary are standard consequences of the trace and embedding theorems for Sobolev spaces on smooth domains; see, for instance,~\cite[Theorem~1.5.1.2]{grisvard1985elliptic}. The embedding
	\begin{equation*}
		\msf{W}^{2,p}(\Omega) \hookrightarrow \mc{C}^{1,1-d/p}(\overline{\Omega}), \qquad p \;>\; d,
	\end{equation*}
	follows from Morrey's inequality; see~\cite[Theorem~7.26]{gilbarg1998elliptic}. This yields \rm{(1)} and \rm{(2)}.
	
	Let us proof (3). Fix $\mu>0$ and set $G:=F+2(\mu-\lambda)u$. Since $u\in L^p(\Omega)$, then  $G\in L^p(\Omega)$ with
	\begin{equation}\label{eq:obs}
		\|G\|_{L^p}\le\|F\|_{L^p}+2|\mu-\lambda|\,\|u\|_{L^p}\,.
\end{equation}
 Adding $2(\mu-\lambda)\int_\Omega u\varphi$ to both sides of \eqref{eq:weak-robin} shows us that $u$ is a weak solution of
			\begin{equation}\label{eq:shifted}
		\begin{cases}
			2\mu v-\Delta v\;=\;G &\text{in }\Omega\,,\\
			\partial_{\vec\nu}v+\alpha v\;=\;\psi &\text{on }\partial\Omega\,.
		\end{cases}
	\end{equation}
	Consider the linear operator
		\begin{align*}
			T\colon\msf W^{2,p}(\Omega)&\to L^p(\Omega)\times\msf W^{1-1/p,p}(\partial\Omega)\\ 
			v& \mapsto \big(2\mu v-\Delta v,\ \partial_{\vec\nu}v+\alpha\operatorname{Tr}v\big).
		\end{align*}
		Our goal now is to show that  $T^{-1}$ exists and is bounded. Note that  $\|2\mu v-\Delta v\|_{L^p}\le C\|v\|_{\msf W^{2,p}}$. By item (1) with $k=1$ applied to $v$ and to $\partial_iv$,
		\begin{equation*}
			\|\operatorname{Tr}v\|_{\msf W^{1-1/p,p}(\partial\Omega)}+\|\operatorname{Tr}\nabla v\|_{\msf W^{1-1/p,p}(\partial\Omega)}\le C\|v\|_{\msf W^{2,p}}\,.
		\end{equation*} 
	Since $\partial\Omega\in\mc C^{1,1}$, $\alpha\ge0$, $\mu>0$, by \cite[Theorem~2.4.2.6]{grisvard1985elliptic}, we deduce that  $T$ is bijective and by the Open Mapping Theorem,  we get that $T^{-1}$ is bounded. Hence there exists $v\in\msf W^{2,p}(\Omega)$ solving \eqref{eq:shifted} with
		\begin{equation*}
			\|v\|_{\msf W^{2,p}(\Omega)}\le\|T^{-1}\|\big(\|G\|_{L^p(\Omega)}+\|\psi\|_{\msf W^{1-1/p,p}(\partial\Omega)}\big).
	\end{equation*}
The inequality above together with the observation \eqref{eq:obs} lead to 
\eqref{eq:robin-w2p-estimate}.
	
	Finally,  item (4) follows from the Schauder theory for oblique derivative problems. Indeed, the vector field $\vec{\nu}$ is uniformly oblique and the coefficients of both the differential and boundary operators have the required Hölder regularity. The result therefore follows from~\cite[Theorems~6.30 and~6.31]{gilbarg1998elliptic}.
\end{proof}

\begin{proposition}
	\label{prop:coupled-robin-regularity}
	Let $\Omega^\pm\subset\bb R^d$ be bounded domains of class $\mc C^{2,\beta}$, and let $\Lambda$ be a compact hypersurface of class $\mc C^{2,\beta}$ which is simultaneously relatively open and relatively closed in $\partial\Omega^-$ and in $\partial\Omega^+$. Set
	\begin{equation*}
		\Gamma^\pm:= \partial\Omega^\pm\setminus\Lambda\,,
	\end{equation*}
so that $\Lambda$ and $\Gamma^\pm$ are unions of connected components of $\partial\Omega^\pm$ and, in particular $\Gamma^\pm$ is either empty or has a positive distance from $\Lambda$.  Let $u^\pm\in\msf H^1(\Omega^\pm)$ be weak solutions of
	\begin{equation}\label{eq:appendix-coupled-robin}
		\begin{cases}
			2\lambda u^\pm-\Delta u^\pm \;=\; F^\pm, &\text{in }\Omega^\pm,\\[1mm]
			\partial_{\vec{\nu}^{\,\pm}}u^\pm \;+\; \alpha u^\pm \;=\; \alpha\operatorname{Tr}^{\mp}(u^\mp), &\text{on }\Lambda,\\[1mm]
			\partial_{\vec{\nu}^{\,\pm}}u^\pm+\alpha u^\pm \;=\; 0, &\text{on }\Gamma^\pm,
		\end{cases}
	\end{equation}
	where the last condition is omitted whenever $\Gamma^\pm=\varnothing$. If $F^\pm\in\mc C^{0,\beta}(\overline{\Omega^\pm})$, then
	\begin{equation*}
		u^\pm\in\mc C^{2,\beta}(\overline{\Omega^\pm}).
	\end{equation*}
	In particular, all the boundary conditions in~\eqref{eq:appendix-coupled-robin} hold pointwise.
\end{proposition}

Here, the sets $\Gamma^\pm$ represent the additional boundary components arising from the localization procedure. In our application,
\begin{equation*}
	\Omega^- \;=\; \Sigma^-, \qquad \Omega^+ \;=\; \Sigma^+\cap\; B|_R,
\end{equation*}
so that
\begin{equation*}
	\Gamma^- \;=\; \varnothing, \qquad \Gamma^+ \;=\; \partial B_R\,,\qquad\text{and}\qquad \Lambda=\partial\Sigma
\end{equation*}
is at positive distance from $B_R$ by the choice of $R$.
Thus, $\Gamma^\pm$ are not related to the two copies of the membrane, but only to the artificial boundary introduced to reduce the exterior problem to a bounded domain.

\begin{proof}
	We first improve the regularity of $u^\pm$ from $\msf H^1$ to $\msf W^{2,p}$ for some $p>d$. Since $u^\pm\in\msf H^1(\Omega^\pm)$, and $\Lambda$ and $\Gamma^\pm$ are disjoint, the trace theorem gives
	\begin{equation*}
		\operatorname{Tr}^{\pm}(u^\pm)\one_\Lambda \in \msf{H}^{1/2}(\Lambda).
	\end{equation*}
	Consequently, the boundary data $\psi^\pm \;:=\; \alpha\operatorname{Tr}^{\mp}(u^\mp)\one_\Lambda$ belongs to $\msf H^{1/2}(\Lambda)$. Extending $\psi^\pm$ by zero to $\Gamma^\pm$, when this set is nonempty, we obtain $\psi^\pm \;\in\; \msf W^{1-1/2,2}(\partial\Omega^\pm)$. Below we use without comments that extension and the above arguments show that it does not interfere with any regularity considerations. Since $F^\pm\in\mc C^{0,\beta}(\overline{\Omega^\pm})\subset L^2(\Omega^\pm)$, Proposition~\ref{prop:robin-regularity-tools} applied with $p=2$ yields
	\begin{equation}\label{eq:first-robin-bootstrap}
		u^\pm\in\msf W^{2,2}(\Omega^\pm).
	\end{equation}
	
	We now iterate this argument. Choose a finite increasing sequence
	\begin{equation*}
		2 \;=\; p_0 \;<\; p_1 \;<\; \cdots \;<\; p_m
	\end{equation*}
	such that
	\begin{equation}\label{eq:bootstrap-exponents}
		\frac{1}{p_{k+1}} \;\geq\; \frac{1}{p_k}-\frac{1}{d}, \qquad k=0,\ldots,m-1,
	\end{equation}
	and $p_m>d$. Such a finite sequence can be obtained by taking equality in~\eqref{eq:bootstrap-exponents} while the right-hand side is positive, and then choosing any finite exponent larger than $d$. Suppose, for some $k<m$, that
	\begin{equation*}
		u^\pm\in\msf W^{2,p_k}(\Omega^\pm).
	\end{equation*}
	By the trace theorem,
	\begin{equation*}
		\operatorname{Tr}^{\pm}(u^\pm) \;\in\; \msf{W}^{2-1/p_k,p_k}(\Lambda).
	\end{equation*}
	Since $\Lambda$ has dimension $d-1$, condition~\eqref{eq:bootstrap-exponents} implies
	\begin{equation*}
		2 \;-\; \frac{1}{p_k} \;-\; \frac{d-1}{p_k} \;\geq\; 1 \;-\; \frac{1}{p_{k+1}} \;-\; \frac{d-1}{p_{k+1}}.
	\end{equation*}
	Hence, by the Sobolev embedding theorem on $\Lambda$,
	\begin{equation}\label{eq:boundary-bootstrap}
		\msf{W}^{2-1/p_k,p_k}(\Lambda) \hookrightarrow \msf{W}^{1-1/p_{k+1},p_{k+1}}(\Lambda)\,.
	\end{equation}
	Therefore,
	\begin{equation*}
		\psi^\pm \;\in\; \msf{W}^{1-1/p_{k+1},p_{k+1}}(\partial\Omega^\pm).
	\end{equation*}
	
	Moreover, the Sobolev embedding theorem in $\Omega^\pm$, together with~\eqref{eq:bootstrap-exponents}, gives $u^\pm \;\in\; L^{p_{k+1}}(\Omega^\pm)$. Since $F^\pm$ are bounded, we also have $F^\pm \;\in\; L^{p_{k+1}}(\Omega^\pm)$. Applying again Proposition~\ref{prop:robin-regularity-tools}, now with exponent $p_{k+1}$, yields
	\begin{equation*}
		u^\pm \;\in\; \msf W^{2,p_{k+1}}(\Omega^\pm)\,.
	\end{equation*}
	Starting from~\eqref{eq:first-robin-bootstrap} and iterating this argument, we obtain
	\begin{equation*}
		u^\pm \;\in\; \msf W^{2,p_m}(\Omega^\pm), \qquad p_m \;>\; d.
	\end{equation*}
	
	By Morrey's inequality,
	\begin{equation*}
		u^\pm\in\mc C^{1,\gamma}(\overline{\Omega^\pm}), \qquad \gamma \;:=\; 1 \;-\; \frac{d}{p_m} \;>\; 0.
	\end{equation*}
	Set
	\begin{equation*}
		\theta \;:=\; \min\{\gamma,\beta\}.
	\end{equation*}
	The restrictions of $u^\pm$ to $\Lambda$ then belong to $\mc C^{1,\theta}(\Lambda)$. Consequently,
	\begin{equation*}
		\psi^\pm \;=\; \alpha\operatorname{Tr}^{\mp}(u^\mp) \;\in\; \mc C^{1,\theta}(\partial\Omega^\pm).
	\end{equation*}
	Since
	\begin{equation*}
		F^\pm\in\mc C^{0,\beta}(\overline{\Omega^\pm}) \;\subset\; \mc C^{0,\theta}(\overline{\Omega^\pm})\,,
	\end{equation*}
	the Schauder part of Proposition~\ref{prop:robin-regularity-tools} gives
	\begin{equation}\label{eq:first-schauder-bootstrap}
		u^\pm \;\in\; \mc C^{2,\theta}(\overline{\Omega^\pm}).
	\end{equation}
	
	It remains to recover the original exponent $\beta$. From~\eqref{eq:first-schauder-bootstrap}, the restrictions of $u^\pm$ to $\Lambda$ are of class $\mc C^{2,\theta}$. Since $\Lambda$ is compact and $\beta<1$, it follows that
	\begin{equation*}
		\operatorname{Tr}^{\pm}(u^\pm) \;\in\; \mc C^{1,\beta}(\Lambda).
	\end{equation*}
	Indeed, the first tangential derivatives of the traces are continuously differentiable and therefore Lipschitz on the compact hypersurface $\Lambda$.
	
	Thus,
	\begin{equation*}
		\psi^\pm \;=\; \alpha\operatorname{Tr}^{\mp}(u^\mp) \;\in\; \mc C^{1,\beta}(\partial\Omega^\pm).
	\end{equation*}
	Applying once again the Schauder estimate, now with exponent $\beta$, gives
	\begin{equation*}
		u^\pm \;\in\; \mc C^{2,\beta}(\overline{\Omega^\pm}).
	\end{equation*}
	The Robin conditions therefore hold in the classical pointwise sense on every component of $\partial\Omega^\pm$.
\end{proof}

\begin{proposition}
	\label{prop:exterior-decay}
	Fix $R_0>0$ and let $u \in L^2(B_{R_0}^\complement)\cap\mc C^2(B_{R_0}^\complement)$	satisfy
	\begin{equation}\label{eq:homogeneous-exterior-equation}
		\lambda u \;-\; \frac12\Delta u \;=\; 0 \qquad\text{in }B_{R_0}^\complement.
	\end{equation}
	Then, for every $\theta\in(0,1)$, there exists a constant $	C= C(d,\lambda,\theta)<\infty$
	such that, whenever $B_2(x)\subset B_{R_0}^\complement$,
	\begin{equation}\label{eq:exterior-local-estimate}
		\|u\|_{\mc C^{2,\theta}(\overline{B_1(x)})} \;\leq\; C\|u\|_{L^2(B_2(x))}.
	\end{equation}
	Consequently,
	\begin{equation}\label{eq:homogeneous-exterior-decay}
		\lim_{|x|\to\infty} \|u\|_{\mc C^{2,\theta}(\overline{B_1(x)})} \;=\; 0\,.
	\end{equation}
	In particular,
	\begin{equation*}
		\lim_{|x|\to\infty}D^\gamma u(x) \;=\; 0, \qquad |\gamma| \;\leq\; 2.
	\end{equation*}
\end{proposition}

\begin{proof}
	It follows from~\eqref{eq:homogeneous-exterior-equation} that $	\Delta u \;=\; 2\lambda u$.	Therefore,
	\begin{equation*}
		\Delta(u^2) \;=\; 2u\Delta u \;+\; 2|\nabla u|^2 \;=\; 4\lambda u^2+2|\nabla u|^2 \;\geq\; 0.
	\end{equation*}
	Hence, $u^2$ is subharmonic in $B_{R_0}^c$. Fix $x\in\bb R^d$ such that $B_2(x)\subset B_{R_0}^\complement$. For every $y\in B_{3/2}(x)$, we have
$B_{1/2}(y) \subset B_2(x)$. 	By the sub-mean-value inequality~\cite[Theorem 2.1, page 14]{gilbarg1998elliptic},
	\begin{equation*}
		|u(y)^2| \;\leq \;\frac{1}{|B_{1/2}|}\int_{B_{1/2}(y)}u(z)^2\,\dd z \;\leq\; \frac{1}{|B_{1/2}|}\|u\|_{L^2(B_2(x))}^2.
	\end{equation*}
	Taking the supremum over $y\in B_{3/2}(x)$, we obtain
	\begin{equation}\label{eq:exterior-linfty-estimate}
		\|u\|_{L^\infty(B_{3/2}(x))} \;\leq\; C_0\|u\|_{L^2(B_2(x))},
	\end{equation}
	where $C_0=C_0(d)<\infty$. Since the equation has constant coefficients, the interior Schauder estimate~\cite[Theorem 6.2 and Corollary 6.3, pages 92--93]{gilbarg1998elliptic} gives
	\begin{equation*}
		\|u\|_{\mc C^{2,\theta}(\overline{B_1(x)})} \;\leq\; C_1\left(\|u\|_{L^\infty(B_{3/2}(x))} \;+\; \|\lambda u \;-\; \pfrac{1}{2}\Delta u\|_{\mc C^{0,\theta}(\overline{B_{3/2}(x)})}\right)\,.
	\end{equation*}
	The second term on the right-hand side vanishes by \eqref{eq:homogeneous-exterior-equation}. Combining this estimate with \eqref{eq:exterior-linfty-estimate}, we conclude that
	\begin{equation*}
		\|u\|_{\mc C^{2,\theta}(\overline{B_1(x)})} \;\leq\; C\|u\|_{L^2(B_2(x))}.
	\end{equation*}
	The constant $C$ is independent of $x$, since all the balls involved have fixed radii and the equation is invariant under translations. This proves
	\eqref{eq:exterior-local-estimate}.	
	Finally, whenever $|x|>R_0+2$, we have $B_2(x) \subset B_{|x|-2}^c$
	and hence
	\begin{equation*}
		\|u\|_{\mc C^{2,\theta}(\overline{B_1(x)})} \;\leq\; C\|u\|_{L^2(B_{|x|-2}^c)}.
	\end{equation*}
	Since $u\in L^2(B_{R_0}^c)$, then $\lim_{R\to\infty}\|u\|_{L^2(B_R^c)} = 0$.
	Letting $|x|\to\infty$ proves \eqref{eq:homogeneous-exterior-decay}. The final assertion follows directly from the definition of the $\mc C^{2,\theta}$-norm.
\end{proof}

\section{Occupation time estimates of the random walk near the membrane}\label{sec:localtime}
In this section we prove occupation time estimates of the random walk near the membrane that will be necessary in the proof of the functional central limit theorem in Theorem~\ref{thm:scaling-limit}. 
To that end define the set of lattice points adjacent to the membrane $\Lambda$ by
\begin{equation*}
	\mc{E}_\Lambda^{N} \;:=\; \big\{z\in\Sigma^\pm\cap\bb{Z}^d_{N} : \exists y\in \Sigma^\mp\cap \bb{Z}^d_{N}, \|z-y\| = N^{-1}\big\}\,.
\end{equation*}
Moreover, for a set $A\subset\bb{Z}_N^d$ and an integer $m\geq1$, we define its occupation time by
\begin{equation}\label{def:Occupations}
	\mc{O}_m^N(A) \;:=\; \sum_{k=0}^{m-1}\one\left\{\pfrac{1}{N}X_k^N\in A\right\}\,,
\end{equation}
and we abbreviate $Z_k^N=\tfrac{1}{N} X_k^N$.
Recall \eqref{eq:rescaledRW} and note that
\begin{equation*}
	\iota_N\big(Z_m^N\big) \;=\; B_{m/(dN^2)}^N, \qquad m\geq0.
\end{equation*}

The main result in this section is the following.
\begin{proposition}\label{thm:localtime}
	For every $T > 0$, there exists a constant $\kappa_T < \infty$ such that, for every $N$ and every $0 < h \leq T$,
	\begin{equation}\label{eq:localtime}
		\sup_{y \in \bb{Z}_N^d}\bb{E}^N_y\big[\mc{O}_{\lfloor dhN^2 \rfloor}^N\big(\mc{E}_\Lambda^N\big)\big] \;\leq\; \kappa_T(1 \;+\; N\sqrt{h})\,.
	\end{equation}
\end{proposition}
\begin{remark}\label{prop:second_moment}\rm
	For every nonempty set $A\subset\bb{Z}_N^d$, every $y\in\bb{Z}_N^d$, and every $m,N\in\bb{N}$, it holds that
	\begin{equation}\label{eq:second_moment_bound}
		\bb{E}_y^N\big[\mc{O}_m(A)^2\big] \;\leq\; \bb{E}_y^N\big[\mc{O}_m(A)\big] \;+\; 2\bb{E}_y^N\big[\mc{O}_m(A)\big]\cdot\sup_{z\in A}\bb{E}_z^N\big[\mc{O}_m(A)\big]\,,
	\end{equation}
	that is, first moment bounds leads to second moment bounds.
	Indeed, by the definition of the occupation time
	\begin{equation}\label{eq:second_moment}
		\bb{E}_y^N\big[\mc{O}_m(A)^2\big] \;=\; \bb{E}_y^N\bigg[\sum_{k=0}^{m-1}\one\big\{Z_k^N\in A\big\} \;+\; 2\sum_{0\leq k<l<m}\one\big\{Z_k^N\in A,\,Z_l^N\in A\big\}\bigg].
	\end{equation}
	The first term on the right-hand side of \eqref{eq:second_moment} is equal to $\bb{E}_y^N\big[\mc{O}_m(A)\big]$. For the second term, the Markov property of $Z^N$ gives
	\begin{equation*}
		\begin{split}
			\bb{E}_y^N\bigg[\sum_{0\leq k<l<m}\one\big\{Z_k^N\in A,\,Z_l^N\in A\big\}\bigg]
			&=\; \bb{E}_y^N\bigg[\sum_{k=0}^{m-1}\one\big\{Z_k^N\in A\big\}\bb{E}_{Z_k^N}^N\bigg[\sum_{j=1}^{m-1-k}\one\big\{Z_j^N\in A\big\}\bigg]\bigg]\\
			&\leq\; \bb{E}_y^N\big[\mc{O}_m(A)\big]\cdot\sup_{z\in A}\bb{E}_z^N\big[\mc{O}_m(A)\big],
		\end{split}
	\end{equation*}
	where the inner sum is understood to be zero when $k=m-1$. Combining this estimate with \eqref{eq:second_moment} proves~ \eqref{eq:second_moment_bound}.
\end{remark} 
Important ingredients in the proof of the above result are the 
\textit{tubular neighborhoods}, or boundary layer, of the interface given by
\begin{equation}\label{def:tube}
	\mc{T}_N \;:=\; \Big\{z\in\bb{Z}_N^d \colon |\rho(z)|\leq\pfrac{1}{N}\Big\}\,,
\end{equation}
and
\begin{equation*}
	\mc{T}_N^\star \;:=\; \left\{z\in\bb{Z}_N^d:|\rho(z)|\leq\pfrac{2}{N}\right\}.
\end{equation*}
Since every point of $\mc{E}_\Lambda^N$ is the endpoint of an edge of length $1/N$ crossing $\Lambda$, we have $\mc{E}_\Lambda^N \;\subset\; \mc{T}_N$. 
Thus, for every $m\geq1$, $\mc{O}_m^N(\mc{E}_\Lambda^N) \;\leq\; \mc{O}_m^N(\mc{T}_N)$, where we recall $\mc{O}_m^N$ from \eqref{def:Occupations}.
Consequently, any upper bound on the occupation count of the tubular neighborhood $\mc{T}_N$ also yields an upper bound for the occupation count of the discrete boundary set $\mc{E}_\Lambda^N$. It is therefore enough to control $\mc{O}_m^N(\mc{T}_N)$.
Consider the following exit time
\begin{equation*}
	\theta_N^\star \;:=\; \inf\big\{m\geq0:Z_m^N\notin\mc{T}_N^\star\big\}\,.
\end{equation*}

\begin{lemma}\label{lem:exit-layer}
There exists a constant $\kappa_1<\infty$ independent of $N$, and $N_0\in \bb N$ which depends on $d$ and the norm of $D^2\rho$ in $U_{r_0}$ with $r_0$ from below \eqref{eq:tubular}, such that, for every $N\geq N_0$,
\begin{equation}\label{eq:exit-layer}
	\sup_{z\in\mc{T}_N^\star}\bb{E}_z^N\big[\theta_N^\star\big]\leq\kappa_1.
\end{equation}
\end{lemma}
\begin{proof}
	In this proof $C$ is a constant that does not depend on $N$ or any of the chosen points, and may change from line to line. 
	Fix $z\in\mc{T}_N^\star$ and set $\sigma=\operatorname{sgn}(\rho(z))$. Recall that $|\nabla\rho(z)|=1$, so that there is a coordinate direction $v=\pm e_j$ such that $\sigma\langle \nabla\rho(z),v\rangle\geq \tfrac{1}{\sqrt{d}}$. Now consider a random walk trajectory that starts at $z$ and does $k\leq L:=\lceil 2\sqrt{d}\rceil +1$ steps in direction $v$. We first note that after each such step in direction $v$ the random walk stays on the same side. Indeed, by Taylor's formula and the fact that $\rho$ is a $C^{3,\beta}$-function in the tubular neighborhood~$U_{r_0}$ 
\begin{equation*}
	\sigma \rho\Big(z+\frac{kv}{N}\Big)=\sigma \rho(z) \;+\; \frac{k}{N} \sigma \langle \nabla \rho(z), v\rangle +O(k^2N^{-2})
	\;\geq\; |\rho(z)| \;+\; \frac{k}{\sqrt{d}N} \;-\; \frac{CL^2}{N^2} \;>\; 0\,. 
\end{equation*}
Here, the last inequality holds provided $N$ is large enough. We moreover note that the constant $C$ above is uniform over all $z\in\mc{T}_N^\star$ and all $k\leq L$, again by the fact that $\rho$ is $C^{3,\beta}$ in the tubular neighborhood $U_{r_0}$.
 We moreover see from the above calculations that after at most $L$ steps the random walk exits $\mc{T}_N^\star$,  since
 \begin{equation*}
 	\frac{2\sqrt{d}+1}{\sqrt{d}N} - \frac{CL^2}{N^2} \;=\; \frac{2}{N}+ \frac{1}{N\sqrt{d}} - \frac{CL^2}{N^2}\,,
 \end{equation*}
which is bigger than $2/N$ for large $N$. We will now compute a lower bound for the probability of such path. Note first that given any point $z'$ on that path, the direction $v$ is never a crossing direction. Let us estimate  the probability  of such paths. 
 
There are two cases to be distinguished.
\begin{itemize}
	\item[\rm{(1)}] $-v$ is a crossing direction: In that case by~\eqref{eq:weights} and Proposition~\ref{prop:differential_geometry}, the transition weight $\gamma_{Nz',Nz'+v}^N$ becomes
	\begin{equation*}
		|\eta_j(u_{-v})| \;=\; |\langle \nabla \rho(u_{-v}), v\rangle| \;\geq\; |\langle \nabla \rho(z'),v\rangle| \;-\; \frac{C}{N}\,,
	\end{equation*}
where the last relation follows from the smoothness of $\nabla\rho$, which in particular implies the Lipschitz continuity of $z\mapsto \nabla\rho(z)$ on the tubular neighborhood $U_{r_0}$. Since $|z-z'|\leq \tfrac{L}{N}$ the Lipschitz continuity also guarantees that
\begin{equation*}
		|\eta_j(u_{-v})|\geq |\langle \nabla \rho(z),v\rangle| -\frac{C(L+1)}{N}
		\;\geq\; \frac{1}{\sqrt{d}} \;-\; \frac{C(L+1)}{N}
		\;\geq\; \frac{1}{2\sqrt{d}}
\end{equation*}
provided that $N$ is large enough.
\item[\rm{(2)}] $-v$ is not a crossing direction: We have two cases, distinguishing whether $m_N(Nz')$ is zero. We claim that in both cases $\gamma_{Nz',Nz'+v}^N=1$. If $m_N(Nz')=0$, this is immediate from definition \eqref{eq:weights}. Otherwise, $\operatorname{sgn}(\rho(z')) \langle \nabla \rho(z'), v\rangle > 0$, in which case the claim follows from the fourth case of~\eqref{eq:weights}.
\end{itemize} 
It follows from the two items above that each step of the random walk has probability at least 
\begin{equation*}
\frac{1}{2d}\cdot \frac{1}{2\sqrt{d}} \;=\; :p_0\,.
\end{equation*}
Thus, 
\begin{equation*}
	\inf_{z\in\mc{T}_N^\star}\bb P_z(\theta_N^\star \leq L)\;\geq\; p_0^L\,.
\end{equation*}
The Markov property therefore yields that for any $q\in \bb N$
\begin{equation*}
	\sup_{z\in\mc{T}_N^\star}\bb P_z(\theta_N^\star >qL)\;\leq\; (1 - p_0^L)^q\,.
\end{equation*}
From that it readily follows that
\begin{equation*}
	\sup_{z\in \mc{T}_N^\star}\bb E_z(\theta_N^\star) \;=\; \sup_{z\in \mc{T}_N^\star}\sum_{\ell =1}^\infty\bb P_z(\theta_N^\star\geq \ell )\;\leq\; L p_0^{-L}\,,
\end{equation*}
which finishes the proof.
\end{proof}
Recall that $\rho$ is of class $C^{3,\beta}$ on $\overline{\mc U}_{r_0}$ defined in~\eqref{eq:tubular}.
Choose
\begin{equation}\label{eq:choice-K}
	K \;>\; \sup_{y\in\overline{\mc{U}}_{r_0}}|\Delta\rho(y)|.
\end{equation}
We define
\begin{equation}\label{eq:discrete-exponential-barrier}
	\Phi_{N}(y) \;:=\;e^{K|\rho(y)|}-e^{K/N}.
\end{equation}

\begin{lemma}\label{lem:discrete-exponential-barrier}
There exists $N_0\in\bb{N}$ such that, for every $N\geq N_0$ and any $y\in\bb{Z}_N^d$  with
\begin{equation*}
	\pfrac{1}{N}\;<\;|\rho(y)|\;<\;\frac{r_0}{2}\,,
\end{equation*}
we have for every $N\geq N_0$
\begin{equation}\label{eq:discrete-subharmonicity}
	\pfrac{1}{2d}\sum_{j=1}^d\left[\Phi_{N}\left(y+\pfrac{\vec{e}_j}{N}\right)+\Phi_{N}\left(y-\pfrac{\vec{e}_j}{N}\right)-2\Phi_{N}(y)\right] \;\geq\;0.
\end{equation}
\end{lemma}

\begin{proof}
Fix $y$ as in the statement of the lemma. We then see that the function $\rho$ does not change its sign in the closed ball $\overline{B}_{1/N}(y)$. Taking $\sigma= \mathrm{sgn}(\rho(y))$, we  write 
$\Phi_N(y) = e^{K\sigma \rho(y)}-e^{K/N}$.
Since $|\nabla\rho|=1$ on $\mc{U}_{r_0}$, we  have
\begin{equation*}
\begin{split}
	\Delta\Phi_{N}(y)
	&=K^2e^{K|\rho(y)|}|\nabla \rho(y)|^2+Ke^{K|\rho(y)|}\sigma\Delta \rho(y)\\
	&=Ke^{K|\rho(y)|}\big(K+\sigma\Delta\rho(y)\big).
\end{split}
\end{equation*}
By \eqref{eq:choice-K}, we have that $K+\sigma\Delta\rho(y) \geq K-|\Delta\rho(y)| >0$. Consequently, there exists some $a>0$ such that
\begin{equation}\label{eq:Phiuniform}
	\Delta\Phi_{N}(y) \;\geq\;a
\end{equation}
uniformly for all points $y$ as in the statement.

Note that there exists $N_0\in\bb N$ such that for all $N\geq N_0$ and all $j\in\{1,2,\ldots, d\}$ the segment $[y-e_j/N, y+e_j/N]$ is fully contained in $\mc{U}_{r_0}$ and does not intersect $\Lambda$. Fixing $N\geq N_0$ we see
that for all $j\in\{1,2,\ldots, d\}$ the functions $f_j^{\pm}:[0,1]\to \bb R$ defined via  
$f_j^{\pm}(t)= \Phi_N(y\pm t \pfrac{\vec{e}_j}{N})$ are three times continuously differentiable. We can therefore write  using Taylor's formula for some $t_j^\pm\in(0,1)$
\begin{equation}\label{eq:Taylorprep}
	\begin{aligned}
\Phi_N(y\pm \pfrac{\vec{e}_j}{N} ) \;&=\; f_j^{\pm}(1) \;=\; f_j^{\pm}(0) \;+\; (f_j^{\pm})'(0) \;+\; \frac12 (f_j^{\pm})''(0) \;+\; \frac16 (f_j^{\pm})'''(t_j^\pm) \\
&=\; \Phi_N(y) \;\pm\;  \frac{\partial_j\Phi_N(y)}{N} \;+\; \frac{\partial_{jj}\Phi_N(y)}{2N^2} \;\pm\; \frac{\partial_{jjj}\Phi_N(y\pm t_j^\pm\pfrac{\vec{e}_j}{N})}{6N^3}\,.
\end{aligned}
\end{equation}
To continue, note that the signed distance function is of order $C^{3,\beta}$ in $\mc U_{r_0}$, hence its third derivatives are uniformly bounded in that set $\mc U_{r_0}$.  Since $[y-e_j/N, y+e_j/N]$ does not cross $\Lambda$, we see that the same is true for $\Phi_N$. Hence, summing over all $j=1,2,\ldots, d$ in~\eqref{eq:Taylorprep} we see that there exists a constant $M$ such that 
\begin{equation*}
	\pfrac{1}{2d}\sum_{j=1}^d\left[\Phi_{N}\left(y + \pfrac{\vec{e}_j}{N}\right) \;+\; \Phi_{N}\left(y - \pfrac{\vec{e}_j}{N}\right) \;-\; 2\Phi_{N}(y)\right] \;\geq\; \pfrac{1}{2dN^2}\Delta\Phi_{N}(y) \;-\; \frac{M}{N^3}.
\end{equation*}
By~\eqref{eq:Phiuniform}, the right-hand side is nonnegative for every sufficiently large $N$, proving \eqref{eq:discrete-subharmonicity}.
\end{proof}

We define a sequence of stopping times via
\begin{equation}\label{eq:stoppingTime1}
	\tau_1 \;:=\; \inf\{m\geq 0: Z_m^N\in \mc{T}_N\}\,,
\end{equation}
and recursively, for $k\geq 1$
\begin{equation}\label{eq:stoppingTimek}
	\sigma_k \;:=\; \inf\big\{m>\tau_k:Z_m^N\notin\mc{T}_N^\star\big\}, \qquad
	\tau_{k+1} \;:=\; \inf\big\{m>\sigma_k:Z_m^N\in\mc{T}_N\big\}.
\end{equation}
Thus $\tau_k$ is the beginning of the $k$-th visit to $\mc{T}_N$ following an exit from $\mc{T}_N^\star$, while $\sigma_k$ is the first subsequent exit from $\mc{T}_N^\star$.

Moreover, for an integer $m\geq1$, let $\mathscr{N}_m$ denote the number of entrances into $\mc{T}_N$ before time $m$, that is,
\begin{equation*}
	\mathscr{N}_m \;:=\; \sup\big\{k\geq1:\tau_k<m\big\},
\end{equation*}
with the convention that $\mathscr{N}_m=0$ if $\tau_1\geq m$. We then have the following result.

\begin{lemma}
\label{lem:number-excursions-deterministic}
For every $T>0$, there exists a constant $\kappa_T<\infty$ such that, for every $N$ sufficiently large and every integer $1\leq m\leq dTN^2$,
\begin{equation}\label{eq:number-excursions-deterministic}
	\sup_{x\in\bb{Z}_N^d}\bb{E}_x^N\big[\mathscr{N}_m\big] \;\leq\; \kappa_T\big(1+\sqrt{m}\big)\,.
\end{equation}
\end{lemma}

\begin{proof}
Fix $A\geq2$. Choose $h_0>0$ sufficiently small and $N_0\in\bb{N}$ sufficiently large so that
\begin{equation*}
	A\sqrt{h_0} \;+\; \pfrac{6}{N_0} \;\leq\; \tfrac{r_0}{2}\,.
\end{equation*}
Suppose first that $N\geq N_0$ and $1\leq m\leq h_0N^2$, and set
\begin{equation*}
	r_{m,N} \;:=\; \pfrac{5+A\sqrt{m}}{N}, \;\qquad\; H_r \;:=\; \inf\big\{j\geq0:|\rho(Z_j^N)|\geq r_{m,N}\big\}\,.
\end{equation*}
If $z=Z_{\sigma_k}^N$, then
\begin{equation*}
	\pfrac{2}{N} \;<\; |\rho(z)| \;\leq\; \pfrac{3}{N}.
\end{equation*}
Therefore,
\begin{equation}\label{eq:optional0}
	\Phi_N(z)\;\geq\; e^{\tfrac{K}{N}}(e^{\tfrac{K}{N}}-1)\;\geq\; \frac{K}{N}\,.
\end{equation}
Next, define $H=H_r\wedge \tau_1$, and note that before time $H$ the walk is a simple random walk since the initial point is  $z=Z_{\sigma_k}^N$. Therefore $H<\infty$ and $(\Phi_N(Z_{k\wedge H}^N))_{k\geq 0}$ is a sub-martingale. If $H=\tau_1$, then $|\rho(Z_{H}^N)|\leq \tfrac{1}{N}$ and hence
\begin{equation}\label{eq:less}
	\Phi_N(Z_H^N)\;\leq \; 0\,.
\end{equation}
 Otherwise, if $H=H_r$, then $|\rho(Z_H^N)|\leq \tfrac{6+A\sqrt{m}}{N}$. This implies that
\begin{equation*}
	\Phi_N(Z_H^N)\;\leq\; e^{\tfrac{K}{N}} \Big(e^{K r_{m,N}}-1\Big)\;\leq\; C r_{m,N}\,.
\end{equation*}
Hence, by the Optional Stopping Theorem and \eqref{eq:less}
\begin{equation}\label{eq:optional}
	\Phi_N(z)\;\leq\; \bb E_z^N(\Phi_N(Z_H^N))\;\leq\; C r_{m,N} \bb P_z^N(H_r<\tau_1)\,.
\end{equation}
Putting together the  estimates \eqref{eq:optional0}  and \eqref{eq:optional}, we see that
\begin{equation}\label{eq:reach-deterministic-distance}
	\bb P_z^N(H_r<\tau_1)\;\geq\; \frac{c}{1+\sqrt{m}}\,.
\end{equation}
Now, note that if $r_{m,N}\leq|\rho(y)|\leq r_{m,N}+1/N$, then
\begin{equation*}
	d_{\bb R^d}(y,\mc{T}_N) \;\geq\; \pfrac{A\sqrt{m}}{N}.
\end{equation*}
Up to its first entrance into $\mc{T}_N$, the walk started from $y$ is a simple symmetric random walk. Hence, if $\{S_j:j\geq0\}$ denotes the simple symmetric random walk on $\bb{Z}^d$ started from the origin, Doob's maximal inequality gives
\begin{equation*}
	\bb{P}_y^N(\tau_1\leq m) \;\leq\; \bb{P}\left(\max_{0\leq j\leq m}|S_j|\geq A\sqrt{m}\right) \;\leq\; \frac{1}{A^2m}\bb{E}[|S_m|^2] \;=\; \frac{1}{A^2} \;\leq\; \frac{1}{4}\,.
\end{equation*}
Therefore, applying  the  Markov property and \eqref{eq:reach-deterministic-distance},
\begin{align}
	\bb{P}_z^N(\tau_1>m)    & \;\geq \;  \bb{P}_z^N(\tau_1>m, H_r<\tau_1)\notag \\
	& \;= \;  \sum_{k=1}^{\infty}\bb{P}_z^N( \tau_1> m\vee k, H_r=k)\notag \\
	& \;= \;  \sum_{k=1}^{\infty}\bb{E}_z^N\big[  \one_{\{H_r=k\}} \bb{E}_z^N[\one_{\{\tau_1> m\vee k\}}|\mc F_k]\big]\notag \\
	& \;\geq \;  \sum_{k=1}^{\infty}\bb{E}_z^N\big[  \one_{\{H_r=k\}} \bb{E}_z^N[\one_{\{\tau_1> m+ k\}}|\mc F_k]\big]\notag \\
	& \;\geq\; \frac{c}{1+\sqrt{m}} \;=:\; q_m. \label{eq:long-deterministic-excursion}
\end{align}
The strong Markov property at $\sigma_k$ now yields
\begin{equation*}
	\bb{P}_x^N(\tau_{k+1}<m) \;=\; \bb{E}_x^N\left[\one\{\sigma_k<m\}\bb{P}_{Z_{\sigma_k}^N}^N(\tau_1<m-\sigma_k)\right] \;\leq\; (1-q_m)\bb{P}_x^N(\tau_k<m)\,.
\end{equation*}
It follows that
\begin{equation*}
	\bb{P}_x^N(\tau_k<m) \;\leq\; (1-q_m)^{k-1}, \;\qquad\; k \;\geq\; 1,
\end{equation*}
and hence
\begin{equation*}
	\bb{E}_x^N[\mathscr{N}_m] \;=\; \sum_{k=1}^{\infty}\bb{P}_x^N(\tau_k<m)
	\;\leq\; \frac{1}{q_m} \;\leq\; C(1+\sqrt{m})\,.
\end{equation*}
For $h_0N^2<m\leq dTN^2$ we use a subadditivity property of $\mathscr{N}_m$. Denote by $\{\theta_n:n\geq 0\}$ the time shifts on path space. We claim that, for all integers $a,b\geq 1$,
\begin{equation}\label{eq:subadditivity-excursions}
	\mathscr{N}_{a + b} \;\leq\; \mathscr{N}_a + \mathscr{N}_b\circ\theta_a\,.
\end{equation}
Since $\mathscr{N}_a$ counts the number of $k$ with $\tau_k<a$, it suffices to show that the number of $k$ with $a\leq\tau_k<a+b$ is at most $\mathscr{N}_b\circ\theta_a$. To this end, let $\tau_j':=a+\tau_j\circ\theta_a$ and $\sigma_j':=a+\sigma_j\circ\theta_a$ be the times defined through \eqref{eq:stoppingTime1} and \eqref{eq:stoppingTimek} for the walk restarted at time $a$, and let $k_0:=\min\{k:\tau_k\geq a\}$. We show that $\tau_{k_0}\in\{\tau_1',\tau_2'\}$. 
\begin{enumerate}
	\item If $a\notin\bigcup_{k}(\tau_k,\sigma_k)$, then by the definition of the $\tau_k$ the walk does not visit $\mc{T}_N$ during $[a,\tau_{k_0})$ (this set is empty if $a=\tau_{k_0}$), and hence $\tau_1'=\tau_{k_0}$.
	\item Otherwise $a\in(\tau_{k_0-1},\sigma_{k_0-1})$, and the walk stays in $\mc{T}_N^\star$ during $[a,\sigma_{k_0-1})$. If $\tau'_1<\sigma_{k_0-1}$, then $\sigma'_1=\sigma_{k_0-1}$ and therefore $\tau'_2=\tau_{k_0}$. If $\tau_1'\geq\sigma_{k_0-1}$, then, since $Z^N_{\sigma_{k_0-1}}\notin\mc{T}_N$, the time $\tau_1'$ is the first entrance into $\mc{T}_N$ after $\sigma_{k_0-1}$, that is, $\tau_1'=\tau_{k_0}$.
\end{enumerate}
In all cases $\tau_{k_0}=\tau'_{j_0}$ for some $j_0\in\{1,2\}$. Since both sequences are generated by the same recursion from that time on, $\tau_{k_0+i}=\tau'_{j_0+i}$ for all $i\geq0$. Consequently,
\begin{equation}\label{eq:PathBound}
	\#\{k:\,a\leq\tau_k<a+b\} \;\leq\; \#\{j:\,\tau_j'<a+b\} \;=\; \mathscr{N}_b\circ\theta_a\,,
\end{equation}
which proves \eqref{eq:subadditivity-excursions}.

Now set $L_N:=\lfloor h_0N^2\rfloor$ and $J:=\lceil m/L_N\rceil$, and increase $N_0$ if necessary so that $L_N\geq h_0N^2/2$. Then $J\leq 1+2dT/h_0$. Iterating \eqref{eq:subadditivity-excursions} and using that $m\mapsto\mathscr{N}_m$ is nondecreasing, we get
\begin{equation*}
	\mathscr{N}_m \;\leq\; \sum_{i=0}^{J-1}\mathscr{N}_{L_N}\circ\theta_{iL_N}\,.
\end{equation*}
By the Markov property at the times $iL_N$ and the estimate for $m\leq h_0N^2$ established above,
\begin{equation*}
	\sup_{x\in\bb{Z}_N^d}\bb{E}_x^N[\mathscr{N}_m]
	\;\leq\; J\,\sup_{y\in\bb{Z}_N^d}\bb{E}_y^N[\mathscr{N}_{L_N}]
	\;\leq\; \Big(1 \;+\; \pfrac{2dT}{h_0}\Big)\,C\big(1 \;+\; \sqrt{h_0}\,N\big)
	\;\leq\; C_TN \;\leq\; \pfrac{C_T}{\sqrt{h_0}}\sqrt{m}\,,
\end{equation*}
where in the last step we used $m>h_0N^2$. This proves \eqref{eq:number-excursions-deterministic} for every sufficiently large $N$.
\end{proof}

\begin{proof}[Proof of Proposition~\ref{thm:localtime}]
Set $m:=\lfloor dhN^2\rfloor+1$. Since $\mc{E}_\Lambda^N\subset\mc{T}_N$,
\begin{equation*}
	\mc{O}_m^N(\mc{E}_\Lambda^N) \;\leq\; \sum_{k=1}^{\infty}\one\{\tau_k<m\}
	\big((\sigma_k\wedge m)-\tau_k\big)\,.
\end{equation*}
By the strong Markov property at $\tau_k$ and Lemma~\ref{lem:exit-layer} together with Lemma~\ref{lem:number-excursions-deterministic} (applied at time $T+1$), it follows that
\begin{equation*}
	\bb{E}_x^N\big[\mc{O}_m^N(\mc{E}_\Lambda^N)\big] \;\overset{\eqref{eq:exit-layer}}{\leq}\; C\sum_{k=1}^{\infty}\bb{P}_x^N(\tau_k<m) \;=\; C \bb{E}_x^N[\mathscr{N}_m] \;\overset{\eqref{eq:number-excursions-deterministic}}{\leq}\; C_T(1+\sqrt{m})\,.
\end{equation*}
Since $	\sqrt{m}\leq1+\sqrt{d}N\sqrt{h}$, the result follows.
\end{proof}

\section{Scaling limit of the random walks with a membrane}\label{sec:convergence}

In this section, we establish the convergence of the rescaled random walks to the $d$-dimensional snapping-out Brownian motion. The proof follows the classical compactness-and-identification strategy. We first prove tightness of the laws of the rescaled processes by means of Aldous' criterion, using the occupation estimate obtained in Section~\ref{sec:localtime} to control the contribution of the slow membrane. We then show that every subsequential limit solves the martingale problem associated with $\mathscr{L}_\Lambda$. Since this martingale problem is well posed, all subsequential limits have the same law, which yields convergence of the entire sequence.

The proof of Theorem~\ref{thm:scaling-limit} is divided into two steps. In Subsection~\ref{subsec:tightness}, we prove tightness of the sequence $\{\bb{P}_{x_N}^N:N\in\bb{N}\}$. In Subsection~\ref{subsec:identification}, we identify every limit point as the unique solution to the martingale problem associated with $\mathscr{L}_\Lambda$.

\begin{lemma}\label{lem:slow-membrane}
Consider the function $\boldsymbol{g}:\bb{R}^d\to\bb{R}$ given by $\boldsymbol{g}(z):=\|z\|^2$, and let $\boldsymbol{g}_\delta:\bb{Z}^d\to\bb{R}$ be its pullback, defined by
\begin{equation*}
	\boldsymbol{g}_\delta(x) \;:=\; \boldsymbol{g}(\delta x) \;=\; \|\delta x\|^2.
\end{equation*}
Then, there exist a compact set $\msf{K}\supset\Lambda$ and a constant $\hat{c}_1:=\hat{c}_1(\msf{K},d,\alpha)<\infty$ such that, for every $\delta\in(0,\min\{1,\alpha^{-1}\}]$, the generator $\msf{L}_{1/\delta}$ from \eqref{eq:generator}
\begin{equation}\label{eq:uniform-bound-generator}
	\sup_{x\in\bb{Z}^d}\big|\msf{L}_{1/\delta}\boldsymbol{g}_\delta(x)\big| \;\leq\; \hat{c}_1\delta.
\end{equation}
\end{lemma}

\begin{proof}
Suppose first that $\delta x\notin\mc{E}^{1/\delta}_\Lambda$. In this case, the dynamics is homogeneous in a neighborhood of $x$, and hence
\begin{equation*}
	\msf{L}_{1/\delta}\boldsymbol{g}_\delta(x) \;=\; \sum_{j=1}^d\pfrac{1}{2d}\Big[\|\delta(x+\vec{e}_j)\|^2+\|\delta(x-\vec{e}_j)\|^2-2\|\delta x\|^2\Big] \;=\; \delta^2.
\end{equation*}

Suppose now that $\delta x\in\mc{E}^{1/\delta}_\Lambda$. Let
\begin{equation*}
	\msf{K} \;:=\; \big\{z\in\bb{R}^d:\distR(z,\Lambda)\leq1\big\}.
\end{equation*}
Since $\delta x\in\mc{E}^{1/\delta}_\Lambda$ and $\delta\leq1$, we have $\delta x\in\msf{K}$. Hence, setting $R_{\msf{K}}:=\sup_{z\in\msf{K}}\|z\|<\infty$, for every $v\in\{\pm\vec e_1,\ldots,\pm\vec e_d\}$, we obtain
\begin{equation*}
	\Big|\|\delta(x+v)\|^2-\|\delta x\|^2\Big| \;=\; \big|2\delta\ip{\delta x}{v}+\delta^2\big| \;\leq\; 2R_{\msf{K}}\delta+\delta^2.
\end{equation*}

The holding term contributes zero to the generator. Since the transition probabilities are nonnegative and sum to one, it follows that
\begin{equation*}
	\big|\msf{L}_{1/\delta}\boldsymbol{g}_\delta(x)\big| \;\leq\; \sum_{v\in\{\pm\vec e_1,\ldots,\pm\vec e_d\}}p_{1/\delta}(x,x+v)\Big|\|\delta(x+v)\|^2-\|\delta x\|^2\Big| \;\leq\; (2R_{\msf{K}}+1)\delta.
\end{equation*}
Together with the homogeneous case, this proves \eqref{eq:uniform-bound-generator} with $\hat c_1:=2R_{\msf K}+1$.
\end{proof}

\begin{remark}\rm
The same argument can be applied to the identity function $\boldsymbol{g}:\bb{R}^d\to\bb{R}^d$, defined by $\boldsymbol{g}(z):=z$. If $\boldsymbol{g}_\delta(x):=\delta x$, then there exists a constant $\hat{c}_2<\infty$ such that
\begin{equation}\label{eq:uniform-bound-generator2}
	\sup_{x\in\bb{Z}^d}\big\|\msf{L}_{1/\delta}\boldsymbol{g}_\delta(x)\big\| \;\leq\; \hat{c}_2\delta.
\end{equation}
\end{remark}

Now, consider $f:\bb{Z}^d\to\bb{R}$. It is noteworthy that $f(X_m^{1/\delta})$ is integrable for every $m\geq0$. We define
\begin{equation*}
	\mc{M}^{1/\delta,f}_m \;:=\; f(X^{1/\delta}_m)-f(X^{1/\delta}_0)-\sum_{k=0}^{m-1}\msf{L}_{1/\delta}f(X^{1/\delta}_k).
\end{equation*}
It is a classical fact that, for every $\delta>0$ and every function $f:\bb{Z}^d\to\bb{R}$ such that $f(X_m^{1/\delta})$ is integrable for every $m\geq0$, the process $\{\mc{M}^{1/\delta,f}_m:m\geq0\}$ is a (Dynkin) martingale with respect to the natural filtration $\{\mc{F}^{X^{1/\delta}}_m:m\geq0\}$ generated by $X^{1/\delta}$.

\subsection{Tightness of the rescaled random walks}\label{subsec:tightness}

From this subsection on, we will consider $\delta^{-1} = N$, and we prove tightness of the sequence of rescaled processes $\{B^N:N\in\bb{N}\}$ in $\mc{D}([0,T],\bb{G})$. Since the state space $\bb{G}$ distinguishes the two sides of the membrane, the proof is divided into two steps. We first establish the tightness of the spatial projections of the rescaled walks in $\bb{R}^d$. We then control the probability that the walks change sides during a short time interval. Combining these two estimates will yield tightness of the original processes in $\bb{G}$.

Recall that $\pi:\bb{G}\to\bb{R}^d$ is the natural projection which forgets the side of the membrane, so that $\pi(u^\pm) = u$ for every $u\in\Lambda$. We define the projected process $Y^N:=\{Y_t^N:t\geq0\}$ by
\begin{equation*}
	Y_t^N \;:=\;\pi(B_t^N) \;=\;\pfrac{1}{N}X_{\lfloor dN^2t\rfloor}^N.
\end{equation*}

We first prove the tightness of the sequence $\{Y^N:N\in\bb{N}\}$ by means of Aldous' criterion; see \cite{aldous1978}.

\begin{lemma}\label{lem:spatial-tightness}
Assume that
\begin{equation}\label{eq:hipothesis-tightness}
	\sup_{N\in\bb{N}}\bb{E}^N\big[\|Y_0^N\|^2\big] \;<\; \infty.
\end{equation}
Then, for every $T>0$, the sequence of processes $\{Y_t^N:t\in[0,T]\}_{N\in\bb{N}}$ is tight in the Skorokhod space $\mc{D}([0,T],\bb{R}^d)$ equipped with the $J_1$ topology.
\end{lemma}

\begin{proof}
For the proof of tightness we use Aldous' criterion, which states that tightness follows if the following two conditions are satisfied
\begin{itemize}
	\item[\rm{1)}]
	\begin{equation*}	\lim_{M\to\infty}\sup_{N\in \bb N}\sup_{t\in[0,T]}\bb{P}^N\big(\|Y_t^N\|>M\big)=0\,;
	\end{equation*}
	\item[\rm{2)}]
	\begin{equation*}
		\lim_{\delta\downarrow0}\;\limsup_{N\to\infty}\;\sup_{\tau_N\in\mc{T}_T^N}\;\sup_{0\leq h\leq\delta}\bb{P}^N\big(\|Y^N_{(\tau_N+h)\wedge T}-Y^N_{\tau_N}\|>\eps\big) \;=\; 0\,.
	\end{equation*}
	Here $\mc{T}_T^N$ denotes the set of stopping times bounded by $T$ with respect to the natural filtration.
\end{itemize}
For notational convenience, let
\begin{equation*}
	k_t \;:=\; \lfloor dN^2t\rfloor, \qquad t\geq0.
\end{equation*}
Throughout the proof, $C$ denotes a positive constant that may depend on $T$ and the parameters of the model, but is independent of $N$, the stopping times and the time increments.

Fix $\eps>0$, let $M>0$ and consider a fixed $t\in[0,T]$. Define $f:\bb{R}^d\to\bb{R}$ by $f(z):=\|z\|^2$, and let $f_N:\bb{Z}^d\to\bb{R}$ be its pullback, given by
\begin{equation*}
	f_N(x) \;:=\; f\big(\pfrac{x}{N}\big) \;=\; \big\|\pfrac{x}{N}\big\|^2.
\end{equation*}
Since the walk has bounded jumps and \eqref{eq:hipothesis-tightness} holds, the Dynkin martingale associated with $X^N$ and $f_N$ is integrable and has mean zero. Hence, by Markov's inequality,
\begin{equation*}
\begin{split}
	\bb{P}^N\big(\|Y_t^N\|>M\big)
	\;&\leq\; \pfrac{1}{M^2}\bb{E}^N\big[\|Y_t^N\|^2\big]\\
	&=\; \pfrac{1}{M^2}\left\{\pfrac{1}{N^2}\bb{E}^N\big[\|X_0^N\|^2\big] \;+\; \bb{E}^N\left[\sum_{i=0}^{k_t-1}\msf{L}_Nf_N(X_i^N)\right]\right\}.
\end{split}
\end{equation*}
We split the last sum according to whether the walk lies at the discrete membrane or away from it. The computations of the proof of Lemma~\ref{lem:slow-membrane} yield
\begin{equation*}
\begin{split}
	&\bb{P}^N\big(\|Y_t^N\|>M\big)\\
	&\leq\; \pfrac{1}{M^2}\bigg\{\bb{E}^N\big[\|Y_0^N\|^2\big] \;+\; \pfrac{1}{N^2}\bb{E}^N\Big[\sum_{i=0}^{k_t-1}\one\big\{\pfrac{1}{N}X_i^N\notin\mc{E}_\Lambda^N\big\}\Big] \;+\; \pfrac{\hat{c}_1}{N}\bb{E}^N\Big[\sum_{i=0}^{k_t-1}\one\big\{\pfrac{1}{N}X_i^N\in\mc{E}_\Lambda^N\big\}\Big]\bigg\}\\
	&\leq\; \pfrac{1}{M^2}\left\{\bb{E}^N\big[\|Y_0^N\|^2\big] \;+\; \pfrac{k_t}{N^2} \;+\; \pfrac{\hat{c}_1}{N}\bb{E}^N\big[\mc{O}_{k_t}^N(\mc{E}_\Lambda^N)\big]\right\}.
\end{split}
\end{equation*}
By Proposition~\ref{thm:localtime}, uniformly over the initial distribution,
\begin{equation*}
	\bb{E}^N\big[\mc{O}_{k_t}^N(\mc{E}_\Lambda^N)\big] \;\leq\; C(1+N\sqrt{t}).
\end{equation*}
Since $k_t\leq dN^2t$, we conclude that
\begin{equation*}
	\bb{P}^N\big(\|Y_t^N\|>M\big) \;\leq\; \pfrac{1}{M^2}\left\{\bb{E}^N\big[\|Y_0^N\|^2\big] \;+\; dt \;+\; C\sqrt{t} \;+\; \pfrac{C}{N}\right\}.
\end{equation*}
Finally, by \eqref{eq:hipothesis-tightness}, we can choose $M$ sufficiently large so that the right-hand side is smaller than $\eps$, uniformly in $N$ and $t\in[0,T]$.

We now verify the second condition of Aldous' criterion. Let $\mc{G}_t^N:=\mc{F}_{k_t}^{X^N}$, and denote by $\mc{T}_T^N$ the set of $\mc{G}_t^N$-stopping times bounded by $T$. Fix $\eps>0$, $\tau_N\in\mc{T}_T^N$ and $h\in[0,T]$. For notational convenience, write
\begin{equation*}
	K_N \;:=\; k_{\tau_N}, \qquad L_N \;:=\; k_{(\tau_N+h)\wedge T}, \qquad m_N \;:=\; \lfloor dN^2h\rfloor+1.
\end{equation*}
Both $K_N$ and $L_N$ are bounded stopping times for the discrete filtration $\{\mc{F}_j^{X^N}\}_{j\geq 0}$. Indeed, for any $\mc{G}_t^N$-stopping time $\sigma$, the event $\{k_\sigma\leq j\}=\{\sigma<(j+1)/(dN^2)\}$ belongs to $\mc{F}_j^{X^N}$. Moreover,
\begin{equation}\label{eq:LNKN}
	0 \;\leq\; L_N-K_N \;\leq\; m_N \;\leq\; dN^2h+1.
\end{equation}
By Markov's inequality,
\begin{equation}\label{eq:Aldous1}
\begin{split}
	\bb{P}^N\big(\|Y^N_{(\tau_N+h)\wedge T}-Y^N_{\tau_N}\|>\eps\big)
	\;&\leq\; \pfrac{1}{\eps^2}\bb{E}^N\big[\|Y^N_{(\tau_N+h)\wedge T}-Y^N_{\tau_N}\|^2\big]\\
	&=\; \pfrac{1}{\eps^2}\bb{E}^N\Big[\big\|\pfrac{1}{N}X^N_{L_N}-\pfrac{1}{N}X^N_{K_N}\big\|^2\Big].
\end{split}
\end{equation}
Let $g:\bb{R}^d\to\bb{R}^d$ be the identity function and set $g_N(x):=g(x/N)$. Denote by $\mc{M}^{N,g}$ the Dynkin martingale associated with $X^N$ and $g_N$. Its decomposition gives
\begin{equation}\label{eq:Aldous3}
\begin{split}
	&\bb{E}^N\Big[\big\|\pfrac{1}{N}X^N_{L_N}-\pfrac{1}{N}X^N_{K_N}\big\|^2\Big]\\
	&\qquad=\; \bb{E}^N\Bigg[\bigg\|\mc{M}^{N,g}_{L_N}-\mc{M}^{N,g}_{K_N} \;+\; \sum_{j=K_N}^{L_N-1}\msf{L}_Ng_N(X_j^N)\bigg\|^2\Bigg]\\
	&\qquad\leq\; 2\bb{E}^N\Big[\big\|\mc{M}^{N,g}_{L_N}-\mc{M}^{N,g}_{K_N}\big\|^2\Big] \;+\; 2\bb{E}^N\Bigg[\bigg\|\sum_{j=K_N}^{L_N-1}\msf{L}_Ng_N(X_j^N)\bigg\|^2\Bigg].
\end{split}
\end{equation}
To estimate the second term on the right-hand side of \eqref{eq:Aldous3}, we use the uniform bound on the generator from \eqref{eq:uniform-bound-generator2}, together with \eqref{eq:second_moment_bound} and Proposition~\ref{thm:localtime}. To this end, define
\begin{equation*}
	A_N(h) \;:=\; \sup_{y\in N^{-1}\bb{Z}^d}\bb{E}_y^N\big[\mc{O}_{m_N}^N(\mc{E}_\Lambda^N)\big].
\end{equation*}
Since $m_N=k_h+1$, the additional step contributes at most one to the occupation time. Therefore, Proposition~\ref{thm:localtime} gives
\begin{equation*}
	A_N(h) \;\leq\; C(1+N\sqrt{h}).
\end{equation*}
Noting that $\msf{L}_Ng_N$ vanishes outside the discrete membrane, and applying the strong Markov property at $K_N$, we obtain by Remark~\ref{prop:second_moment} that
\begin{equation*}
\begin{split}
	\bb{E}^N\Bigg[\bigg\|\sum_{j=K_N}^{L_N-1}\msf{L}_Ng_N(X_j^N)\bigg\|^2\Bigg] \;&\overset{\eqref{eq:uniform-bound-generator2}}{\leq}\; \pfrac{\hat{c}_1^2}{N^2}\bb{E}^N\Bigg[\bigg(\sum_{j=K_N}^{L_N-1}\one\big\{\pfrac{1}{N}X_j^N\in\mc{E}_\Lambda^N\big\}\bigg)^2\Bigg]\\
	&\qquad\leq\; \pfrac{\hat{c}_1^2}{N^2}\bb{E}^N\Bigg[\bb{E}_{\pfrac{1}{N}X_{K_N}^N}^N\Big[\big(\mc{O}_{m_N}^N(\mc{E}_\Lambda^N)\big)^2\Big]\Bigg] \\ 
	&\qquad\leq\; \pfrac{\hat{c}_1^2}{N^2}\sup_{y\in N^{-1}\bb{Z}^d}\bb{E}_y^N\Big[\big(\mc{O}_{m_N}^N(\mc{E}_\Lambda^N)\big)^2\Big]\\
	&\qquad\overset{\eqref{eq:second_moment_bound}}{\leq}\; \pfrac{\hat{c}_1^2}{N^2}\big\{A_N(h) \;+\; 2A_N(h)^2\big\} \;\leq\; C\big(h \;+\; \pfrac{3\sqrt{h}}{N} \;+\; \pfrac{1}{N^2}\big).
\end{split}
\end{equation*}

It remains to control the martingale term in \eqref{eq:Aldous3}. Since $\one\{K_N\leq j<L_N\}$ is $\mc{F}_j^{X^N}$-measurable, the stopped martingale increments are orthogonal in $L^2(\Omega)$. Consequently,
\begin{equation}\label{eq:Aldous4}
\begin{split}
	&\bb{E}^N\Big[\big\|\mc{M}^{N,g}_{L_N} \;-\; \mc{M}^{N,g}_{K_N}\big\|^2\Big] \;=\; \bb{E}^N\Bigg[\bigg\|\sum_{j=0}^{k_T-1}\one\{K_N\leq j<L_N\}\big(\mc{M}^{N,g}_{j+1} \;-\; \mc{M}^{N,g}_j\big)\bigg\|^2\Bigg]\\
	&\qquad=\; \bb{E}^N\Bigg[\sum_{j=0}^{k_T-1}\one\{K_N\leq j<L_N\}\big\|\mc{M}^{N,g}_{j+1} \;-\; \mc{M}^{N,g}_j\big\|^2\Bigg]\\
	&\qquad=\; \bb{E}^N\Bigg[\sum_{j=0}^{k_T-1}\one\{K_N\leq j<L_N\}\bb{E}^N\Big[\big\|\mc{M}^{N,g}_{j+1} \;-\; \mc{M}^{N,g}_j\big\|^2 \,\Big|\, \mc{F}_j^{X^N}\Big]\Bigg].
\end{split}
\end{equation}
To estimate the conditional second moment of each martingale increment, observe that
\begin{equation*}
	\mc{M}^{N,g}_{j+1}-\mc{M}^{N,g}_j \;=\; \pfrac{1}{N}(X_{j+1}^N-X_j^N) \;-\; \msf{L}_Ng_N(X_j^N).
\end{equation*}
Therefore, by the basic inequality $\|a-b\|^2\leq2\|a\|^2+2\|b\|^2$ and \eqref{eq:uniform-bound-generator2},
\begin{equation}\label{eq:Aldous5}
\begin{split}
	&\bb{E}^N\Big[\big\|\mc{M}^{N,g}_{j+1}-\mc{M}^{N,g}_j\big\|^2 \,\Big|\, \mc{F}_j^{X^N}\Big]\\
	&\qquad\leq\; 2\bb{E}^N\Big[\big\|\pfrac{1}{N}(X_{j+1}^N-X_j^N)\big\|^2 \,\Big|\, \mc{F}_j^{X^N}\Big] \;+\; 2\big\|\msf{L}_Ng_N(X_j^N)\big\|^2\\
	&\qquad\leq\; \pfrac{2}{N^2} \;+\; \pfrac{2\hat{c}_2^2}{N^2} \;\leq\; \pfrac{C}{N^2},
\end{split}
\end{equation}
where we used that the walk only jumps to nearest neighbors or stays at its current position. Thus, plugging \eqref{eq:Aldous5} into \eqref{eq:Aldous4}, we obtain
\begin{equation*}
	\bb{E}^N\Big[\big\|\mc{M}^{N,g}_{L_N}-\mc{M}^{N,g}_{K_N}\big\|^2\Big] \;\leq\; \pfrac{C}{N^2}\bb{E}^N[L_N-K_N] \;\leq\; C\big(h+\pfrac{1}{N^2}\big)\,,
\end{equation*}
where we used~\eqref{eq:LNKN} to obtain the last equation.
Combining the drift and martingale estimates with \eqref{eq:Aldous1} and \eqref{eq:Aldous3}, we conclude that
\begin{equation*}
	\bb{P}^N\big(\|Y^N_{(\tau_N+h)\wedge T}-Y^N_{\tau_N}\|>\eps\big) \;\leq\; \pfrac{C}{\eps^2}\big(h+\pfrac{1}{N^2}\big).
\end{equation*}
Since this bound is uniform over $\tau_N\in\mc{T}_T^N$ and $h\in[0,T]$, for every $0<\delta\leq T$,
\begin{equation*}
	\sup_{\tau_N\in\mc{T}_T^N}\;\sup_{0\leq h\leq\delta}\bb{P}^N\big(\|Y^N_{(\tau_N+h)\wedge T}-Y^N_{\tau_N}\|>\eps\big) \;\leq\; \pfrac{C}{\eps^2}\big(\delta+\pfrac{1}{N^2}\big).
\end{equation*}
Consequently,
\begin{equation*}
	\lim_{\delta\downarrow0}\;\limsup_{N\to\infty}\;\sup_{\tau_N\in\mc{T}_T^N}\;\sup_{0\leq h\leq\delta}\bb{P}^N\big(\|Y^N_{(\tau_N+h)\wedge T}-Y^N_{\tau_N}\|>\eps\big) \;=\; 0.
\end{equation*}
Together with the tightness of the one-time marginals established above, Aldous' criterion implies that $\{Y_t^N:t\in[0,T]\}_{N\in\bb{N}}$ is tight in $\mc{D}([0,T],\bb{R}^d)$ equipped with the $J_1$ topology.
\end{proof}

We now control the effect induced by crossings of the membrane. Recall the side function $\varsigma:\bb{G}\to\{-1,1\}$ defined in~\eqref{eq:sigma}
and set
\begin{equation*}
	S_t^N \;:=\; \varsigma(B_t^N), \qquad t\geq0.
\end{equation*}

\begin{lemma}\label{lem:side-tightness}
For every $T>0$, there exists a constant $C_T<\infty$ such that, for every $N\in\bb{N}$, every stopping time $\tau_N\leq T$ with respect to the natural filtration of $B^N$, and every $h>0$ such that $\tau_N+h\leq T$,
\begin{equation}\label{eq:side-tightness}
	\bb{P}^N\big(S_{\tau_N+h}^N\neq S_{\tau_N}^N\big) \;\leq\;C_T\left(\sqrt{h}+\pfrac{1}{N}\right).
\end{equation}
In particular,
\begin{equation*}
	\lim_{h\downarrow0}\limsup_{N\to\infty}\sup_{\tau_N\leq T-h}\bb{P}^N\big(S_{\tau_N+h}^N\neq S_{\tau_N}^N\big) \;=\;0.
\end{equation*}
\end{lemma}

\begin{proof}
Consider $\{\tau_N\}_{N\in \bb{N}}$ a family of stopping times and define as in the previous proof
\begin{equation*}
	K_N \;:=\; \lfloor dN^2\tau_N \rfloor\,, \qquad \text{ and } \qquad L_N \;:=\; \lfloor dN^2(\tau_N + h)\rfloor\,.
\end{equation*}
Furthermore, we consider the number of crossings between times $K_N$ and $L_N$ by setting
\begin{equation*}
	\mc{C}_{K_N, L_N} \;:=\; \sum_{j = K_N}^{L_N - 1}\one\big\{\pfrac{1}{N}X^N_j \text{ and } \pfrac{1}{N}X^N_{j+1} \text{ lie on opposite sides of } \Lambda\big\}\,.
\end{equation*} 
Observe now that
\begin{equation*}
	\{S^N_{\tau_N + h} \;\neq\; S^N_{\tau_N}\} \subset \{\mc{C}_{K_N, L_N} \geq 1 \}\,.
\end{equation*}
Now, since 
\begin{equation*}
	\bb{E}^N\big[\one\big\{\pfrac{1}{N}X^N_j \text{ and } \pfrac{1}{N}X^N_{j+1} \text{ lie on opposite sides of } \Lambda\big\}\bigm| \mc{G}_j^N\big] \;=\; \pfrac{\alpha}{2dN}\one\{\pfrac{1}{N}X^N_j \in \mc{E}_\Lambda^N\}
\end{equation*}
it follows from the Markov inequality as well as from the Markov property, that
\begin{equation*}
\begin{split}
	\bb{P}^N(S^N_{\tau_N + h} \;\neq \; S^N_{\tau_N}) \;&\leq\; \pfrac{\alpha}{2dN}\bb{E}^N\Big[\sum_{j=K_N}^{L_N - 1}\one\{\pfrac{1}{N}X^N_j \in \mc{E}_\Lambda^N\}\Big]\\
	&\leq\; \pfrac{\alpha}{2dN}\sup_{z\in\bb{Z}_N^d}\bb{E}_z^N\left[\mc{O}_{\lfloor dhN^2\rfloor+1}^N\big(\mc{E}_\Lambda^N\big)\right]\\
	&\leq \; \pfrac{\alpha}{2dN}\kappa_T(1 + \sqrt{dh}N)\,.
\end{split}
\end{equation*}
Here, we used Proposition~\ref{thm:localtime} to obtain the last inequality.
\end{proof}

\begin{lemma}\label{Lem:tightness}
Assume that \eqref{eq:hipothesis-tightness} holds. Then, for every $T>0$, the sequence of processes $\{B_t^N:t\in[0,T]\}_{N\in\bb{N}}$ is tight in the Skorokhod space $\mc{D}([0,T],\bb{G})$ equipped with the $J_1$ topology.
\end{lemma}
\begin{proof}
We verify the two conditions of Aldous' criterion. First, by Lemma~\ref{lem:spatial-tightness}, the sequence $\{Y^N:N\in\bb{N}\}$ is tight in $\mc{D}([0,T],\bb{R}^d)$. For every $M>0$, define
\begin{equation*}
	K_M \;:=\; \big\{z\in\bb{G}:\|\pi(z)\|\leq M\big\}.
\end{equation*}
Since $K_M$ is compact in $\bb{G}$ and
\begin{equation*}
	\big\{B_t^N\notin K_M\big\} \;=\; \big\{\|Y_t^N\|>M\big\},
\end{equation*}
the compact containment condition for $\{B^N:N\in\bb{N}\}$ follows from the tightness of $\{Y^N:N\in\bb{N}\}$.

We now verify the Aldous condition. Let $\{\tau_N:N\in\bb{N}\}$ be a family of stopping times bounded by $T-h$. Recalling the definition of the metric $d_{\bb{G}}$, we have
\begin{equation*}
	\bb{P}^N\big(d_{\bb{G}}(B_{\tau_N+h}^N,B_{\tau_N}^N)>\eps\big) \;\leq\; \bb{P}^N\big(\|Y_{\tau_N+h}^N-Y_{\tau_N}^N\|>\eps/2\big) \;+\; \bb{P}^N\big(S_{\tau_N+h}^N\neq S_{\tau_N}^N\big).
\end{equation*}
The first term on the right-hand side satisfies the Aldous condition by Lemma~\ref{lem:spatial-tightness}, while the second one satisfies it by Lemma~\ref{lem:side-tightness}. Therefore,
\begin{equation*}
	\lim_{h\downarrow0}\limsup_{N\to\infty}\sup_{\tau_N\leq T-h}\bb{P}^N\big(d_{\bb{G}}(B_{\tau_N+h}^N,B_{\tau_N}^N)>\eps\big) \;=\;0.
\end{equation*}
Hence, by Aldous' criterion, the sequence $\{B^N:N\in\bb{N}\}$ is tight in $\mc{D}([0,T],\bb{G})$ equipped with the $J_1$-topology.
\end{proof}
\subsection{Characterization of the limit points}\label{subsec:identification}
Let $\bb{P}^N \;:=\;\bb{P}_{x_N}^N$ be the law of the process $B^N$ in the Skorokhod space $\mc{D}([0,T],\bb{G})$. Fix a limit point $\bb{P}^*$. In the sequel, with a slight abuse of notation, we will use the same notation for a subsequence that converges to $\bb{P}^*$, denote its law by $\bb{P}^N$. We denote by $B^*$ the canonical process under $\bb{P}^*$.
By Theorem~\ref{thm:generator}, the closure of $\mathscr{L}_\Lambda$ generates a strongly continuous contraction semigroup $\{\mathscr{T}_t : t \geq 0\}$ on $\mc{C}_0(\bb{G})$ to which we can associate a Feller process.

It remains to prove that $\bb{P}^*$ solves this martingale problem. For every $f\in\mf{D}(\mathscr{L}_\Lambda)$, define
\begin{equation}
	\mc{M}_t^f \;:=\; f(B_t^*) \;-\; f(B_0^*) \;-\; \int_0^t \mathscr{L}_\Lambda f(B_s^*)\,\dd s.
\end{equation}
We will prove that $\{\mc{M}_t^f : t\in[0,T]\}$ is a $\bb{P}^*$-martingale with respect to the natural filtration of $B^*$. By the well-posedness of the martingale problem, this will identify $B^*$ as the $d$-dimensional snapping-out Brownian motion.

To compare $\mc{M}^f$ with the discrete martingales associated with $B^N$, fix $f\in\mf{D}(\mathscr{L}_\Lambda)$. We define $f_N:\bb R^d\to \bb R$ by setting
\begin{equation*}
f_N(x) \;:=\; 
\begin{cases}
	\f{\pfrac{x}{N}}, &\qquad \pfrac{x}{N} \in \bb{Z}^d_N \\
	0, &\qquad \text{otherwise}\,.
\end{cases}
\end{equation*}
We can then define a new martingale $\mc{M}^{N,f}$ in terms of $f_N$ in the following way:
\begin{equation}\label{eq:martingale1}
	\mc{M}^{N,f}_{k_t} \;:=\; f_N\big(X^N_{k_t}\big) \;-\; f_N\big(X^N_0\big) \;-\; \sum_{j=0}^{k_t - 1} \msf{L}_Nf_N(X^N_j)\,.
\end{equation}
Moreover, observe that it is possible to write the term that depends on the generator of $X^N$ in terms of the generator of $B^N$. Indeed, for every $t \in [0,T]$, and by putting $s_j := \pfrac{j}{dN^2}$. Recall from \eqref{eq:generator}, \eqref{def:RescaledGenerator} and \eqref{def:GeneratorContiuum} the generators
\begin{equation}\label{eq:martingale2}
	\sum_{j=0}^{k_t - 1}\msf{L}_Nf_N(X^N_j) \;=\; \sum_{j=0}^{k_t - 1}\pfrac{1}{dN^2}\mc{L}_Nf(B^N_{s_j}) \;=\; \sum_{j=0}^{k_t - 1} \mathscr{L}_\Lambda f\big(B^N_{s_j}\big)\Delta s_j + \sum_{j=0}^{k_t - 1} \pfrac{1}{dN^2}h_N\big(B^N_{s_j}\big)
\end{equation}
where the function $h_N$ is given by $h_N(x) := \mc{L}_Nf(x) - \mathscr{L}_\Lambda f(x)\one\{x \in \bb{Z}_N^d\}$.  

\begin{lemma}\label{lem:uniform_bound_hN}
For any fixed $f \in \mf{D}(\mathscr{L}_\Lambda)$, there exists a positive constant $c:= c(f) > 0$ such that for every $N\in\bb N$ such that $\alpha/N\leq 1$ and $\bb Z_N^d\cap\Lambda=\varnothing$, it holds that
\begin{equation}\label{eq:uniform_bound_hN}
    \sup_{x \in \mc{E}_\Lambda^N}|h_N(x)| \;<\; c\,,
\end{equation}
and
\begin{equation}\label{eq:uniform_bound_hNN}
    \sup_{x \in \bb{Z}^d_N\setminus\mc{E}_\Lambda^N}|h_N(x)| \to 0, \quad \text{as } N \to \infty.
\end{equation}
\end{lemma}

\begin{proof}
Consider $f \in \mf{D}(\mathscr{L}_\Lambda)$, hence $f,\Delta f \in \mc{C}_0(\bb{G})$ which means that $\|f\|_{\infty},\|\Delta f\|_{\infty} < \infty$.

Throughout the proof, we use bounded derivatives up to second order and uniformly continuous second derivatives of the restrictions $f^\pm$ on their respective sides. Near $\Lambda$, Taylor expansions are understood through $C^2$ extensions of these restrictions across the membrane. In particular, these expansions do not require the segment joining two points on the same side to remain on that side. All remainder estimates below are uniform in the lattice point and the jump direction, and $C_f$ denotes a finite constant independent of $N$ whose value may change from line to line.

If $x \notin \mc{E}_\Lambda^N$, all transition weights are equal to $1$. Therefore,
\begin{equation}\label{eq:uniform_bound_hN2}
\begin{aligned}
    h_N(x) \;&=\;  \frac{1}{2}\sum_{j=1}^d \left\{N^2\left[f\left(x + \frac{\vec e_j}{N}\right) \;+\; f\left(x - \frac{\vec e_j}{N}\right)-2f(x)\right]-\partial_{jj}f(x)\right\}.
\end{aligned}
\end{equation}
Taylor's formula and the uniform continuity of the second derivatives imply that the right-hand side converges to zero uniformly in $x \notin \mc{E}_\Lambda^N$. This proves~\eqref{eq:uniform_bound_hNN}.

It remains to control $h_N$ on $\mc{E}_\Lambda^N$. Let $N$ be sufficiently large that all points under consideration lie in the tubular neighborhood where $\rho$ is smooth. Fix $x \in \mc{E}_\Lambda^N$, and let $u$ be its nearest point on $\Lambda$. Note that
\begin{equation*}
    |x-u| \;\leq\; \frac{1}{N}, \qquad \nabla\rho(x) \;=\; \vec\eta(u)\,,
\end{equation*}
where the last identity follows from Proposition~\ref{prop:differential_geometry}.
For sake of simplicity, let us abbreviate 
\begin{equation*}
    \sigma \;:=\; \operatorname{sgn}(\rho(x)), \qquad m \;:=\; m_N(x).
\end{equation*}
Here $f^\sigma$ denotes the restriction of $f$ to the side containing $x$, and values and derivatives at $u$ are taken from the indicated side. Recall that $[f](u)=f^+(u)-f^-(u)$ and $\mathrm{Cross}_N(x)$ from \eqref{def:Cross}.

We partition the coordinate indices according to the number of crossing directions:
\begin{equation*}
\begin{aligned}
    I_0(x) \;&:=\; \left\{j \in \{1,\ldots,d\}: \vec e_j,-\vec e_j \notin \mathrm{Cross}_N(x)\right\},\\
    I_1(x) \;&:=\; \left\{j \in \{1,\ldots,d\}: \left|\{\vec e_j,-\vec e_j\}\cap \mathrm{Cross}_N(x)\right|=1\right\},\\
    I_2(x) \;&:=\; \left\{j \in \{1,\ldots,d\}: \vec e_j,-\vec e_j \in \mathrm{Cross}_N(x)\right\}.
\end{aligned}
\end{equation*}
For each $j \in I_1(x)$, let $\vec v_j=\varepsilon_j\vec e_j$, with $\varepsilon_j \in \{-1,1\}$, be the unique crossing direction in that coordinate. For any crossing direction $\vec v$, let $u_{\vec v}$ denote the first intersection of the segment from $x$ to $x+\vec v/N$ with $\Lambda$.

Recalling that $a_+ = \max\{0,a\}$, substitution of the weights~\eqref{eq:weights} into the generator gives
\begin{equation}\label{eq:uniform_bound_hN3}
\begin{aligned}
    \mc L_Nf(x) \;&=\; \frac{N^2}{2}\sum_{\vec v\in \mathrm{Cross}_N(x)}\frac{\alpha}{mN}\left[f^{-\sigma}\left(x + \frac{\vec v}{N}\right) \;-\; f^\sigma(x)\right]\\
    &\quad+\; \frac{N^2}{2}\sum_{j\in I_1(x)}|\eta_j(u_{\vec v_j})|\left[f^\sigma\left(x - \frac{\vec v_j}{N}\right) \;-\; f^\sigma(x)\right]\\
    &\qquad+\; \frac{N^2}{2}\sum_{j\in I_0(x)}\Bigg\{\big[1 - (-\sigma\eta_j(u))_+\big]\left[f^\sigma\left(x+\frac{\vec e_j}{N}\right) \;-\; f^\sigma(x)\right]\\
    &\hspace{3.2cm}+\;\big[1-(\sigma\eta_j(u))_+\big]\left[f^\sigma\left(x-\frac{\vec e_j}{N}\right) \;-\; f^\sigma(x)\right]\Bigg\}.
\end{aligned}
\end{equation}
The two directions associated with each $j \in I_2(x)$ are both included in the first sum. We estimate the three sums separately.

For a crossing direction $\vec v \in \mathrm{Cross}_N(x)$, the points $x$ and $x+\vec v/N$ are within distance $2/N$ of $u$. The boundedness of the first derivatives on each side therefore yields
\begin{equation*}
\begin{aligned}
    f^{-\sigma}\left(x+\frac{\vec v}{N}\right)-f^\sigma(x)
    \;&=\; \left[f^{-\sigma}\left(x + \frac{\vec v}{N}\right) \;-\; f^{-\sigma}(u)\right]\\
    &\quad+\; \left[f^{-\sigma}(u) \;-\; f^\sigma(u)\right] \;+\; \left[f^\sigma(u)-f^\sigma(x)\right]\,.
\end{aligned}
\end{equation*}
Note that there exists a constant $C=C(f,\Lambda)>0$ such that
\begin{equation}
\Big|f^{-\sigma}\left(x + \frac{\vec v}{N}\right) \;-\; f^{-\sigma}(u)\Big|\leq \frac{C}{N}\,,\quad |f^\sigma(u)-f^\sigma(x)|\leq \frac{C}{N}
\end{equation}
We therefore write
\begin{equation}
	 f^{-\sigma}\left(x+\frac{\vec v}{N}\right)-f^\sigma(x)
	\;=\;  -\sigma[f](u)+O_f(N^{-1})\,.
\end{equation}
In the sequel we will use notations like $O_f(1)$, $O_f(N^{-1})$,... accordingly.
Consequently, the first sum in~\eqref{eq:uniform_bound_hN3} equals
\begin{equation}\label{eq:hN_crossing_contribution}
\begin{aligned}
   \frac{N^2}{2}\frac{\alpha}{mN}\left[-m\sigma[f](u)+m\,O_f(N^{-1})\right]
   \;=\; -\frac{\sigma\alpha N}{2}[f](u)+O_f(1).
\end{aligned}
\end{equation}

To treat the second sum, we first compare the normal vectors at the crossing points with the normal vector at $u$. For every $\vec v \in \mathrm{Cross}_N(x)$,
\begin{equation*}
    |u_{\vec v} \;-\; u| \;\leq\; |u_{\vec v} \;-\; x| \;+\; |x \;-\; u| \;\leq\; \frac{2}{N}.
\end{equation*}
Using that $\Lambda\in C^{3,\beta}$ and Proposition~\ref{prop:differential_geometry} we see that the normal vector has regularity $C^{2,\beta}$ at every point of $\Lambda$. Thus,
\begin{equation}\label{eq:hN_normal_comparison}
    \vec\eta(u_{\vec v}) \;=\; \vec\eta(u) \;+\; O(N^{-1}).
\end{equation}
Here, the constant implicit in $O(N^{-1})$ only depends on $\eta$, i.e., on $\Lambda$.
Moreover, since $\vec v$ is a crossing direction, Taylor's formula for the signed distance gives
\begin{equation*}
    0 \;>\; \sigma\rho\left(x+\frac{\vec v}{N}\right) \;=\; |\rho(x)|+\frac{\sigma}{N}\ip{\vec\eta(u)}{\vec v} \;+\; O(N^{-2}).
\end{equation*}
Since $|\rho(x)|\geq0$, we obtain
\begin{equation}\label{eq:hN_crossing_sign}
    \left(\sigma\ip{\vec\eta(u)}{\vec v}\right)_+ \;\leq\; \frac{C}{N}.
\end{equation}
The constants in these estimates are uniform by the regularity assumptions on $\Lambda$ and the uniform bounds for the derivatives of $\rho$ in the tubular neighborhood.

For $j \in I_1(x)$, set $a_j:=\sigma\varepsilon_j\eta_j(u)$. Then $|a_j|=|\eta_j(u)|$, and~\eqref{eq:hN_crossing_sign} gives $(a_j)_+\leq C/N$. Using~\eqref{eq:hN_normal_comparison} and the identity $-|a|=a-2a_+$, we find
\begin{equation}\label{eq:hN_opposite_weight}
\begin{aligned}
    -\varepsilon_j|\eta_j(u_{\vec v_j})|
    \;&=\; -\varepsilon_j|\eta_j(u)| \;+\; O(N^{-1})\\
    & =\; \varepsilon_ja_j-2\varepsilon_j(a_j)_+ \;+\; O(N^{-1})\\
    & =\; \sigma\eta_j(u) \;+\; O(N^{-1}).
\end{aligned}
\end{equation}
On the other hand, Taylor's formula gives
\begin{equation*}
    f^\sigma\left(x - \frac{\vec v_j}{N}\right) \;-\; f^\sigma(x) \;=\; -\frac{\varepsilon_j}{N}\partial_jf^\sigma(x) \;+\; O_f(N^{-2}).
\end{equation*}
Substituting this expansion into the second sum in~\eqref{eq:uniform_bound_hN3} and then applying~\eqref{eq:hN_opposite_weight}, we obtain
\begin{equation}\label{eq:hN_opposite_contribution}
\begin{aligned}
    &\frac{N^2}{2}\sum_{j\in I_1(x)}|\eta_j(u_{\vec v_j})|\left[f^\sigma\left(x-\frac{\vec v_j}{N}\right) \;-\; f^\sigma(x)\right]\\
    &\qquad=\; \frac{N}{2}\sum_{j\in I_1(x)}\left[-\varepsilon_j|\eta_j(u_{\vec v_j})|\right]\partial_jf^\sigma(x) \;+\; O_f(1)\\
    &\qquad=\; \frac{\sigma N}{2}\sum_{j\in I_1(x)}\eta_j(u)\partial_jf^\sigma(x) \;+\; O_f(1).
\end{aligned}
\end{equation}

We next consider the third sum in~\eqref{eq:uniform_bound_hN3}, corresponding to coordinates with no crossing direction. For $j \in I_0(x)$,
\begin{equation*}
    f^\sigma\left(x\pm\frac{\vec e_j}{N}\right) \;-\; f^\sigma(x) \;=\; \pm\frac{1}{N}\partial_jf^\sigma(x) \;+\; O_f(N^{-2}).
\end{equation*}
Substitution of these expansions gives
\begin{equation}\label{eq:hN_noncrossing_contribution}
\begin{aligned}
    &\frac{N^2}{2}\sum_{j\in I_0(x)}\Bigg\{\big[1 - (-\sigma\eta_j(u))_+\big]\left[f^\sigma\left(x + \frac{\vec e_j}{N}\right) \;-\; f^\sigma(x)\right]\\
    &\hspace{3.6cm}+\; \big[1-(\sigma\eta_j(u))_+\big]\left[f^\sigma\left(x-\frac{\vec e_j}{N}\right) \;-\; f^\sigma(x)\right]\Bigg\}\\
    &\qquad=\; \frac{N}{2}\sum_{j\in I_0(x)}\left\{\big[1 - (-\sigma\eta_j(u))_+\big] \;-\; \big[1 - (\sigma\eta_j(u))_+\big]\right\}\partial_jf^\sigma(x) \;+\; O_f(1)\\
    &\qquad=\; \frac{N}{2}\sum_{j\in I_0(x)}\left\{(\sigma\eta_j(u))_+-(-\sigma\eta_j(u))_+\right\}\partial_jf^\sigma(x) \;+\; O_f(1)\\
    &\qquad=\; \frac{\sigma N}{2}\sum_{j\in I_0(x)}\eta_j(u)\partial_jf^\sigma(x) \;+\; O_f(1),
\end{aligned}
\end{equation}
where the last equality follows from $a_+-(-a)_+=a$. 

Combining~\eqref{eq:hN_crossing_contribution}, \eqref{eq:hN_opposite_contribution}, and~\eqref{eq:hN_noncrossing_contribution} in~\eqref{eq:uniform_bound_hN3}, we obtain
\begin{equation*}
    \mc L_Nf(x) \;=\; \frac{\sigma N}{2}\left[-\alpha[f](u) \;+\; \sum_{j\in I_0(x)\cup I_1(x)}\eta_j(u)\partial_jf^\sigma(x)\right] \;+\; O_f(1).
\end{equation*}

We now rewrite the above term slightly by adding and subtracting 
\begin{equation*}
	\left|\frac{\sigma N}{2}\sum_{j\in I_2(x)}\eta_j(u)\partial_jf^\sigma(x)\right|\,.
\end{equation*}
We now claim that the above sum is bounded by a constant that only depends on $f$.
Indeed, note that for each $j\in I_2(x)$ one has that $\vec e_j$ and $-\vec e_j$ are crossing directions. Applying~\eqref{eq:hN_crossing_sign} to both directions yields
\begin{equation*}
    (\sigma\eta_j(u))_+ \;\leq\; \frac{C}{N}, \qquad (-\sigma\eta_j(u))_+ \;\leq\; \frac{C}{N},
\end{equation*}
and hence $|\eta_j(u)|\leq C/N$. Using that the first derivatives of $f^\sigma$ are bounded, yields the claim.
Hence, we can write
\begin{equation}\label{eq:uniform_bound_hN4}
    \mc L_Nf(x) \;=\; \frac{\sigma N}{2}\left[\ip{\nabla f^\sigma(x)}{\vec\eta(u)} \;-\; \alpha[f](u)\right] \;+\; O_f(1).
\end{equation}

Finally, the transmission condition~\eqref{def:eqop3} states that
\begin{equation*}
    \ip{\nabla f^\sigma(u)}{\vec\eta(u)} \;=\; \alpha[f](u).
\end{equation*}
Substituting this identity into~\eqref{eq:uniform_bound_hN4}, we conclude that
\begin{equation*}
    \mc L_Nf(x) \;=\; \frac{\sigma N}{2}\ip{\nabla f^\sigma(x) \;-\; \nabla f^\sigma(u)}{\vec\eta(u)} \;+\; O_f(1).
\end{equation*}
The boundedness of the second derivatives and the estimate $|x-u|\leq N^{-1}$ imply for some constant $C_f$
\begin{equation*}
    N\left|\ip{\nabla f^\sigma(x) \;-\; \nabla f^\sigma(u)}{\vec\eta(u)}\right| \;\leq\; NC_f|x - u| \;\leq\; C_f.
\end{equation*}
Thus, $\mc L_Nf$ is uniformly bounded on $\mc E_\Lambda^N$. Since $\mathscr L_\Lambda f=\frac12\Delta f$ is also bounded (note that here we used that $\bb Z_N^d\cap\Lambda=\varnothing$), it follows that
\begin{equation*}
    \sup_{x\in\mc E_\Lambda^N}|h_N(x)| \;\leq\; C_f, 
\end{equation*}
allowing us to conclude.
\end{proof}

We are now in position to prove the convergence of the martingales $\mc{M}^{N,f}$ to $\mc{M}^f$ as $N \to \infty$, following the standard martingale problem approach described in \cite[Chapter 4, Section 8]{EK}.

\begin{lemma}\label{lem:martingale_convergence}
Fix $f\in\mf{D}(\mathscr{L}_\Lambda)$ and $T>0$. For every $0\leq t_1<\cdots<t_m\leq s<t\leq T$ such that $t_1,\ldots,t_m,s,t$ are $\bb{P}^*$-almost surely continuity times of $B^*$, it holds that
\begin{equation*}
\big(B^N_{t_1},\ldots,B^N_{t_m},\mc{M}^{N,f}_{k_s},\mc{M}^{N,f}_{k_t}\big) \;\Longrightarrow\; \big(B^*_{t_1},\ldots,B^*_{t_m},\mc{M}^f_s,\mc{M}^f_t\big)
\end{equation*}
in $\bb{G}^m\times\bb{R}^2$ as $N\to\infty$.
\end{lemma}
\begin{proof}
Since $\bb{P}^N\to\bb{P}^*$ weakly in $\mc{D}([0,T],\bb{G})$ and $t_1,\ldots,t_m,s,t$ are $\bb{P}^*$-almost surely continuity times of $B^*$, the continuous mapping theorem~\cite[Theorem 5.1, page 30]{Billingsley1999} yields
\begin{equation*}
	\big(B^N_{t_1},\ldots,B^N_{t_m},f_N(X^N_{k_s}),f_N(X^N_{k_t}),f_N(X^N_0)\big) \;\Longrightarrow\; \big(B^*_{t_1},\ldots,B^*_{t_m},f(B^*_s),f(B^*_t),f(B^*_0)\big).
\end{equation*}
Moreover, since $\mathscr{L}_\Lambda f\in\mc{C}_0(\bb{G})$, the continuous mapping theorem implies that $(\mathscr{L}_\Lambda f)(B^N)$ converges weakly in $\mc{D}([0,T],\bb{G})$ to  $(\mathscr{L}_\Lambda f)(B^*)$. The Skorokhod representation theorem~\cite[Section 4, problem 6]{Billingsley1999} implies that on a suitable probability space, convergence holds almost surely. Using this fact, we see that
\begin{equation*}
	\left(\sum_{j=0}^{k_s-1}\mathscr{L}_\Lambda f(B^N_{s_j})\Delta s_j,\sum_{j=0}^{k_t-1}\mathscr{L}_\Lambda f(B^N_{s_j})\Delta s_j\right) \;\Longrightarrow\; \left(\int_0^s\mathscr{L}_\Lambda f(B^*_r)\,\dd r,\int_0^t\mathscr{L}_\Lambda f(B^*_r)\,\dd r\right).
\end{equation*}
It remains to show that the error terms in \eqref{eq:martingale2} vanish jointly in probability. For $u \in \{s,t\}$, set
\begin{equation*}
	R^N_u \;:=\; \sum_{j=0}^{k_u-1}\pfrac{1}{dN^2}h_N(B^N_{s_j}).
\end{equation*}
Fix $\eps>0$. From Lemma~\ref{lem:uniform_bound_hN} and Markov's inequality, it follows that
\begin{equation}\label{eq:martingale3}
\begin{split}
	\bb{P}^N\big(|R^N_u| > \eps\big) \;&\leq\; \frac{1}{dN^2\eps}\bb{E}^N\bigg[\sum_{j=0}^{k_u-1}\of{1}\one\big\{B^N_{s_j}\notin\mc{E}_\Lambda^N \big\} \;+\; \big|h_N(B^N_{s_j}) \big|\one\big\{B^N_{s_j} \in \mc{E}_\Lambda^N\big\}\bigg]\\
	&\leq\; \frac{u}{d\eps}\of{1} \;+\; \frac{c}{dN^2\eps}\bb{E}^N\big[\mc{O}_{k_u}(\mc{E}_\Lambda^N)\big]\,.
\end{split}
\end{equation}
Here, the term $o(1)$ is with respect to $N$ as $N\to\infty$.
By Proposition~\ref{thm:localtime}, the right-hand side of \eqref{eq:martingale3} vanishes as $N\to\infty$. Therefore, $R^N_u \to 0$ in probability for $u \in \{s,t\}$. In particular,
\begin{equation*}
	\bb{P}^N\big(|R^N_s| + |R^N_t|>\eps\big) \;\leq\; \bb{P}^N\big( |R^N_s| > \eps/ 2\big) \;+\; \bb{P}^N\big(|R^N_t|>\eps/2\big) \;\longrightarrow\; 0\,,
\end{equation*}
and hence $(R^N_s,R^N_t)\to(0,0)$ in probability.

Combining the previous convergences with \eqref{eq:martingale1} and \eqref{eq:martingale2}, and applying Slutsky's theorem~\cite[Theorem 4.1, page 25]{Billingsley1999} we conclude that
\begin{equation*}
	\big(B^N_{t_1},\ldots,B^N_{t_m},\mc{M}^{N,f}_{k_s},\mc{M}^{N,f}_{k_t}\big) \;\Longrightarrow\; \big(B^*_{t_1},\ldots,B^*_{t_m},\mc{M}^f_s,\mc{M}^f_t\big)
\end{equation*}
in $\bb{G}^m\times\bb{R}^2$ as $N\to\infty$.
\end{proof}

\begin{lemma}\label{lem:uniform_integrability}
For every $f \in \mf{D}(\mathscr{L}_\Lambda)$, the sequence of martingales $\{\mc{M}^{N,f} : N \in \bb{N}\}$ is uniformly integrable.
\end{lemma}
\begin{proof}
Observe that it is enough to ensure boundedness of the second moment of $\mc{M}^{N,f}_{k_t}$ for each $t \in [0,T]$. Since $f \in \mf{D}(\mathscr{L}_\Lambda)$, its second derivatives are bounded, and therefore,
\begin{equation}\label{eq:uniform_integrability1}
\begin{split}
	&\bb{E}^N\Big[\big(\mc{M}^{N,f}_{k_t}\big)^2\Big] \;=\; \sum_{j=0}^{k_t - 1}\bb{E}^N\Big[\bb{E}^N\Big[\big(\mc{M}_{j+1}^{N,f} \;-\; \mc{M}_j^{N,f}\big)^2 \big| \mc{G}_j^N\Big]\Big] \\
	&\quad\leq\; 2\sum_{j=0}^{k_t - 1}\bb{E}^N\Big[\bb{E}^N\Big[\big(f\big(\pfrac{1}{N}X^N_{j+1}\big) - f\big(\pfrac{1}{N}X^N_j\big)\big)^2 \big| \mc{G}_j^N\Big]\Big] \;+\; 2\sum_{j=0}^{k_t - 1}\bb{E}^N\Big[\big(\msf{L}_Nf\big(\pfrac{1}{N}X^N_j\big)\big)^2\Big]
\end{split}
\end{equation}
Denote by $\Gamma_N$ the Carré du champ operator associated with $\msf{L}_N$. Thus, after a first order Taylor expansion, it can be bounded from above by
\begin{equation}\label{eq:uniform_integrability2}
	\Gamma_Nf\big(\pfrac{x}{N}\big) \;=\; \sum_{y \sim x} p_N(x,y)\big[f\big(\pfrac{y}{N}\big) - f\big(\pfrac{x}{N}\big)\big]^2 \;\leq\; \frac{\mu_1}{N^2}\one\{x \notin \mc{E}_\Lambda^N\} \;+\; \frac{\mu_2}{N}\one\{x \in \mc{E}_\Lambda^N\} \,,
\end{equation}
for some constants $\mu_1, \mu_2 > 0$. Furthermore, since $\sum p_N(x,y) \leq 1$, the Cauchy-Schwarz inequality yields
\begin{equation}\label{eq:uniform_integrability3}
\begin{split}
	\Big(\msf{L}_Nf\big(\pfrac{1}{N}x\big)\Big)^2 \;&=\; \Big(\sum_{y \sim x} p_N(x,y)\big[f\big(\pfrac{y}{N}\big) - f\big(\pfrac{x}{N}\big)\big]\Big)^2 \\
	&\leq\; \sum_{y \sim x}p_N(x,y)\cdot\sum_{y \sim x} p_N(x,y)\big[f\big(\pfrac{y}{N}\big) - f\big(\pfrac{x}{N}\big)\big]^2 \\
	&\leq\; \Gamma_Nf\big(\pfrac{1}{N}x\big)\,.
\end{split}
\end{equation}
Hence, since the first term on the right-hand side of Equation~\eqref{eq:uniform_integrability1} is the Carrè du champ applied to the random walk $X^N$, we plug Equations~\eqref{eq:uniform_integrability3} and \eqref{eq:uniform_integrability2} into equation~\eqref{eq:uniform_integrability1}, and apply Proposition~\ref{thm:localtime} to obtain
\begin{equation*}
\begin{split}
	\bb{E}^N\Big[\big(\mc{M}^{N,f}_{k_t}\big)^2\Big] \;&\overset{\eqref{eq:uniform_integrability3}}{\leq}\; 4\sum_{j=0}^{k_t - 1}\bb{E}^N\Big[\Gamma_Nf\big(\pfrac{1}{N}X_j^N\big)\Big]\\
	&\overset{\eqref{eq:uniform_integrability2}}{\leq}\; 4\frac{\mu_1}{N^2}k_t \;+\; 4\frac{\mu_2}{N}\bb{E}^N\big[\mc{O}_{k_t}(\mc{E}_\Lambda^N)\big]\\
	&\overset{\eqref{eq:localtime}}{\leq}\; 4\frac{\mu_1}{N^2}N^2t \;+\; 4\frac{\mu_2}{N}\kappa_T(1 \:+\: N\sqrt{t}) .\\ 
\end{split}
\end{equation*}
Thus, we conclude that $\bb{E}\big[\big(\mc{M}^{N,f}_{k_t}\big)^2\big]$ is uniformly bounded in $N$, and thus the family $\{\mc{M}^{N,f}_{k_t}\}_{N \in \bb{N}}$ is uniformly integrable.
\end{proof}

The next proof follows closely the standard argument for preservation of the martingale property under weak convergence and uniform integrability; see, for instance~\cite[Theorem 5.3, page 293]{Whitt2007}

\begin{lemma}\label{lem:limit-martingale}
The process $\mc{M}^f$ is a $\bb{P}^*$-martingale for every $f \in \mf{D}(\mathscr{L}_\Lambda)$.
\end{lemma}
\begin{proof}
Fix $f\in\mf{D}(\mathscr{L}_\Lambda)$ and denote by $\{\mc{F}_t^*:t\in[0,T]\}$ the natural filtration of $B^*$. Let $0\leq t_1<\cdots<t_m\leq s<t\leq T$ be $\bb{P}^*$-almost surely continuity times of $B^*$ and fix $H\in\mc{C}_b(\bb{G}^m)$. Since
\begin{equation*}
	H(B^N_{t_1},\ldots,B^N_{t_m})
\end{equation*}
is $\mc{G}_{k_s}^N$-measurable and $\mc{M}^{N,f}$ is a $\bb{P}^N$-martingale, it holds that
\begin{equation}\label{eq:limit-martingale1}
	\bb{E}^N\Big[\big(\mc{M}^{N,f}_{k_t}-\mc{M}^{N,f}_{k_s}\big)H(B^N_{t_1},\ldots,B^N_{t_m})\Big] \;=\;0.
\end{equation}
By Lemma~\ref{lem:martingale_convergence} and the continuous mapping theorem,
\begin{equation*}
	\big(\mc{M}^{N,f}_{k_t}-\mc{M}^{N,f}_{k_s}\big)H(B^N_{t_1},\ldots,B^N_{t_m}) \;\Longrightarrow\; \big(\mc{M}^f_t-\mc{M}^f_s\big)H(B^*_{t_1},\ldots,B^*_{t_m}).
\end{equation*}
Moreover, by Lemma~\ref{lem:uniform_integrability},
\begin{equation*}
\begin{split}
	&\sup_{N\in\bb{N}}\bb{E}^N\Big[\big|\big(\mc{M}^{N,f}_{k_t}-\mc{M}^{N,f}_{k_s}\big)H(B^N_{t_1},\ldots,B^N_{t_m})\big|^2\Big]\\
	&\qquad\leq\;2\|H\|_\infty^2\sup_{N\in\bb{N}}\left\{\bb{E}^N\Big[\big(\mc{M}^{N,f}_{k_t}\big)^2\Big]+\bb{E}^N\Big[\big(\mc{M}^{N,f}_{k_s}\big)^2\Big]\right\} \;<\;\infty.
\end{split}
\end{equation*}
Thus, the sequence appearing in \eqref{eq:limit-martingale1} is uniformly integrable. Passing to the limit in \eqref{eq:limit-martingale1}, we obtain
\begin{equation}\label{eq:limit-martingale2}
	\bb{E}^*\Big[\big(\mc{M}^f_t-\mc{M}^f_s\big)H(B^*_{t_1},\ldots,B^*_{t_m})\Big] \;=\;0.
\end{equation}

By a monotone class argument, identity~\eqref{eq:limit-martingale2} holds with $H(B^*_{t_1},\ldots,B^*_{t_m})$ replaced by any bounded $\mc{F}_s^*$-measurable random variable, provided that $s$ and $t$ are $\bb{P}^*$-almost surely continuity times of $B^*$.

It remains to extend the identity to arbitrary $0\leq s<t\leq T$. The set of $\bb{P}^*$-almost surely continuity times of $B^*$ is dense in $[0,T]$. Therefore, we may choose sequences $s_n\downarrow s$ and $t_n\downarrow t$ formed by such continuity times and satisfying $s_n<t_n$. Since $\mc{F}_s^*\subseteq\mc{F}_{s_n}^*$, for every bounded $\mc{F}_s^*$-measurable random variable $Z$, we have
\begin{equation*}
	\bb{E}^*\Big[\big(\mc{M}^f_{t_n}-\mc{M}^f_{s_n}\big)Z\Big] \;=\;0.
\end{equation*}
The process $\mc{M}^f$ has càdlàg paths. Furthermore, the second moment bound obtained in Lemma~\ref{lem:uniform_integrability}, together with Fatou's lemma, implies that
\begin{equation*}
	\sup_{u\in[0,T]}\bb{E}^*\Big[\big|\mc{M}^f_u\big|^2\Big] \;<\;\infty.
\end{equation*}
Consequently, $\mc{M}^f_{s_n}\to\mc{M}^f_s$ and $\mc{M}^f_{t_n}\to\mc{M}^f_t$ in $L^1(\bb{P}^*)$. Letting $n\to\infty$, we conclude that
\begin{equation*}
	\bb{E}^*\Big[\big(\mc{M}^f_t-\mc{M}^f_s\big)Z\Big] \;=\;0
\end{equation*}
for every bounded $\mc{F}_s^*$-measurable random variable $Z$. Therefore, $\mc{M}^f$ is a $\bb{P}^*$-martingale.
\end{proof}

\subsection{Proof of the functional CLT (Theorem~\texorpdfstring{\ref{thm:scaling-limit})}{2.4}}
We are now able to prove our second main theorem.
\begin{proof}[Proof of Theorem~\ref{thm:scaling-limit}]
Let $\{\bb{P}^{N_j}:j\in\bb{N}\}$ be an arbitrary subsequence of $\{\bb{P}^N:N\in\bb{N}\}$. By Lemma~\ref{Lem:tightness}, this subsequence is tight in $\mc{D}([0,T],\bb{G})$. Therefore, there exist a further subsequence, which with a slight abuse of notation again denote by $\{\bb{P}^{N_j}:j\in\bb{N}\}$, and a probability measure $\bb{P}^*$ on $\mc{D}([0,T],\bb{G})$ such that
\begin{equation*}
	\bb{P}^{N_j} \;\Longrightarrow\;\bb{P}^*.
\end{equation*}
Let $B^*$ denote the canonical process under $\bb{P}^*$. Since $B_0^{N_j}=x_{N_j}$ and $x_{N_j}\to x$ in $\bb{G}$, we have
\begin{equation*}
	B_0^* \;=\;x
\end{equation*}
$\bb{P}^*$-almost surely.

By Lemma~\ref{lem:limit-martingale}, for every $f\in\mf{D}(\mathscr{L}_\Lambda)$, the process
\begin{equation*}
	\mc{M}_t^f \;=\;f(B_t^*)-f(B_0^*)-\int_0^t\mathscr{L}_\Lambda f(B_s^*)\,\dd s, \qquad t\in[0,T],
\end{equation*}
is a $\bb{P}^*$-martingale. Hence $\bb{P}^*$ solves the martingale problem associated with $(\mathscr{L}_\Lambda,\mf{D}(\mathscr{L}_\Lambda))$ with initial condition $x$.

By the well-posedness of this martingale problem established at the beginning of Subsection~\ref{subsec:identification}, its solution is unique. Therefore,
\begin{equation*}
	\bb{P}^* \;=\;\bb{P}_x,
\end{equation*}
where $\bb{P}_x$ is the law of the Feller process associated with $\mathscr{L}_\Lambda$ starting from $x$.

We have thus shown that every subsequence of $\{\bb{P}^N:N\in\bb{N}\}$ admits a further subsequence converging weakly to $\bb{P}_x$. Consequently, the entire sequence converges:
\begin{equation*}
	\bb{P}_{x_N}^N \;\Longrightarrow\;\bb{P}_x
\end{equation*}
in $\mc{D}([0,T],\bb{G})$, which proves \eqref{eq:main-scaling-limit}.
\end{proof}

\appendix

\section{Aspects of the Geometry of the membrane}\label{app:differential_geometry}
This section is devoted to prove standard result on differential geometry used in the proof in\break  Lemma~\ref{lem:dense}. We first recall some basic definitions and results from differential geometry, and we refer the interested reader to for example,~\cite[Proposition 2.3]{hester2023orthogonal} for the particular case in dimension $d = 3$ of our statements. The proof follows closely the same lines, and we provide it here for the sake of completeness.

Let $\Sigma\subset\mathbb{R}^d$ be a bounded open set with $C^2$ boundary $\Lambda := \partial\Sigma$, and let $\vec{\eta} : \Lambda \to \mathbb{S}^{d-1}$ be the outward unit normal vector field. Recall the signed-distance function

\begin{equation*}
\rho(x):=
\begin{cases}
	\distR(x,\Lambda), & x\in \mathbb{R}^d\setminus \overline{\Sigma},\\
	- \distR(x,\Lambda), & x\in \Sigma.
\end{cases}
\end{equation*}

\begin{proposition}\label{prop:differential_geometry}
There exists $\eps>0$ such that, in the tubular neighbourhood
\begin{equation*}
U_\eps \;:=\; \{x\in\mathbb{R}^d:\distR(x,\Lambda) < \eps\},
\end{equation*}
every point $x\in U_\eps$ has a unique closest point $\pi(x)\in\Lambda$, and admits the representation
\begin{equation}\label{eq:representation}
x \;=\; \pi(x) \;+\; \rho(x)\vec{\eta}(\pi(x)).
\end{equation}
Moreover, $\rho$ is $C^2$ in $U_\eps$ and
\begin{equation*}
\nabla \rho(x) \;=\; \vec{\eta}(\pi(x)), \qquad x\in U_\eps.
\end{equation*}
In particular, for $u\in\Lambda$,
\begin{equation*}
\nabla \rho(u) \;=\; \vec{\eta}(u).
\end{equation*}
\end{proposition}

\begin{proof}
Since $\Lambda$ is a compact $C^2$ hypersurface, the tubular neighbourhood theorem (see~\cite[Theorem 10.9, page 255.]{lee2003smooth}) implies that there exists some $\eps > 0$ such that the map
\begin{equation*}
\Phi:\Lambda\times(-\eps,\eps)\to U_\eps,
\qquad \Phi(u,r) \;=\; u \;+\; r\vec{\eta}(u)\,,
\end{equation*}
is a $C^1$ diffeomorphism onto its image. Therefore every $x\in U_\eps$ can be written uniquely as
\begin{equation*}
x \;=\; u \;+\; r\vec{\eta}(u)\,,
\end{equation*}
with $u\in\Lambda$ and $r\in(-\eps,\eps)$. By definition of the signed distance, we have $u = \pi(x)$ and $r = \rho(x)$. Thus,
\begin{equation*}
x \;=\; \pi(x) \;+\; \rho(x)\vec{\eta}(\pi(x)).
\end{equation*}
showing that the representation~\eqref{eq:representation} holds. We now prove the identity for the gradient. Fix $x \in U_\eps$ and write
\begin{equation}\label{eq:representation2}
x \;=\; u \;+\; r\vec{\eta}(u),
\end{equation}
where $u=\pi(x)$ and $r=\rho(x)$. Therefore, from the representation~\eqref{eq:representation2}, we have
\begin{equation}\label{eq:representation3}
x-u=r\vec{\eta}(u).
\end{equation}
Taking the inner product with $\vec{\eta}(u)$ and using $\|\vec{\eta}(u)\|=1$, we obtain
\begin{equation*}
\rho(x)=r=\ip{x-u}{\vec{\eta}(u)} \;=\; \ip{x-\pi(x)}{\vec{\eta}(\pi(x))}.
\end{equation*}
Let $h\in\mathbb{R}^d$. Taking the derivative of the previous identity in the direction $h$, we get
\begin{equation}\label{eq:derivative}
\begin{split}
	D\rho(x)[h] \;&=\; \ip{h-D\pi(x)[h]}{\vec{\eta}(\pi(x))} \;+\; \ip{x-\pi(x)}{D(\vec{\eta}\circ\pi)(x)[h]} \\
	&=\; \ip{h}{\vec{\eta}(\pi(x))} \;-\; \ip{D\pi(x)[h]}{\vec{\eta}(\pi(x))} \;+\; \ip{x-\pi(x)}{D(\vec{\eta}\circ\pi)(x)[h]} \,.
\end{split}
\end{equation}
We now claim that $D\pi(x)[h]\in \msf{T}_{\pi(x)}\Lambda$. Indeed, observe for fixed $h\in\mathbb{R}^d$, we can define the curve $\gamma : (-\eps,\eps) \to \Lambda$ by putting
\begin{equation*}
\gamma(t) \;:=\; \pi(x+th)\,.
\end{equation*}
Hence, for every $t\in (-\eps, \eps)$, we have that $\gamma(t)\in\Lambda$ and $\gamma(0)=\pi(x)$. Thus, the derivative of $\gamma$ at $t=0$ is given by
\begin{equation*}
D\pi(x)[h]=\gamma'(0)\in \msf{T}_{\pi(x)}\Lambda.
\end{equation*}

Since $\vec{\eta}(\pi(x))$ is normal to $\Lambda$ at $\pi(x)$, the second term on the right-hand side of \eqref{eq:derivative} vanishes, that is,
\begin{equation*}
\ip{D\pi(x)[h]}{\vec{\eta}(\pi(x))} \;=\; 0\,.
\end{equation*}
From \eqref{eq:representation3}, we have that $x - \pi(x) = \rho(x)\vec{\eta}(\pi(x))$ and then, the last term on the right-hand side of \eqref{eq:derivative} can be written as
\begin{equation*}
	\ip{x-\pi(x)}{D(\vec{\eta}\circ\pi)(x)[h]} \;=\; \rho(x)\ip{\vec{\eta}(\pi(x))}{D(\vec{\eta}\circ\pi)(x)[h]}\,.
\end{equation*}
Since $\|\vec{\eta}\| = 1$ on $\Lambda$, it follows that $\|\vec{\eta}\circ\pi\|^2 = 1$ on $U_\eps$. Thus, taking the derivative in the direction $h$, we get 
\begin{equation*}
	\ip{\vec{\eta}(\pi(x))}{D(\vec{\eta}\circ\pi)(x)[h]} \;=\; \pfrac{1}{2}D\ip{\vec{\eta}(x)}{\vec{\eta}(x)}[h] \;=\; \pfrac{1}{2}D\|\vec{\eta}(x)\|^2[h] \;=\; 0
\end{equation*}
Therefore, only the first term on the right-hand side of \eqref{eq:derivative} remains, and we conclude that
\begin{equation*}
D\rho(x)[h] \;=\; \ip{h}{\vec{\eta}(\pi(x))}\,.
\end{equation*}
Since this holds for every $h\in\mathbb{R}^d$, we conclude that
\begin{equation*}
\nabla\rho(x) \;=\; \vec{\eta}(\pi(x))\,.
\end{equation*}
In particular, if $u\in\Lambda$, then $\pi(u)=u$, and hence
\begin{equation*}
\nabla\rho(u) \;=\; \vec{\eta}(u)
\end{equation*} as desired.
\end{proof}

\section*{Acknowledgements}
E.P. would like to thank Prof. Dr. Stefan Großkinsky as well as M.Sc Marcel Schrocke (Universität Augsburg) and M.Sc Arthur Melo (IMPA) for fruitful discussions. 

D.E. and T.F. acknowledge support by the CNPq via a Universal Grant (Grant Number 401314/2025-1). D.E. and T.F were partially supported by FAPESB (Edital FAPESB 012/2022
- Universal - APP0044/2023). D.E. was supported by the National Council for Scientific and Technological Development - CNPq via a Bolsa de Produtividade 318182/2025-4. T.F. was supported by the National Council
for Scientific and Technological Development - CNPq via a Bolsa de Produtividade
number 306554/2024-0. E.P. was partially supported by PROBRAL-CAPES/DAAD through project 88887.196148/2025-00 and by FAPEMIG through grant APD-00863-25. D.S. gratefully acknowledges the support by the Deutsche Forschungsgemeinschaft (DFG, German Research Foundation) through projects 571174575, 587452951. 

\section*{AI declaration}

In this work, we made use of ChatGPT and Claude. These AI models were used to improve the\break written English and to double-check some calculations. We also used these models in the proof of Theorem~\ref{thm:generator}, in particular to identify and correct an error in our proof of Lemma~\ref{lem:dense}. Furthermore, AI assistance was used in the proof of Proposition~\ref{thm:resolvent}, particularly in drafting the proof of the regularity estimates for the solution established in Lemma~\ref{lem:weakresolvent}.
\printbibliography
\end{document}